\documentclass[11pt, a4paper]{article}
\usepackage{rotating}
\usepackage{authblk}
\usepackage[top=2cm, bottom=2cm, left=2cm, right=2cm, footnotesep=1cm]{geometry}

\usepackage[round]{natbib}
\usepackage{graphicx}
\usepackage{subcaption}
\usepackage{amsthm}
\DeclareCaptionFont{my_9pt}{\fontsize{9}{10}\small}
\usepackage[justification=centering]{caption}
\usepackage{tabulary}
\usepackage{setspace}
\usepackage{amsmath}
\usepackage{multirow}
\usepackage{mleftright}
\usepackage[nocomma]{optidef}
\usepackage[titletoc,title]{appendix}
\usepackage[colorlinks,linkcolor=black,anchorcolor=black,citecolor=black,urlcolor=black]{hyperref}
\usepackage{lineno}
\usepackage[shortlabels]{enumitem}
\usepackage{palatino}
\usepackage{newpxtext}
\usepackage{newpxmath}
\usepackage{soul}
\usepackage{longtable}
\usepackage{stackengine}
\usepackage{titlesec}
\usepackage{xcolor}

\newtheorem{lemma}{Lemma}
\newtheorem{proposition}{Proposition}

\newtheorem{corollary}{Corollary}
\newtheorem{remark}{Remark}
\title{\vspace{-1.5cm} Are We Really Outperforming Analytical Control with Reinforcement Learning? A Simple Nonlinear Holding Law for Single-Line Bus Bunching}
\author[a]{Minyu Shen}
\author[a]{Yuxin Tian}
\author[b]{Li Zhen}
\author[c]{Le Zhang}
\author[b]{Weihua Gu}
\author[d]{Feng Xiao}
\affil[a]{School of Management Science and Engineering, Southwestern University of Finance and Economics, China}
\affil[b]{Department of Electrical and Electronic Engineering, The Hong Kong Polytechnic University}
\affil[c]{School of Economics and Management, Nanjing University of Science and Technology, Nanjing, China}
\affil[d]{Business School, Sichuan University, Chengdu, Sichuan, China}
\date{\vspace{-2.8em}}

\begin{document}
\maketitle
\noindent\hrulefill
%\linenumbers

%\setstretch{1.5}
%\doublespacing
\onehalfspace

\section*{Abstract}
This paper revisits the linear adaptive bus holding control framework with three modifications. First, we replace its deterministic dwell-time model with a more realistic M/G/1 boarding process in which passengers who arrive during dwelling can also board. Second, we shift control decisions from bus arrival times to ready-to-depart (RTD) times, the moment boarding is complete, so the control law uses the realized dwell time instead of predicting it. Third, we apply a nonlinear ramp function that keeps the computed holding time nonnegative, so the slack no longer has to be large to guarantee nonnegativity and instead becomes a free tuning parameter. The resulting control subsumes the classical adaptive controls in the literature as special cases. We prove finite-horizon probabilistic stability of the nonlinear RTD-based Simple Control under the coupled M/G/1 boarding model. We derive an explicit slack condition for this stability guarantee. We test these modifications in simulation on both an idealized homogeneous route and a route calibrated to bus line No. 8 in Chengdu, China. Our proposed nonlinear RTD control outperforms both the conventional linear arrival-based control and carefully tuned reinforcement learning agents, the latter even on the headway objective they are trained for. Within our nonlinear RTD framework, traditional schedule-based holding is generally Pareto efficient for schedule adherence despite using no real-time headway information. This contradicts the long-standing view that it is inferior to adaptive control. Therefore, we argue that the proposed nonlinear RTD-based holding controls, despite their simplicity, suffice for effective single-line bunching mitigation.\\
% and couple each bus's state to that of its predecessor
%We further propose a parsimonious two-parameter extension that nests both the two-way-looking control and simple control and improves the Pareto front. 
\noindent \textbf{Keywords:} Bus bunching; Nonlinear holding control; Ready-to-depart-based control; M/G/1 boarding process; Schedule-based holding; Probabilistic stability.

\section{Introduction}

In the face of escalating urbanization, efficient public transportation becomes critical to alleviate traffic congestion and reduce environmental impacts. Buses play a pivotal role in this regard, with the potential to lower emissions and energy use significantly. Yet bus services face persistent criticism for their poor reliability \citep{rezazada2024bus}. Delays caused by random events lead to longer dwell times at downstream stops and further delays, a vicious cycle that culminates in the notorious bus bunching problem. The consequences are unpredictable services, extended passenger wait times, and overcrowded buses. Conversely, reliable service encourages sustainable travel and reduces reliance on private vehicles, easing congestion and emissions.\par

Bus service reliability is commonly measured along two dimensions: headway regularity, which directly determines passenger waiting time, and schedule adherence, which matters for trip planning and timed transfers. The importance of schedule adherence is growing, driven by transit users' expectations for punctual, well-coordinated journeys and by Mobility-as-a-Service (MaaS) systems that depend on synchronized transfers. Moreover, bounded schedule deviation ensures constrained headway fluctuations \citep{xuan2011dynamic}.\par

Several forms of control strategies have been examined to enhance bus service reliability, such as bus holding, stop-skipping, and signal priority \citep{daganzo2011reducing,sun2005real,delgado2012much,anderson2020effect}. These approaches aim to break the aforementioned vicious cycle by relatively ``speeding up'' lagging buses and slowing down those ahead of schedule. This paper focuses on holding because of its minimal infrastructure demands and ease of implementation. Alternatively, holding can also be applied by slowing buses down between stops.\par

The simplest form of holding is schedule-based: preset slack times are embedded in the timetable at control stops, and buses that arrive early are held until their scheduled departure times \citep{osuna1972control,zhao2006optimal,shen2026breaking}. Despite its simplicity and widespread use in practice, this approach has long been criticized for requiring excessive slack, which prolongs round trips and passenger delays \citep{daganzo2009headway}.\par

To reduce this slack, \citet{daganzo2009headway} introduced a linear feedback control law that sets holding times from the forward headway to the bus ahead (the forward-headway control, FHC), and showed clear gains over schedule-based methods. This work inspired a productive line of analytical research. \citet{daganzo2011reducing} extended the idea to a two-way-looking control (TWHC) that adjusts cruising speed using both forward and backward headways. \citet{bartholdi2012self} proposed a backward-headway control (BHC) that requires no predefined target headway or passenger demand information. \citet{xuan2011dynamic} unified these methods into a general adaptive control framework, showing the FHC, BHC, and TWHC to be special cases, and introduced a near-optimal ``Simple Control'' (SC) that minimizes holding delay for a given deviation threshold. Subsequent contributions include a zero-slack two-way-looking variant \citep{liang2016self}, predictive extensions that incorporate future headway predictions \citep{berrebi2015real,andres2017predictive}, and a self-equalizing two-way-looking method \citep{zhang2018two}.\par

Despite their excellent analytical capabilities, these studies often rely on simplified assumptions regarding demand, supply, and system complexities, as noted by a recent survey \citep{rezazada2024bus}. More specifically, these models share three limitations. First, they treat dwell times as deterministic functions of arrival headways, ignoring stochastic passenger arrivals, variable per-passenger boarding times, and passengers who arrive while the bus is still dwelling. Second, they base the control decision on bus arrival times, even though more recent information becomes available after boarding is complete. Last and most importantly, these studies generally adopt linear control laws that require a conservatively large slack to keep holding times nonnegative, which increases the holding cost.\par

Parallel to this analytical line, a stream of research has pursued optimization-based and simulation-based approaches that can handle more complex operating conditions. Rolling-horizon methods, also known as model-predictive control (MPC), repeatedly solve a finite-horizon optimization problem to determine holding times or cruising speeds \citep{eberlein2001holding,zhao2003distributed,delgado2012much,berrebi2015real,seman2019headway,bian2020optimization,bian2023real}. Some studies in this line also use detailed simulators that capture the realistic stochastic boarding processes the analytical models simplify away \citep{wu2017modelling,dai2019predictive}.\par

More recently, reinforcement learning (RL) has attracted growing attention as a model-free alternative that learns holding policies through direct interaction with the operating environment, eliminating the need for an explicit model of the system dynamics. Various RL architectures have been proposed. \citet{chen2016real} use multi-agent Q-learning to coordinate holding times across buses. \citet{alesiani2018reinforcement} solve the multi-agent holding problem with a shared Q-function and a specified target headway. \citet{wang2020dynamic} model the problem as a Markov game with a joint action tracker to capture inter-agent interactions. \citet{wang2021reducing} extend the actor-critic architecture with an inductive critic that handles asynchronous holding decisions. \citet{he2022dynamic} combine approximate dynamic programming with a multistage look-ahead mechanism. \citet{li2026dynamic} apply graph-aware deep RL to multi-line corridors with severe bus queuing. These studies generally report that RL methods outperform traditional control strategies. However, RL methods provide no analytical stability guarantees, their performance can be sensitive to reward shaping and training configurations \citep{shen2024extensible,xu2025reinforcement}, and online exploration is risky in real-world transit operations. Most importantly, as we demonstrate in this paper, even carefully tuned RL agents do not necessarily outperform simple analytical control laws on a single-line corridor when both are evaluated under realistic conditions.\par

In light of the above, this paper revisits the linear adaptive holding control framework with three modifications. First, we replace its deterministic dwell-time model with a stochastic boarding process in which passengers arrive according to a Poisson process and board with random service times, and those who arrive during dwelling can also board. The resulting dwell time follows an M/G/1 busy-period distribution, which couples each bus's state to that of its predecessor. Second, we shift the control decision from the bus arrival time to the ready-to-depart (RTD) time, defined as the moment when all passengers have finished boarding. Because the dwell time is already realized at the RTD moment, the control law uses it directly rather than predicting it from passenger demand and boarding speed. Third, and most important, we make the control law nonlinear by applying a ramp function that keeps the computed holding time nonnegative. In the linear law, the slack must instead be set large to keep holding times nonnegative with high probability. The nonlinear truncation removes this requirement, and the slack becomes a free parameter. Because the truncation only wraps the linear law, the control retains FHC, BHC, TWHC, and SC as special cases.\par

The above three modifications, and the analysis they entail, lead to the following contributions and findings.
\begin{enumerate}[(i)]
    \item We prove finite-horizon probabilistic stability of the nonlinear RTD control under the coupled M/G/1 boarding model. This result is nontrivial because the ramp truncation renders the closed-loop dynamics nonlinear and the M/G/1 boarding couples each bus's state to that of its predecessor, so the linear-systems arguments used in prior analyses no longer apply. The required slack admits a closed-form lower bound that grows only as $\sqrt{\ln S}$ with the number of stops $S$, ensuring scalability to long routes.

    \item On a simulator calibrated with GPS and passenger-count data from bus route No.~8 in Chengdu, China, the simple nonlinear RTD controls outperform state-of-the-art, carefully trained RL agents on both headway regularity and schedule adherence, attaining better reliability at the same holding budget. Notably, virtually all existing RL studies for bus holding optimize headway-based objectives. Yet even on the headway-regularity metric alone, the RL agents do not surpass the simple RTD policies. A plausible reason is that earlier reports of RL gains were measured against the weaker linear control, not against the simple nonlinear control studied here.

    \item Traditional schedule-based holding, which holds early buses to their scheduled departure times and uses no real-time headway information, is generally Pareto efficient for schedule adherence across the cases tested. It remains so even against adaptive methods that rely on real-time forward or backward headways and are granted perfect information about future bus states. This contradicts the long-standing view that schedule-based holding is inherently inferior to adaptive control.

    \item Within the same nonlinear framework, for headway regularity the TWHC is usually strongest, while the SC, whose limiting case is schedule-based holding, overtakes it when travel-time variability is low and the holding budget is large. Because TWHC and SC are the two best-performing controls, we develop a parsimonious two-parameter control that nests both and further improves the Pareto front.
\end{enumerate}

The remainder of this paper is organized as follows. Section~\ref{sec:motion_model} formulates a bus motion model that replaces the standard deterministic dwell-time treatment with a stochastic M/G/1 boarding process within the adaptive control framework. Section~\ref{sec:rtd_hold} develops the RTD-based linear holding control, which shifts the control decision to the moment when boarding is complete. Section~\ref{sec:nonlinear_modification} introduces the nonlinear truncation that converts the slack into a free tuning parameter and proves finite-horizon probabilistic stability under the coupled boarding model, yielding a closed-form lower bound of slack. Section~\ref{sec:homogeneous_corridor} investigates the impact of realistic boarding modeling, RTD-based control, and the nonlinear truncation on control performance through numerical experiments on an idealized homogeneous route. Section~\ref{sec:case_study} validates these findings on a calibrated simulator of bus route No.~8 in Chengdu, China, and benchmarks the proposed controls against three RL agents in the literature. Section~\ref{sec:conclusions} summarizes the conclusions and discusses future research directions. Notation is summarized in Table~\ref{table:notations}.

\section{Bus motion model considering realistic passenger boarding process}\label{sec:motion_model}

%, with the understanding that a loop corridor is essentially a linear corridor ``curled up'' into a loop, allowing for continuous bus circulation.

We analyze a single bus route along a linear corridor. We adopt the adaptive control framework of \citet{daganzo2009headway} and \citet{xuan2011dynamic} to characterize bus motions, but replace their simplified deterministic dwell-time treatment with a more realistic stochastic passenger arrival and boarding process. To keep the theoretical analysis tractable, we maintain several standard assumptions from \citet{daganzo2009headway} and \citet{xuan2011dynamic}: (i) buses depart the terminal on schedule with fixed headways, denoted by $H$; (ii) buses have unlimited passenger capacity; (iii) passenger demand and traffic conditions are time-invariant, so that mean passenger arrival rates at each stop and mean travel times between consecutive stops are constant; (iv) buses can be held at any stop following passenger boarding; and (v) passengers who arrive during a bus's holding period cannot board that bus. These assumptions facilitate our stability analysis in Sections~\ref{sec:rtd_hold} and~\ref{sec:nonlinear_modification}. The real-world case study in Section~\ref{sec:case_study} relaxes several of them and confirms that the proposed control remains effective under more realistic conditions. 

%Section \ref{sec:case_study} simulates a real-world bus route that incorporates passenger alighting, and results show that the major findings presented in this paper still hold.

Section~\ref{sec:scheduled} defines the scheduled bus trajectories. Section~\ref{sec:actual_bus_motion} introduces the stochastic bus motion model with realistic passenger boarding. Section~\ref{sec:schedule_deviation} derives the recursive evolution of schedule deviations, which reveals how holding times should be chosen to counteract operational disturbances. Table~\ref{table:notations} summarizes the notation used throughout the paper.

\begin{table}[htbp]
\centering
\caption{List of notations}\label{table:notations}
\begin{tabulary}{\textwidth}{p{.2\textwidth}p{.8\textwidth}}
\hline
Notation & Description \\ \hline
$a^a_{n,s},\,a^r_{n,s},\,a^d_{n,s}$ & Bus $n$'s actual arrival, ready-to-depart, and departure time at stop $s$, respectively. \\[0.1em]
$\alpha$ & Control coefficient of the SC strategy (linear and nonlinear). \\[0.1em]
$b_{n,s}$ & Actual dwell time of bus $n$ at stop $s$. \\[0.1em]
$\beta_s$ & Traffic intensity at stop $s$, $\beta_s=\lambda_s\tau_s$. \\[0.1em]
$\hat{\beta}_s$ & Effective traffic intensity at stop $s$, $\hat{\beta}_s=\beta_s/(1-\beta_s)$, accounting for passengers boarding during the dwell. \\[0.1em]
$c_{s+1}$ & Scheduled (mean) travel time between stops $s$ and $s+1$. \\[0.1em]
$D_s$ & Control offset parameter at stop $s$ under the nonlinear law. \\[0.1em]
$\epsilon^a_{n,s},\,\epsilon^r_{n,s},\,\epsilon^d_{n,s}$ & Schedule deviation of bus $n$ measured upon arrival at, when ready to depart from, and upon departure from stop $s$, respectively. \\[0.1em]
$\eta_{n,s}$ & Centered (zero-mean) boarding-time noise of bus $n$ at stop $s$. \\[0.1em]
$E_s[l_{n,s}]$ & Expected holding time per bus at stop $s$ in the generic schedule model. \\[0.1em]
$f_i^a, f_i^r, \forall i$ & Control coefficients. \\[0.1em]
$F_{n,s}$ & Composite feedback term in the RTD-based linear control law. \\[0.1em]
$\gamma_F,\gamma_B,\gamma_T$ & Control coefficients in the FHC, BHC, and TWHC strategies, respectively. \\[0.1em]
$g_{n,s}$ & Time gap before bus $n$'s arrival at stop $s$, $g_{n,s}=a_{n,s}^a-a_{n-1,s}^r$. \\[0.1em]
$h^a_{n,s},\,h^r_{n,s},\,h^d_{n,s}$ & Headway of bus $n$ measured upon arrival at, when ready to depart from, and upon departure from stop $s$, respectively. \\[0.1em]
$H$ & Dispatching headway. \\[0.1em]
$l_{n,s}$ & Holding time of bus $n$ at stop $s$. \\[0.1em]
$\lambda_s$ & Passenger arrival rate at stop $s$. \\[0.1em]
$n$ & Bus index; $n=0$ indicates the virtual bus. \\[0.1em]
$\omega_1,\omega_2$ & Coefficients in the general two-way-looking extension. \\[0.1em]
$p_{n,s}$ & Number of passengers arriving at stop $s$ from the RTD time of bus $n-1$ to the RTD time of the current bus $n$. \\[0.1em]
$\phi(\cdot)$ & Piecewise-linear deviation map induced by the nonlinear control law. \\[0.1em]
$\rho_s$ & Standard deviation of random passenger boarding time at stop $s$. \\[0.1em]
$s$ & Stop index; $s=0$ indicates the terminal stop. \\[0.1em]
$S$ & Total stop number. \\[0.1em]
$\sigma_s$ & Standard deviation of the travel time noise term $v_{n,s+1}$. \\[0.1em]
$\sigma_{b,s}$ & Standard deviation of the boarding-time (busy-period) noise at stop $s$. \\[0.1em]
$\beta,\sigma,\sigma_b$ & Route-level maxima $\max_s\beta_s,\max_s\sigma_s,\max_s\sigma_{b,s}$, used in the stability bounds. \\[0.1em]
$\tau,\rho$ & Common per-passenger boarding mean and standard deviation, assumed equal across stops, in the stability analysis. \\[0.1em]
$t^a_{n,s},\,t^r_{n,s},\,t^d_{n,s}$ & Bus $n$'s scheduled arrival, ready-to-depart, and departure time at stop $s$, respectively. \\[0.1em]
$\tau_s$ & Mean boarding time per passenger at stop $s$. \\[0.1em]
$\tau^{(i)}_{n,s}$ & Random variable representing the boarding time of passenger $i$ onto the $n$-th bus at stop $s$. \\[0.1em]
$v_{n,s+1}$ & Random noise term in the inter-stop travel time from stop $s$ to $s+1$. \\[0.1em]
$\tilde\lambda,\tilde\tau,\tilde\rho,\tilde\sigma,\tilde D$ & Common (stop-independent) values of $\lambda_s,\tau_s,\rho_s,\sigma_s,D_s$ on the homogeneous route. \\[0.1em]
\hline
\end{tabulary}
\end{table}

\subsection{Scheduled bus motions}\label{sec:scheduled}
First, denote $t_{n,s}^a$ and $t_{n,s}^d$ as the \textit{scheduled} arrival time at and departure time from stop $s=0,1,2,\ldots,S$ for bus $n=0,1,2,\ldots$, respectively, where $S$ is the total stop number. We use $s=0$ to indicate the terminal and $n=0$ corresponds to a ``virtual'' bus whose departure time from each stop $s$ dictates the start of passenger arrival process at that stop. We assume no passengers board at the terminal, i.e., $\lambda_0=0$, so that the dwell time at $s=0$ is zero. Without loss of generality, we set the virtual bus's departure time from the terminal to 0, i.e., $t_{0,0}^d=0$. For each bus $n\geq 1$, its scheduled dispatch time from the terminal follows:
\begin{equation}
	t_{n+1,0}^d = t_{n,0}^d + H, n=0,1,2,\ldots
\end{equation}
For relieving the notation burden, we set the arrival time at $s=0$ equal to the departure time from $s=0$, i.e., $t_{n,0}^a = t_{n,0}^d, \forall n$.\par

After dispatching, the $n$-th bus's (including the virtual one) scheduled trajectory based on arrival times is determined by:
\begin{equation}\label{eq:schedule_arrival_time}
	t_{n,s+1}^a = t_{n,s}^a + \lambda_s \tau_s H + E_{s}[l_{n,s}] + c_{s+1}, n=0,1,2,\ldots, s=0,1,2,\ldots,S-1,
\end{equation}
where $\lambda_s$ denotes the passenger arrival rate at stop $s$; $\tau_s$ the mean boarding time per passenger at stop $s$; $E_s[l_{n,s}]$ the expected holding time per bus at stop $s$ (note that this is not necessarily equal to the slack time used in linear control studies, e.g., \citealp{daganzo2009headway} and \citealp{xuan2011dynamic}.); and $c_{s+1}$ the scheduled travel time between stops $s$ and $s+1$. When no holding is applied, $l_{n,s}=0$ and $E_{s}[l_{n,s}]=0$.\par

The term $\lambda_s \tau_s H$ in Eq.~\eqref{eq:schedule_arrival_time} represents the mean dwell time at stop $s$, considering only boarding passengers. This simplification is reasonably justified, as alighting movements are typically swift, resulting in dwell times predominantly influenced by boarding processes \citep{daganzo2009headway}. Furthermore, omitting the alighting process alleviates the need to estimate and account for origin-destination demand and passenger alighting rates when determining bus schedules.\par

In a similar way, we can also determine each bus $n$'s scheduled trajectory based on departure times:
\begin{equation}\label{eq:schedule_departure_time}
	t_{n,s+1}^d = t_{n,s}^d + c_{s+1} + \lambda_{s+1} \tau_{s+1} H + E_{s+1}[l_{n,s+1}], n=0,1,2,\ldots,s=0,1,2,\ldots,S-1.
\end{equation}

If all the buses are on schedule, the dispatching headway $H$ will be maintained throughout their journeys, i.e., $t_{n+1,s}^a=t_{n,s}^a+H$ and $t_{n+1,s}^d=t_{n,s}^d+H$ for all bus $n$ and stop $s$.

%In Eq.~\eqref{eq:schedule_arrival_time}, the summation $t_{n,s}^a + \lambda_s \tau_s H + E_{s}[l_{n,s}]$ defines the scheduled departure time of bus $n$ from stop $s$, denoted as $t_{n,s}^d$.
%The scheduled departure time of bus $n$ from stop $s$ is calculated as:
%\begin{equation}
%	t_{n,s}^d = t_{n,s}^a + \lambda_s \tau_s H + E_{s}[l_{n,s}], n=1,2,\ldots, s=0,1,2,\ldots,S.
%\end{equation}

\subsection{Actual stochastic bus motions}\label{sec:actual_bus_motion}
Denote $a_{n,s}^a$ and $a_{n,s}^d$ as the \textit{actual} arrival time at and departure time from stop $s$ for bus $n$, respectively. Firstly, we specify that the virtual bus's actual trajectory is always on schedule, i.e.,
\begin{equation}
	a_{0,s}^a = t_{0,s}^a \;\, \text{and}\;\, a_{0,s}^d = t_{0,s}^d,  s=0,1,2,\ldots,S.
\end{equation}

For any bus $n\geq 1$, its dispatch from the terminal is always on schedule, i.e.,
\begin{equation}
	a_{n,0}^a = a_{n,0}^d = t_{n,0}^a = t_{n,0}^d,n\geq 1.
\end{equation}

And its actual stochastic trajectory may be formulated as:
\begin{equation}\label{eq:actual_arrival_time}
	a_{n,s+1}^a = a_{n,s}^a + b_{n,s} + l_{n,s} + c_{s+1} + v_{n,s+1}, n=1,2,\ldots,s=0,1,2,\ldots,S-1,
\end{equation}
and
\begin{equation}\label{eq:actual_depart_time}
	a_{n,s+1}^d = a_{n,s}^d + c_{s+1} + v_{n,s+1} + b_{n,s+1} + l_{n,s+1}, n=1,2,\ldots,s=0,1,2,\ldots,S-1,
\end{equation}
where $b_{n,s}$ represents the actual dwell time of bus $n$ at stop $s$ before holding; $l_{n,s}$ the holding time; and $v_{n,s+1}$ the random noise term in the inter-stop travel time from stop $s$ to $s+1$, whose mean is zero and variance is $\sigma_s^2$. We assume $v_{n,s+1}$ follows a normal distribution with mean 0 and standard deviation $\sigma_s$ \citep{daganzo2009headway,he2015anti}. The Gaussian form is chosen only for convenience. The analysis requires only that $v_{n,s+1}$ be sub-Gaussian, so any zero-mean sub-Gaussian noise with variance $\sigma_s^2$ leaves our conclusions valid after only minor adjustments to the analysis.

At each stop, we assume that passenger arrivals follow a Poisson process with rate $\lambda_s$ \citep{dai2019predictive}. The dwell time $b_{n,s}$ in Eq.~\eqref{eq:actual_arrival_time} is determined as:
\begin{equation}\label{eq:def_b}
	b_{n,s} = \sum_{i=1}^{p_{n,s}}{\tau^{(i)}_{n,s}},
\end{equation}
where $p_{n,s}$ is the number of passengers arriving at stop $s$ from the ready-to-depart (RTD) time of bus $n-1$ to the RTD time of the current bus $n$ at stop $s$. The RTD time of bus $n$ at stop $s$, denoted as $a_{n,s}^r$, is defined as the time when the bus finishes loading all the passengers at the stop. It is the moment right before holding is executed. If no holding is applied, the bus can depart at the RTD time.\par

The $\tau^{(i)}_{n,s}$ is the boarding time of the $i$-th passenger boarding bus $n$ at stop $s$. We model the boarding times at each stop as i.i.d.\ nonnegative random variables with mean $\tau_s$, standard deviation $\rho_s$, and a finite moment generating function (MGF) $E[e^{t\tau^{(i)}_{n,s}}]<\infty$ for some $t>0$. This mild light-tail condition is satisfied by distributions commonly used for service times, including truncated normal, gamma, exponential, and any bounded-support distribution. No specific distributional form is required and the analysis uses only these moment and MGF assumptions. It excludes only heavy-tailed distributions whose tails decay polynomially (e.g., Pareto with small shape parameter). Its role is to give the M/G/1 busy-period duration (which aggregates a random number of boarding times) exponentially decaying tails, which later allow us to bound its moment generating function (Lemma~\ref{lem:mgf}).\par

The sum~\eqref{eq:def_b} is the busy period of an M/G/1 queue triggered by the passengers waiting when bus $n$ arrives: an initial batch of $p_{\text{wait}} \sim \text{Poisson}(\lambda_s g_{n,s})$, where $g_{n,s}$ is the time gap between bus $(n-1)$'s RTD and bus $n$'s arrival,
\begin{equation}\label{eq:def_g}
	g_{n,s} \triangleq a_{n,s}^a - a_{n-1,s}^r = \epsilon_{n,s}^{a}-\epsilon_{n-1,s}^r + (1-\lambda_s\tau_s)H.
\end{equation}
The busy period serves these $p_{\text{wait}}$ passengers together with those who arrive while boarding is in progress. As derived in Appendix~\ref{apdx:busy_period}, the moments of $b_{n,s}$ conditional on $g_{n,s}$ are:
\begin{equation}\label{eq:expect_b_given_g}
	E[b_{n,s} | g_{n,s}] = \frac{\lambda_s\tau_s}{1-\lambda_s\tau_s} \cdot g_{n,s},
\end{equation}
\begin{equation}\label{eq:var_b_given_g}
	\text{Var}(b_{n,s}\,|\,g_{n,s}) = \frac{\lambda_s(\tau_s^2+\rho_s^2)}{(1-\lambda_s\tau_s)^3} \cdot g_{n,s}.
\end{equation}

Following \citet{daganzo2009headway}, we write $\beta_s \triangleq \lambda_s\tau_s$ for the ratio of the passenger arrival rate to the boarding service rate at stop $s$. By Eq.~\eqref{eq:expect_b_given_g}, the expected dwell is proportional to the gap, $E[b_{n,s}\mid g_{n,s}]=\hat{\beta}_s\,g_{n,s}$, where $\hat{\beta}_s=\beta_s/(1-\beta_s)$. The $\lambda_s g_{n,s}$ passengers waiting on arrival take $\beta_s g_{n,s}$ to board, and those arriving during boarding raise this to $\hat{\beta}_s g_{n,s}$, so the denominator $1-\beta_s$ makes $\hat{\beta}_s>\beta_s$. Define a centered boarding noise:
\begin{equation}\label{eq:def_eta}
\eta_{n,s} \triangleq b_{n,s} - \hat{\beta}_s\,g_{n,s},
\end{equation}
which has $\mathbb{E}[\eta_{n,s}\mid g_{n,s}]=0$ and $\text{Var}(\eta_{n,s}\mid g_{n,s}) = g_{n,s}\,\sigma_{b,s}^2$, where $\sigma_{b,s}^2 \triangleq \lambda_s(\tau_s^2+\rho_s^2)/(1-\beta_s)^3$. $\sigma_{b,s}^2$ can be interpreted as the boarding-noise variance per unit of headway gap: it scales with the demand rate $\lambda_s$ and the per-passenger boarding second moment $\tau_s^2+\rho_s^2$ (the variability of an individual boarding time), and is amplified by the busy-period feedback $(1-\beta_s)^{-3}$, because passengers arriving while the bus is still boarding must also be served. Its tail behavior is controlled by the following local sub-Gaussian bound.\par

\begin{lemma}[Local Bernstein-type MGF bound]\label{lem:mgf}
Under the i.i.d., nonnegative, finite-MGF conditions on $\tau^{(i)}_{n,s}$ stated above, for every $\delta>0$ there exists $t_0=t_0(\delta)>0$ such that for all $|t|\leq t_0$:
\begin{equation}\label{eq:mgf_bound}
E\!\big[e^{t\,\eta_{n,s}}\;\big|\;g_{n,s}\big]\leq\exp\!\left(\frac{t^2}{2}\,g_{n,s}\,(1+\delta)\,\sigma_{b,s}^2\right).
\end{equation}
Moreover, for $t\leq 0$ the bound holds with $\delta=0$, for every $t$ at which the conditional MGF is finite.
\end{lemma}
\begin{proof}
See Appendix~\ref{apdx:busy_period}.
\end{proof}

The factor $(1+\delta)$ is a technical relaxation required for the bound to hold at $t>0$. It is mild, as a $\delta$ of a few percent suffices for typical operating parameters.\par

On perfect schedule, bus motions obey: $E[g_{n,s}]=(1-\beta_s)H$ and $E[b_{n,s}] = E\left[ \sum_{i=1}^{p_{n,s}}{\tau^{(i)}_{n,s}} \right] = \tau_s E\left[ p_{n,s}\right] = \beta_s E\left[ a_{n,s}^r-a_{n-1,s}^r\right] = \beta_s H$.\par

The RTD-based boarding process is more realistic than the assumptions in many prior studies (e.g., \citealp{daganzo2009headway,xuan2011dynamic,daganzo2011reducing,argote2015dynamic,he2015anti}), which posited that passengers arriving during dwell cannot board and that each passenger takes the same time to board. Our model relaxes both, allowing arrivals during boarding and variable individual boarding times.\par

If expressed using the RTD times, the schedule and actual stochastic trajectories of all buses at all stops can be derived as follows, respectively:
\begin{equation}\label{eq:schedule_rtd_time}
	t_{n,s+1}^r = t_{n,s}^r + E_{s}[l_{n,s}] + c_{s+1} + \lambda_{s+1} \tau_{s+1} H, n=0,1,2,\ldots,s=0,1,2,\ldots,S-1,
\end{equation}
and
\begin{equation}\label{eq:actual_rtd_time}
	a_{n,s+1}^r = a_{n,s}^r + l_{n,s} + c_{s+1} + v_{n,s+1} + b_{n,s+1}, n=1,2,\ldots,s=0,1,2,\ldots,S-1,
\end{equation}
where $t_{n,s}^r$ is the scheduled RTD time of bus $n$ from stop $s$. The actual RTD time from the terminal $a_{n,0}^r=t_{n,0}^r=t_{n,0}^a = t_{n,0}^d, n=0,1,2,\ldots$, and the virtual bus is always on schedule, i.e., $a_{0,s}^r = t_{0,s}^r,  s=0,1,2,\ldots,S$. \par

\subsection{Evolution of schedule deviation}\label{sec:schedule_deviation}

Schedule deviations are the gaps between actual and scheduled times, $\epsilon_{n,s}^a \triangleq a_{n,s}^a - t_{n,s}^a$, $\epsilon_{n,s}^r \triangleq a_{n,s}^r - t_{n,s}^r$, and $\epsilon_{n,s}^d \triangleq a_{n,s}^d - t_{n,s}^d$, for arrival, RTD, and departure, respectively. Subtracting the scheduled times (as defined in Eqs.~\ref{eq:schedule_arrival_time}, \ref{eq:schedule_rtd_time} and \ref{eq:schedule_departure_time}) from their corresponding actual times (as defined in Eqs.~\ref{eq:actual_arrival_time}, \ref{eq:actual_rtd_time} and \ref{eq:actual_depart_time}), we obtain the following recursions for how a single bus's schedule deviations evolve along the route:
\begin{equation}\label{eq:epsilon_arrival_recursive}
	\epsilon_{n,s+1}^a = \epsilon_{n,s}^a + (b_{n,s}-\beta_s H) + (l_{n,s} - E_{s}[l_{n,s}]) + v_{n,s+1},
\end{equation}
\begin{equation}\label{eq:epsilon_rtd_recursive}
	\epsilon_{n,s+1}^r = \epsilon_{n,s}^r + (l_{n,s} - E_{s}[l_{n,s}]) + (b_{n,s+1} - \beta_{s+1} H) + v_{n,s+1},
\end{equation}
and 
\begin{equation}\label{eq:epsilon_depart_recursive}
	\epsilon_{n,s+1}^d = \epsilon_{n,s}^d + (b_{n,s+1} - \beta_{s+1} H) + (l_{n,s+1} - E_{s+1}[l_{n,s+1}]) + v_{n,s+1}.
\end{equation}

The schedule deviations are affected in the following two ways:
\begin{enumerate}[(i)]
	\item $v_{n,s+1}$, representing the deviation in the inter-stop travel time due to traffic congestion, driver behavior, signal delay, and more; and
	\item $b_{n,s}-\beta_s H$, or $b_{n,s+1}-\beta_{s+1} H$, representing the deviation created by passenger boardings.
\end{enumerate}

The boarding term $b_{n,s}-\beta_s H$ in~\eqref{eq:epsilon_arrival_recursive}--\eqref{eq:epsilon_rtd_recursive} depends on bus $n$'s gap $g_{n,s}$ to its predecessor $n{-}1$. Combining Eqs.~\eqref{eq:def_eta} and~\eqref{eq:def_g} makes this dependence explicit as $b_{n,s}-\beta_s H = \hat{\beta}_s\,(\epsilon_{n,s}^a-\epsilon_{n-1,s}^r) + \eta_{n,s}$. Substituting this into the arrival recursion~\eqref{eq:epsilon_arrival_recursive} gives the coupled arrival form
\begin{equation}\label{eq:epsilon_evolve_a_coupled}
\epsilon_{n,s+1}^a = (1+\hat{\beta}_s)\,\epsilon_{n,s}^a - \hat{\beta}_s\,\epsilon_{n-1,s}^r + \eta_{n,s} + (l_{n,s}-E_s[l_{n,s}]) + v_{n,s+1},
\end{equation}
a stop-to-stop recursion in which the control enters through $(l_{n,s}-E_s[l_{n,s}])$, the travel noise through $v_{n,s+1}$, and the preceding bus through $-\hat{\beta}_s\,\epsilon_{n-1,s}^r$.

Since $a_{n,s}^r = a_{n,s}^a + b_{n,s}$ and $t_{n,s}^r = t_{n,s}^a + \beta_s H$, the RTD deviation is $\epsilon_{n,s}^r = \epsilon_{n,s}^a + (b_{n,s}-\beta_s H)$. Substituting the expression for $b_{n,s}-\beta_s H$ gives
\begin{equation}\label{eq:epsilon_evolve_r_coupled}
\epsilon_{n,s}^r = (1+\hat{\beta}_s)\,\epsilon_{n,s}^a - \hat{\beta}_s\,\epsilon_{n-1,s}^r + \eta_{n,s},
\end{equation}
which relates the RTD deviation $\epsilon_{n,s}^r$ to bus $n$'s arrival deviation $\epsilon_{n,s}^a$ and its predecessor's deviation $\epsilon_{n-1,s}^r$, all at stop $s$.

A control law prescribes the computation of the nonnegative hold $l_{n,s}$ to offset these two deviations effectively. How $l_{n,s}$ is determined will be discussed momentarily in the following section.

\section{Ready-to-depart based holding control}\label{sec:rtd_hold}

Section \ref{sec:xuan_arrival} revisits the arrival-based framework of \citet{xuan2011dynamic} and shows how far its dwell-time simplifications can be rectified. Section \ref{sec:transform_to_rtd} then moves the control decision to the RTD moment, where the realized dwell time is already observed.

\subsection{Arrival-based control and a partial rectification}\label{sec:xuan_arrival}
Previous studies commonly adopt the ``arrival-based controls'', meaning that the control law utilizes only the data obtained at the time of bus arrivals. For example, based on Eq.~\eqref{eq:epsilon_arrival_recursive}, \citet{xuan2011dynamic} proposed a general linear control framework using $h_{n,s}^a$ and $\epsilon_{n-i,s}^a$'s:

\begin{equation}\label{eq:hold_time_arrival_linear}
	l_{n,s} = -\epsilon_{n,s}^a - \beta_s h_{n,s}^a + \beta_s H + E_{s}[l_{n,s}] + \sum_{i}{f_i^a\cdot \epsilon_{n-i,s}^a},
\end{equation}
where $h_{n,s}^a \triangleq a_{n,s}^a-a_{n-1,s}^a$ is the forward arrival headway of bus $n$ at stop $s$, $\epsilon_{n-i,s}^a \triangleq a_{n-i,s}^a - t_{n-i,s}^a$ is the schedule deviation of bus $n-i$ at stop $s$ ($i>0$ for preceding buses, $i<0$ for following buses), and $f_i^a$'s are control coefficients.

Notably, \citet{xuan2011dynamic} presumes that the dwell time term $b_{n,s}=\beta_s h_{n,s}^a$. This is based upon the following assumptions that are commonly used in the literature \citep{daganzo2009headway,daganzo2011reducing,argote2015dynamic,he2015anti}: (i) only passengers arriving within $h_{n,s}^a$ can board the present bus; (ii) passenger arrivals are deterministic, with dwell times proportional to $h_{n,s}^a$; and (iii) a fixed boarding time $\tau_s$ is assumed.

Assumptions (ii) and (iii) can be relaxed by considering random passenger arrivals and boarding times as described in Section \ref{sec:actual_bus_motion} (while still assuming boarding counts depend on the arrival headway). To this end, we propose a rectification scheme that absorbs the randomness in passenger arrivals and boarding into the travel time noise term, $\sigma_s^2$. If passengers arrive according to a Poisson process with rate $\lambda_s$ and boarding times are normally distributed with mean $\tau_s$ and variance $\rho_s^2$, the variance of $b_{n,s}$ is:
\begin{equation}\label{eq:varb}
\text{Var}(b_{n,s}) = \lambda_s H (\rho_s^2 + \tau_s^2) + \text{Var}(\lambda_s\tau_s h_{n,s}^a),
\end{equation}
as derived in Appendix \ref{apdx:varb}. With the simplified deterministic assumptions (ii) and (iii), $\text{Var}(b_{n,s}) = \text{Var}(\lambda_s\tau_s h_{n,s}^a)$, which excludes the first term of Eq.~\eqref{eq:varb}, $\lambda_s H (\rho_s^2 + \tau_s^2)$. Therefore, we can incorporate the term $\lambda_s H (\rho_s^2 + \tau_s^2)$ into the noise variance $\sigma_s^2$. This rectification scheme's effectiveness will be confirmed in Section \ref{sec:homogeneous_corridor}; see Fig.~\ref{fig:realistic_impacts}. \par

The linear law~\eqref{eq:hold_time_arrival_linear} presumes the prescribed hold $l_{n,s}$ stays nonnegative, so that it holds without truncation. Taking expectation on both sides then gives $0 = E[-\epsilon_{n,s}^a - \beta_s h_{n,s}^a + \beta_s H + \sum_{i}{f_i^a\cdot \epsilon_{n-i,s}^a}]$, which is always true under the linear control framework. In \citet{xuan2011dynamic}, the expected hold, $E_s[l_{n,s}]$, is replaced by the ``slack'' time, denoted by $D_s$. The slack must be sufficiently large to ensure $l_{n,s}$ is nonnegative. Because $l_{n,s}=D_s-\left[\epsilon_{n,s}^a-\beta_s(H-h_{n,s}^a)-\sum_{i}{f_i^a\cdot \epsilon_{n-i,s}^a}\right]$ and the term in square brackets is zero-mean and normal, slack is conventionally set to three standard deviations of it, keeping $l_{n,s}\geq 0$ with about $99.87\%$ probability (a one-sided $3\sigma$ level).\par

The linear framework~\eqref{eq:hold_time_arrival_linear} is general. Several established controls arise as special cases, each a family with its own coefficient: the FHC \citep{daganzo2009headway}, the BHC \citep{bartholdi2012self}, the TWHC \citep{daganzo2011reducing}, and the SC \citep{xuan2011dynamic}. Because the nonlinear law developed in Section~\ref{sec:nonlinear_modification} wraps this framework unchanged, it inherits all of these families; we give the precise coefficient settings there.\par

%\textbf{Generality of~\eqref{eq:hold_time_arrival_linear}.} This control law encompasses various existing controls as special cases. To avoid conflating control coefficients with different operational meanings, we use family-specific symbols. The arrival-based forward-headway control (FHC) \citep{daganzo2009headway} is defined by setting $f_0^a=1-\gamma_F$, $f_1^a=\gamma_F$, $\gamma_F\in (0,1]$, and all other $f_i^a=0$; the arrival-based backward-headway control (BHC) \citep{bartholdi2012self} entails $f_{-1}^a=\gamma_B$, $f_0^a=1+\lambda_s\tau_s-\gamma_B$, $f_1^a=-\lambda_s\tau_s$, $\gamma_B\in (0,1)$, and the rest as 0; the arrival-based Eulerian two-way-looking headway control (TWHC) \citep{daganzo2011reducing} is represented with $f_{-1}^a=f_1^a=\gamma_T$, $f_0^a=1-2\gamma_T$, $\gamma_T\in (0, 0.5]$, and all others 0; and the arrival-based Simple Control (SC) is represented with $f_0^a=1-\alpha$, $\alpha\in[0,1]$, and all other $f_i^a=0$. Here $\alpha$, $\gamma_F$, $\gamma_B$, and $\gamma_T$ are family-specific control coefficients.\par

The above arrival-based framework uses only data available at bus arrival, so it cannot use the realized dwell time. The RTD-based control presented next acts at the RTD moment, where the dwell is already realized.

\subsection{Transforming arrival-based control to RTD-based control}\label{sec:transform_to_rtd}

Because the dwell time $b_{n,s}$ is fully realized at the RTD moment, the actual RTD time $a_{n,s}^r$ already incorporates $b_{n,s}$. This eliminates the need to approximate $b_{n,s}$ by $\beta_s h_{n,s}^a$ as in Eq.~\eqref{eq:hold_time_arrival_linear}, and yields a control law that is simpler than its arrival-based counterpart. The model is presented as follows.\par

%With bus dwell times $b_{n,s}$ known at the RTD moment, we can mitigate the aforementioned inaccuracies (i.e., errors in approximating $b_{n,s}$ by $\lambda_s\tau_s h_{n,s}^a$ in Eq.~\ref{eq:hold_time_arrival_linear}) by using RTD data for holding. The actual RTD time of bus $n$ at stop $s$ (i.e., $a_{n,s}^r$) has already included the dwell time information of $b_{n,s}$. Based on this, we introduce an RTD-based holding control model, which is notably simpler than its arrival-based counterpart due to the exclusion of dwell time terms. The model is presented as follows.\par
First, using $\epsilon_{n,s}^r = \epsilon_{n,s}^a + (b_{n,s}-\beta_s H)$, Eq.~\eqref{eq:epsilon_arrival_recursive} becomes
\begin{equation}\label{eq:recursive_arrival_with_rtd}
	\epsilon_{n,s+1}^a = \epsilon_{n,s}^r + l_{n,s} - E_{s}[l_{n,s}] + v_{n,s+1}.
\end{equation}

In Eq.~\eqref{eq:recursive_arrival_with_rtd}, the next-stop arrival deviation $\epsilon_{n,s+1}^a$ depends on the current stop only through $\epsilon_{n,s}^r$, which absorbs both the arrival deviation and the dwell time deviation. Since $\epsilon_{n,s}^r$ is observed at the RTD time, it can serve directly as feedback, yielding the following RTD-based linear control law:
\begin{equation}\label{eq:linear_rtd_hold}
	l_{n,s} = E_s[l_{n,s}]-\epsilon_{n,s}^r+ F_{n,s},
\end{equation}
where $F_{n,s} = \sum_{i}{f_i^a\cdot \epsilon_{n-i,s}^a} + \sum_{i}{f_i^r\cdot \epsilon_{n-i,s}^r}$, and $f_i^a$ and $f_i^r$ are control coefficients.

Comparing \eqref{eq:linear_rtd_hold} with \eqref{eq:hold_time_arrival_linear}, the approximation term $\beta_s(H - h_{n,s}^a)$ that accounts for dwell time deviation is no longer needed. Since $\beta_s=\lambda_s\tau_s$, the parameters $\lambda_s$ and $\tau_s$, typically difficult to estimate in practice, drop out of the control law entirely. This reduces the data requirements and makes the RTD-based control easier to implement.

%A comparison of \eqref{eq:linear_rtd_hold} with \eqref{eq:hold_time_arrival_linear} reveals a significant simplification for practical implementation. The approximation term accounting for dwell time deviation, $\lambda_{s}\tau_s H - \lambda_s\tau_s h_{n,s}^a$, is no longer necessary. This elimination simplifies the data requirements for control implementation. Moreover, the parameters $\lambda_s$ and $\tau_s$, which relate to passenger demand and passenger movement respectively and are typically challenging to estimate accurately, are no longer needed. This further reduction in data requirements enhances the practicality and ease of implementation of the control strategy.\par

If we set all $f_i^r$ to zero in \eqref{eq:linear_rtd_hold} and substitute the resulting expression into \eqref{eq:recursive_arrival_with_rtd}, we obtain:

\begin{equation}\label{eq:recursive_after}
	\epsilon^a_{n,s+1} = \sum_{i}{f_i^a\cdot \epsilon_{n-i,s}^a} + v_{n,s+1},
\end{equation}
which is identical to Eq.~(4c) in \citet{xuan2011dynamic}. Note that setting $f_i^r=0$ retains the RTD advantage, since the $-\epsilon_{n,s}^r$ term in~\eqref{eq:linear_rtd_hold} already absorbs the dwell time deviation. By this equivalence, we can directly invoke the existing stability results of \citet{xuan2011dynamic}, and Proposition~\ref{prop:stability} states the resulting variance bound.

%We do not pursue stability analysis for the linear law with general nonzero $f_i^r$ here. A nonlinear modification introduced in Section~\ref{sec:nonlinear_modification} directly employs $f_0^r=1-\alpha\neq 0$, for which stability is proved in Propositions~\ref{thm:stability} and~\ref{thm:stability_rtd}. Numerical experiments in Sections~\ref{sec:homogeneous_corridor} and~\ref{sec:case_study} further show that this nonlinear version substantially outperforms the linear law. The stability property of the linear framework under $f_i^r=0$ is summarized below in Proposition~\ref{prop:stability}.

\begin{proposition}\label{prop:stability}
Let the noise terms, $v_{n,s+1}$'s, be independent and identically distributed (i.i.d.) with variance $\sigma^2$. Define $\bar{F}^a=\sum_i|f_i^a|$. With knowing $\epsilon_{n,s}^r$ and setting $f_i^r=0$ for all $i$ and choosing $\bar{F}^a<1$ in \eqref{eq:linear_rtd_hold}, the limit of the variance of $\epsilon_{n,s}^a$ as both $n$ and $s$ approach infinity, denoted by $\lim_{\substack{n\to \infty \\ s\to \infty}}{\text{Var}(\epsilon_{n,s}^a)}$, is bounded above by $\frac{\sigma^2}{1-(\bar{F}^a)^2}$.
\begin{proof}
Please refer to Lemma~1 and Theorem~1 in \citet{xuan2011dynamic}.
\end{proof}
\end{proposition}

Proposition~\ref{prop:stability} bounds $\text{Var}(\epsilon_{n,s}^a)$ but does not directly address $\text{Var}(\epsilon_{n,s}^r)$. Since $\epsilon_{n,s}^r = \epsilon_{n,s}^a + (b_{n,s} - \beta_s H)$, bounding $\text{Var}(\epsilon_{n,s}^r)$ requires bounding $\text{Var}(b_{n,s})$. Under the RTD-based boarding model, the passenger count follows $p_{n,s} \sim \text{Poisson}(\lambda_s h_{n,s}^r)$, so $\text{Var}(b_{n,s})$ depends on $\text{Var}(h_{n,s}^r) = \text{Var}(\epsilon_{n,s}^r - \epsilon_{n-1,s}^r)$, which involves $\text{Var}(\epsilon_{n,s}^r)$ itself. The variance we seek thus appears on both sides of the bound. The following proposition resolves this self-referential coupling.

\begin{proposition}\label{prop:var_epsilon_r}
Under the conditions of Proposition~\ref{prop:stability}, if $\beta_s < \frac{1}{2}$ for all stops $s$, then
\begin{equation}\label{eq:var_eps_r_bound}
\lim_{\substack{n\to\infty \\ s\to\infty}} \text{Var}(\epsilon_{n,s}^r) \;\le\; \frac{(w^*)^2-\lambda_s H(\rho_s^2+\tau_s^2)}{4\beta_s^2} \;<\; \infty,
\end{equation}
where $w^*$ is the unique positive root of
\begin{equation}\label{eq:w_quadratic}
(1-4\beta_s^2)\,w^2-8\beta_s^2\sqrt{\text{Var}(\epsilon_{n,s}^a)}\,w-\bigl[4\beta_s^2\,\text{Var}(\epsilon_{n,s}^a)+\lambda_s H(\rho_s^2+\tau_s^2)\bigr]=0,
\end{equation}
and $\text{Var}(\epsilon_{n,s}^a)$ is the limiting arrival-deviation variance bounded in Proposition~\ref{prop:stability}.
\end{proposition}
\begin{proof}
	Please refer to Appendix~\ref{apdx:proof_prop_var_epsilon_r}.
\end{proof}

\begin{remark}
	The condition $\beta_s < 1/2$ is mild. In practice, $\beta_s$ typically ranges between $0.01$ and $0.1$ \citep{xuan2011dynamic}, well below the threshold. If boarding depended on the arrival headway instead of the RTD headway, as in \citet{xuan2011dynamic}, the condition would not be needed.
\end{remark}

\section{RTD-based Nonlinear Control}\label{sec:nonlinear_modification}

Section~\ref{sec:nonlinear_general_form} describes the nonlinear control law and introduces its special cases. Section~\ref{sec:nonlinear_law} analyzes one special case, the SC, a one-parameter law that \citet{xuan2011dynamic} optimized in closed form and showed to be near-optimal among linear controls. Section~\ref{sec:finite_horizon_stability} describes how the ramp function rules out infinite-horizon stability and instead establishes finite-horizon probabilistic stability. Section~\ref{sec:required_slack} then quantifies the slack $D$ needed to achieve stability and the resulting bound on the schedule deviation.

\subsection{General formulation of the RTD-based nonlinear control}\label{sec:nonlinear_general_form}

The linear RTD control law~\eqref{eq:linear_rtd_hold} requires $E_s[l_{n,s}]$ to be set conservatively large, as in \citet{xuan2011dynamic}, so that the prescribed hold stays nonnegative with high probability; the contraction mapping proof in Proposition~\ref{prop:stability} assumes nonnegativity always holds. In practice, however, negative holds do arise occasionally and must be truncated to zero, since a bus can never be held for a negative amount of time. This amounts to applying the ramp function $[x]^{+}=\max\{0,x\}$ to the control law. Once this truncation is accepted as part of the control, $E_s[l_{n,s}]$ no longer needs to be set large enough to guarantee nonnegativity; we can therefore replace it with $D_s$:
\begin{equation}\label{eq:nonlinear_general}
	l_{n,s} = \big[D_s - \epsilon_{n,s}^r + F_{n,s}\big]^{+},
\end{equation}
where $D_s$ is a free, tunable control parameter alongside the $f_i$'s, governing the trade-off between holding cost and deviation control.\par

Because $[\cdot]^{+}$ does not change the coefficients $f_i$, the four established control families still apply to the nonlinear law, now in RTD form: FHC sets $f_0^r=1-\gamma_F$, $f_1^r=\gamma_F$, $\gamma_F\in(0,1]$; BHC sets $f_{-1}^r=\gamma_B$, $f_0^r=1-\gamma_B$, $\gamma_B\in(0,1)$; TWHC sets $f_{-1}^r=f_1^r=\gamma_T$, $f_0^r=1-2\gamma_T$, $\gamma_T\in(0,0.5]$; and SC sets $f_0^r=1-\alpha$, $\alpha\in(0,1]$. All other coefficients are zero, and $\alpha,\gamma_F,\gamma_B,\gamma_T$ are the family-specific coefficients.\par

%The arrival-based forms include a dwell term $\beta_s(H-h_{n,s}^a)$; the RTD forms omit it because $\epsilon_{n,s}^r$ already incorporates the dwell time $b_{n,s}$.

Under the nonlinear control law, $E_s[l_{n,s}] \neq D_s$ in general because the truncation suppresses negative holds. Since $E_s[l_{n,s}]$ is required for the schedule~\eqref{eq:schedule_arrival_time} but no longer admits a closed form, it must be determined numerically. A natural approach is to iterate: start from an initial guess (e.g., $E_s[l_{n,s}]=D_s$), simulate the bus dynamics, recompute $E_s[l_{n,s}]$ from the simulated holding times, and repeat. The gap between $D_s$ and $E_s[l_{n,s}]$ is typically small, and convergence was observed within a few iterations in all our experiments. In fact, simply setting $E_s[l_{n,s}]=D_s$ in the schedule without any iteration already yields good performance; the major findings reported in Sections~\ref{sec:homogeneous_corridor} and~\ref{sec:case_study} remain unaffected. 

%FUTURE: Nevertheless, the iterative correction is adopted in all numerical experiments for completeness. 
%FUTURE: The theoretical implications of the gap are addressed in Section~\ref{sec:required_slack}. 

Under the linear control law, Proposition~\ref{prop:stability} guarantees bounded variance because every deviation is contracted by the factor $\bar{F}^a=\sum_i|f_i^a|<1$. Truncation breaks this contraction for large deviations, because when a bus is severely delayed the hold is clipped to zero and the deviation is reduced by at most $D_s$ instead of multiplied by $\bar{F}^a$. We therefore re-examine stability for the RTD-based SC in the remainder of this section, and show that stability holds in a probabilistic, finite-horizon sense. 

%We also find that the slack $D_s$ needed for this probabilistic stability is much smaller than the conservative slack the linear law uses to keep holds nonnegative.\par

\subsection{Nonlinear RTD-based SC}\label{sec:nonlinear_law}

Setting $f_0^r=1-\alpha$ and all other coefficients to zero in~\eqref{eq:nonlinear_general} gives the RTD-based nonlinear SC:
\begin{equation}\label{eq:nonlinear_sc}
	l_{n,s} = \max\!\big\{0,D_s - \alpha\,\epsilon_{n,s}^r\big\}, \qquad \alpha \in (0,1],
\end{equation}
where $\alpha$ sets how strongly the hold responds to the current deviation. At $\alpha=1$, the law becomes $l_{n,s}=[D_s-\epsilon_{n,s}^r]^+$, the traditional schedule-based holding rule that releases late buses immediately and holds early buses until their scheduled departure time. As $\alpha\to 0$, the hold approaches a constant $D_s$ independent of the bus's current deviation; deviations are then no longer contracted and their variance grows without bound.

%In the linear regime where the truncation is inactive ($\alpha\epsilon_{n,s}^r\le D_s$), Proposition~\ref{prop:stability} gives an upper bound $\sigma^2/(1-(1-\alpha)^2)$ on the limiting variance, which tightens as $\alpha$ grows.\par

Substituting~\eqref{eq:nonlinear_sc} into~\eqref{eq:recursive_arrival_with_rtd} yields a single-bus recursion with two modes:
\begin{itemize}
	\item \textbf{Mode L} ($\alpha\epsilon_{n,s}^r \leq D_s$, when the bus is moderately delayed or earlier than the slack-added schedule): $l_{n,s} = D_s-\alpha\epsilon_{n,s}^r$ and the case degenerates to the linear form. Eq.~\eqref{eq:recursive_arrival_with_rtd} becomes:
	\begin{equation}
		\epsilon_{n,s+1}^a = (1-\alpha)\,\epsilon_{n,s}^r + (D_s-E_s[l_{n,s}]) + v_{n,s+1}.
	\end{equation}
	\item \textbf{Mode N} ($\alpha\epsilon_{n,s}^r > D_s$, when the bus is largely delayed): $l_{n,s} = 0$. Eq.~\eqref{eq:recursive_arrival_with_rtd} becomes:
	\begin{equation}
		\epsilon_{n,s+1}^a = \epsilon_{n,s}^r - E_s[l_{n,s}] + v_{n,s+1}.
	\end{equation}
\end{itemize}

These two modes can be unified as:
\begin{equation}\label{eq:evolve_same_bus}
	\epsilon_{n,s+1}^a = \phi(\epsilon_{n,s}^r) + (D_s - E_s[l_{n,s}]) + v_{n,s+1},
\end{equation}
where 
\begin{equation}\label{eq:phi_def}
	\phi(x) = \begin{cases} (1-\alpha)x & x \leq D_s/\alpha; \\[3pt] x - D_s & x > D_s/\alpha. \end{cases}
\end{equation}
It is easy to verify that $\phi$ has the following four properties: (i) $\phi$ is continuous, non-decreasing, and piecewise linear with slopes $(1-\alpha)$ and $1$; (ii) $\phi$ is Lipschitz-1, $|\phi(x) - \phi(y)| \leq |x - y|$; (iii) $\phi(x) < x$ for all $x > 0$; and (iv) $\phi(x) \geq (1-\alpha)\,x$ for all $x$.

\begin{remark}\label{rmk:rtd_noise}
In Mode~L, the RTD control acts on $\epsilon_{n,s}^r$, which already includes the realized dwell and hence the boarding noise $\eta_{n,s}$, so the $(1-\alpha)$ contraction also reduces $\eta_{n,s}$. An arrival-based control acts on $\epsilon_{n,s}^a$, to which $\eta_{n,s}$ is added only after arrival, so it cannot reduce this noise. This is one reason RTD outperforms arrival-based control under stochastic boarding. Section~\ref{sec:homo_rtd_impact} confirms this numerically.
\end{remark}

%Intuitively, Mode L provides exponential contraction (factor $1-\alpha$) that dominates Gaussian noise in expectation, just as in the linear case. Mode N, however, provides only additive contraction by $D_s$, which is insufficient to counterbalance the unbounded tails of Gaussian noise over an infinite horizon.

%One might ask whether classical Foster–Lyapunov techniques could recover a global moment bound. The standard approach requires a Lyapunov function $V$ satisfying $E[V(\epsilon_{s+1})|\epsilon_s] \leq \gamma V(\epsilon_s)+C$ for some $\gamma<1$ and $C<\infty$. In Mode L, the quadratic $V(x)=x^2$ contracts at rate $(1-\alpha)^2$, but in Mode N the slope of $\phi$ equals 1, so $V$ does not contract — the drift condition fails for large deviations. Constructing a non-quadratic Lyapunov function that accommodates both modes while the noise has unbounded support remains an open challenge, which motivates our finite-horizon approach.

Eq.~\eqref{eq:evolve_same_bus} describes how a single bus's arrival deviation evolves from stop to stop, but it takes $\epsilon_{n,s}^r$ as a given input. To turn this into a stability analysis, two issues must be addressed. First, under the realistic boarding model of Section~\ref{sec:actual_bus_motion}, the dwell time of bus $n$ depends on the passenger count accumulated since bus $n-1$'s RTD time, so $\epsilon_{n,s}^r$ is coupled to the preceding bus's state $\epsilon_{n-1,s}^r$. Stability of one bus cannot be analyzed in isolation from its predecessor. Second, Eq.~\eqref{eq:evolve_same_bus} maps $\epsilon_{n,s}^r$ to $\epsilon_{n,s+1}^a$, so the recursion is open. Both issues are resolved by the coupled form~\eqref{eq:epsilon_evolve_r_coupled} derived in Section~\ref{sec:schedule_deviation}, $\epsilon_{n,s}^r = (1+\hat{\beta}_s)\,\epsilon_{n,s}^a - \hat{\beta}_s\,\epsilon_{n-1,s}^r + \eta_{n,s}$, which expresses $\epsilon_{n,s}^r$ through $\epsilon_{n,s}^a$ and the predecessor's deviation $\epsilon_{n-1,s}^r$; stability is therefore analyzed across buses rather than for one bus in isolation.

\subsection{Finite-horizon stability of the nonlinear SC}\label{sec:finite_horizon_stability}

\subsubsection{Why infinite-horizon stability fails}

Under the linear control (Proposition~\ref{prop:stability}), the contraction coefficient $\bar{F}^a<1$ acts uniformly on all deviations, yielding bounded variance over an infinite horizon. The nonlinear truncation~\eqref{eq:nonlinear_sc} breaks this global contraction: in Mode~L the rate is $1-\alpha<1$, but in Mode~N the map $\phi$ has slope~$1$ and reduces deviations by only a constant~$D_s$ per step. Because Gaussian noise has unbounded support, the process enters Mode~N infinitely often, and by the Borel--Cantelli lemma any fixed threshold is eventually crossed. This is a genuine feature of the nonlinear system, but it is practically irrelevant: bus routes have finite length and buses are reset at terminals. The appropriate stability notion is therefore a \emph{finite-horizon probabilistic} one: for any confidence level~$1-\xi$ and route length~$S$, one can choose a slack~$D$ large enough to keep deviations bounded with probability at least~$1-\xi$.

\subsubsection{Probabilistic stability bound}

We use a single control coefficient $\alpha$ and a common slack $D_s\equiv D$ at every stop, so that the control is set by the single pair $(\alpha,D)$. We first bound the arrival deviations (Proposition~\ref{thm:stability}), and then transfer the bound to the RTD deviations (Proposition~\ref{thm:stability_rtd}).

\begin{proposition}[Finite-horizon probabilistic stability: arrival deviations]\label{thm:stability}
Let $0<\beta_s<\alpha\leq1$ for all $s$, with $\beta:=\max_s\beta_s$ and $\hat{\beta}:=\beta/(1-\beta)$, independent $v_{n,s+1}\sim N(0,\sigma_s^2)$ with $\sigma:=\max_s\sigma_s$, boarding times with stop-independent mean~$\tau$ and standard deviation~$\rho$, and a finite moment-generating function near zero, so that the local Bernstein bound of Lemma~\ref{lem:mgf} (with route-level boarding noise $\sigma_b:=\max_s\sigma_{b,s}$) holds with some parameter $\delta>0$; and let $S < \infty$. Then for every $\xi > 0$, there exist $D^{*}(S,\xi)>0$ and $M(S,\xi)<\infty$ such that for every $D \geq D^{*}(S,\xi)$:
\begin{equation}\label{eq:thm_arrival}
	\sup_{n\geq 1}\;\sup_{0\leq s\leq S}\;\Pr\!\big[|\epsilon_{n,s}^a| > M(S,\xi)\big] < \xi.
	\end{equation}
\end{proposition}

\begin{proof}
See Appendix~\ref{apdx:proof_stability}.
\end{proof}

\begin{remark}
The condition $\beta<\alpha$ in Proposition~\ref{thm:stability} ensures the closed-loop contraction. This is easily met in practice, since our experiments find $\alpha$ between $0.7$ and $1$ to perform best (Section~\ref{sec:homo_nonlinear_schedule}), whereas $\beta$ is typically only $0.01$ to $0.1$. Corollary~\ref{cor:required_slack} characterizes $D^{*}(S,\xi)$ and upper-bounds $M(S,\xi)$ explicitly in terms of it; the bound $M(S,\xi)$ applies to every deployed slack $D\geq D^{*}(S,\xi)$.
\end{remark}

The RTD deviation $\epsilon_{n,s}^r$ differs from $\epsilon_{n,s}^a$ by the dwell-time deviation, which is controlled by the same events plus a bound on the boarding noise at that stop.

\begin{proposition}[Finite-horizon probabilistic stability: RTD deviations]\label{thm:stability_rtd}
Under the conditions of Proposition~\ref{thm:stability}, if $D\geq D^{*}(S,\xi)$, then there exists $M^r(S,\xi)<\infty$ such that
\begin{equation}\label{eq:thm_rtd}
\sup_{n\geq 1}\;\sup_{0\leq s\leq S}\;\Pr\!\big[|\epsilon_{n,s}^r| > M^r(S,\xi)\big] < \xi.
\end{equation}
\end{proposition}

\begin{proof}
See Appendix~\ref{apdx:proof_stability_rtd}.
\end{proof}

\subsection{Required slack $D$}\label{sec:required_slack}
 
The proofs of Propositions~\ref{thm:stability} and~\ref{thm:stability_rtd} (Appendices~\ref{apdx:proof_stability} and~\ref{apdx:proof_stability_rtd}) yield an explicit lower bound on the slack $D$ needed to achieve a target failure probability~$\xi$ over $S$ stations, which we collect in the following corollary.

\begin{corollary}[Required slack and schedule deviation bound]\label{cor:required_slack}
Under the conditions of Propositions~\ref{thm:stability} and~\ref{thm:stability_rtd}, let
\begin{equation}\label{eq:C0}
\mu\;\triangleq\;\frac{\alpha-\beta}{1-\beta},\qquad C_0\;\triangleq\;\frac{\mu\hat{\beta}}{2(\mu+\hat{\beta})}.
\end{equation}
Define, as functions of the route length $S$ and target failure probability $\xi$,
\begin{align}
K^- &\;\triangleq\; \frac{(1-\alpha)\beta H}{\alpha}+\beta H+\frac{\sigma}{\sqrt{\alpha(2-\alpha)}}\,\bar{\Phi}^{-1}\!\Big(\frac{\xi}{3(S+1)}\Big),\label{eq:cor_Kminus}\\
\Lambda_{S,\xi} &\;\triangleq\; \frac{1}{\mu}\,\ln\frac{1}{1-(\xi/3S)^{\hat{\beta}}}+\frac{1}{\hat{\beta}}\,\ln\frac{1}{1-(\xi/3S)^{\mu}}.\label{eq:cor_Lambda}
\end{align}
Here $\bar{\Phi}^{-1}$ is the inverse of the standard normal survival function $\bar{\Phi}(x)=1-\Phi(x)$. Then the bounds~\eqref{eq:thm_arrival} and~\eqref{eq:thm_rtd} hold for every slack $D\geq D^{*}$, where $D^{*}$ is the unique positive root of
\begin{equation}\label{eq:slack_stoch}
C_0\,\frac{\big(D/\hat{\beta}-\alpha K^-/\mu\big)^2}{\sigma^2+(1+\delta)\,\sigma_b^2\,(1-\beta)\big(H+D/\beta\big)}\;=\;\ln\!\left(\frac{3S}{\xi}\right)+\Lambda_{S,\xi}.
\end{equation}
For deterministic boarding ($\rho=0$, hence $\sigma_b=0$), the factor $(1+\delta)\sigma_b^2$ vanishes and $D^{*}$ has the closed form
\begin{equation}\label{eq:slack_det}
D^{*}(S,\xi)\;=\;\hat{\beta}\!\left[\frac{\alpha\,K^-}{\mu}+\frac{\sigma}{\sqrt{C_0}}\,\sqrt{\ln\!\left(\frac{3S}{\xi}\right)}\right].
\end{equation}
In either case the required slack grows only as $\sqrt{\ln S}$ in the route length. For stochastic boarding $\delta$ changes it by only a few percent, since it enters only through the factor $(1+\delta)\sigma_b^2$. Moreover, with $\kappa:=(\mu+2\hat{\beta})/(2(\mu+\hat{\beta}))$, the bound $M(S,\xi)$ of Proposition~\ref{thm:stability} satisfies
\begin{equation}\label{eq:cor_M_explicit}
M(S,\xi)\;\le\;\max\Big\{\,K^--\beta H,\ \ \frac{\kappa}{\hat{\beta}}\,D^{*}(S,\xi)-\frac{\kappa\alpha-(1-\alpha)\hat{\beta}}{\mu}\,K^-\,\Big\},
\end{equation}
whose second argument is affine in the required slack $D^{*}(S,\xi)$ with slope $\kappa/\hat{\beta}$.
\end{corollary}
\begin{proof}
The explicit condition~\eqref{eq:slack_stoch} is derived in Appendix~\ref{apdx:crossing} (Corollary~\ref{cor:crossing_route}). Its root is the slack threshold $D^{*}(S,\xi)$ of Propositions~\ref{thm:stability} and~\ref{thm:stability_rtd}, which then give~\eqref{eq:thm_arrival} and~\eqref{eq:thm_rtd}. The bound~\eqref{eq:cor_M_explicit} is derived in Appendix~\ref{apdx:proof_stability}, Eqs.~\eqref{eq:emax_affine}--\eqref{eq:M_scaling}.
\end{proof}

\begin{remark}
The two arguments of the maximum in~\eqref{eq:cor_M_explicit} bound the two ways a bus deviates. The first caps how far \emph{ahead} of schedule a bus runs. It is set by the travel-time noise alone, since holding can only delay a bus, not advance it. The second caps how far \emph{behind} it falls and scales with the required slack $D^{*}(S,\xi)$, which is large only when the control problem is hard, so a large $M$ reflects an inherently difficult setting. Because both $K^-$ and $D^{*}$ grow only as $\sqrt{\ln(S/\xi)}$, the bound $M(S,\xi)$ stays modest even on long routes and for small~$\xi$.
\end{remark}
 
\paragraph{Numerical illustration.} Consider a typical route with boarding intensity $\beta=0.1$, travel-time noise $\sigma=50$\,s, headway $H=600$\,s, control coefficient $\alpha=0.9$, target $\xi=0.01$, and $S=40$ stops. The linear Simple Control of \citet{xuan2011dynamic} adds a three-standard-deviation buffer $3\sigma_D$ to the schedule to avoid negative holds, with $\sigma_D^2=\sigma^2[(1+\beta-f_0)^2+\beta^2]/(1-f_0^2)$ and $f_0=1-\alpha$, giving $3\sigma_D\approx152$\,s. Our required slack is smaller, $D^{*}\approx117$\,s by~\eqref{eq:slack_stoch}. However, the deviation bound we certify is larger than that buffer. By~\eqref{eq:cor_M_explicit}, $M\approx443$\,s.

The larger $M$ does not mean our bound is loose. Xuan's $\pm 3\sigma_D$ bounds the deviations only while the control stays feasible, that is, while it never calls for a negative hold. But with unbounded travel-time noise, a large delay can eventually leave a bus so far behind schedule that the linear control would need a negative hold to bring it back. Since a hold cannot be negative, it is truncated to zero (Section~\ref{sec:finite_horizon_stability}) and the deviation passes $\pm 3\sigma_D$. Our bound $M$ also covers these truncated cases, so it exceeds $3\sigma_D$ while remaining valid throughout, whereas the slack we require stays below $3\sigma_D$.
 
\paragraph{On the gap between $D$ and $E[l_{n,s}]$.} The stability analysis treats $D$ as a fixed control offset and derives deviation bounds as functions of~$D$. It does not require $D=E[l_{n,s}]$. To see this, note that the recursion~\eqref{eq:evolve_same_bus} is derived by substituting~\eqref{eq:nonlinear_sc} into~\eqref{eq:recursive_arrival_with_rtd}, where $D$ enters as the control offset directly and $E[l_{n,s}]$ does not appear. The contraction and supermartingale arguments depend only on the dynamics of the recursion, not on the schedule's absolute position. Consequently, Propositions~\ref{thm:stability} and~\ref{thm:stability_rtd} hold for any fixed~$D$; the gap $E[l_{n,s}]-D$ merely shifts the mean of the deviation process without affecting the tail bounds. Moreover, Mode~N activates with probability exponentially small in $D^2/\sigma_{\text{eff}}^2$, so this gap is negligible for practical values of~$D$.

\section{Numerical experiments on an idealized homogeneous route}\label{sec:homogeneous_corridor}
In this section, we simulate a homogeneous bus route using an in-house, event-based simulation program that faithfully reproduces the bus motion model of Section~\ref{sec:motion_model}. A homogeneous route shares the same parameters at every stop, namely $\lambda_s=\tilde\lambda$, $\tau_s=\tilde\tau$, $\rho_s=\tilde\rho$, $\sigma_s=\tilde\sigma$, and $D_s=\tilde D$ for all $s$. This idealized homogeneous case allows us to investigate how realistic passenger boarding (Section~\ref{sec:homo_real_impact}), RTD-based control (Section~\ref{sec:homo_rtd_impact}), and the nonlinear truncation of negative holds (Sections~\ref{sec:homo_nonlinear_schedule} and \ref{sec:homo_nonlinear_headway}) affect the control performance, and to reveal general findings on how the effects vary with key operating factors. (Simulations on a real-world bus route to be presented in Section~\ref{sec:case_study} confirm the outcomes on the homogeneous route.) Boarding times are assumed to be normally distributed with mean $\tilde\tau=2$\,s and standard deviation $\tilde\rho=0.5$\,s. $H$ is fixed at 10\,min. Note that the value of $c_{s+1}$ does not affect the results. Each simulation run involves 5000 buses serving a route with 12 stops, and at least 10 runs were executed to ensure the reported metrics had stabilized.\par

An optimal holding method should balance service reliability and holding cost, yielding a Pareto front. Other key metrics, such as passenger wait time and in-vehicle travel time \citep{eberlein2001holding,bian2020optimization}, are closely linked to these objectives. In this paper, we evaluate service reliability through both headway regularity and schedule adherence. At stop $s$, headway regularity is measured by the standard deviation of the arrival headway $h_{n,s}^a$ across buses in a single simulation run. Schedule adherence is measured by the mean absolute value of the arrival schedule deviation $\epsilon_{n,s}^a$ across buses in the same run.

\subsection{Simplified dwell modeling overpredicts achievable reliability}\label{sec:homo_real_impact}

\begin{figure}[ht!]
    \centering
    \includegraphics[scale=0.6]{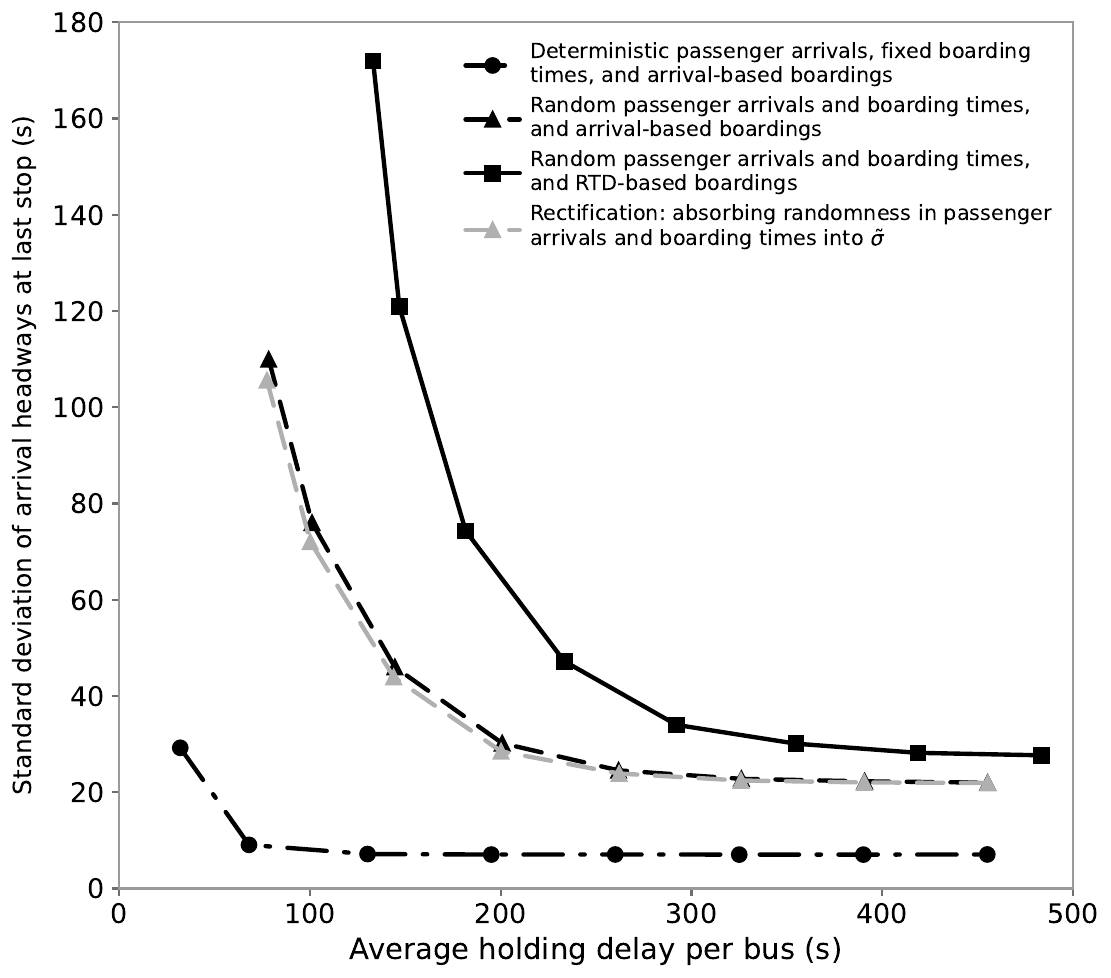}
    \caption{Impacts of random and realistic boarding processes on control performance on the homogeneous route with $\tilde\lambda=5$~passengers/min and $\tilde\sigma=5$~s.}\label{fig:realistic_impacts}
\end{figure}

We first look at the modeling side and investigate how the previously oversimplified dwell process biases the predicted control performance. Fig.~\ref{fig:realistic_impacts} plots the standard deviation of arrival headways at the last stop against the average holding delay per bus under the arrival-based nonlinear SC strategy with $\alpha=1$, where three black curves successively add realism to the boarding process. (i)~The black dash-dotted line represents the simplified model commonly adopted in previous studies (e.g., \citealp{daganzo2009headway,xuan2011dynamic}): passenger arrivals at the stop follow a deterministic process with rate $\tilde\lambda$, passengers board with a fixed boarding time $\tilde\tau$, and only those passengers who arrive before the bus can board; (ii)~The black dashed line replaces deterministic arrivals with a Poisson process at rate $\tilde\lambda$ and draws boarding times from a normal distribution with mean $\tilde\tau$ and standard deviation $\tilde\rho$; (iii)~The black solid line further allows passengers who arrive during the dwelling process to board the same bus. Each curve is constructed by varying $\tilde D$ from 0 to 35\,s with a step size of 5\,s.\par

%We first look at the modeling side and ask how the previously oversimplified dwell process would affect the conclusions. Fig.~\ref{fig:realistic_impacts} illustrates this issue by depicting the standard deviation of arrival headways at the last stop against the average holding delay per bus under the arrival-based nonlinear SC strategy with $\alpha=1$. Different curves represent different levels of dwell-model realism. The black dash-dotted curve represents a simplified model commonly presumed in previous studies (e.g., \citealp{daganzo2009headway,xuan2011dynamic}), where passenger arrivals at the stop follow a deterministic process with rate $\lambda$, passengers board the bus with a fixed boarding time $\tau$, and only those passengers who arrive before the arrival of the bus can board the bus. The black dashed curve depicts a more realistic case where passenger arrivals follow a Poisson process with arrival rate $\lambda$ and boarding times are normally distributed with mean $\tau$ and standard deviation $\rho$. The black solid curve further incorporates the realistic boarding process where passengers arriving during the bus' dwelling process can also board that bus. Each curve is constructed by varying $D$ from 0 to 35\,s with a step size of 5\,s.\par

%!!! For the nonlinear control, since $E_s[l_{n,s}]$ is required for Eq.~\eqref{eq:schedule_arrival_time} and is different from $D_s$, its value must be determined iteratively within the simulation (possibly starting by initializing $E_s [l_{n,s}]=D_s)$ to accurately represent bus dynamics.\par

In Fig.~\ref{fig:realistic_impacts}, the deterministic model (black dash-dotted curve) suggests that a standard deviation of arrival headways as low as 29.2\,s can be achieved with only about 32\,s of average holding per bus. Once Poisson arrivals and random boarding times are introduced (black dashed curve), reaching a comparable reliability level requires roughly 198\,s of holding, a sixfold increase. Adding RTD-based boarding counts (black solid curve) raises this to about 340\,s. The solid curve lies well above the dashed curve throughout, and the gap is largest at low holding budgets where the deterministic model is most optimistic. Oversimplified dwell models can therefore substantially overstate the reliability achievable for a given holding cost.\par

%!!! While some simulation models in the literature (e.g., \citealp{dai2019predictive}) have incorporated the aforementioned realistic passenger arrival and boarding processes, analytical models have yet to consider these realistic features. It is important to recognize that analytical models retain their advantage in their capacity to generate general insights into system stability (see e.g., Proposition \ref{prop:stability}) and facilitate the study of optimal control, which simulation models cannot provide.\par

The grey dashed curve in Fig.~\ref{fig:realistic_impacts} tests the rectification scheme proposed in Section~\ref{sec:xuan_arrival}, which absorbs the randomness in passenger arrivals and boarding times into the travel time variation term and treats them as deterministic after absorption. This curve closely tracks the black dashed curve, indicating that the rectification scheme effectively compensates for the boarding randomness.\par

The same qualitative pattern persists across operating regimes and across other choices of the control coefficient $\alpha$: the error from oversimplifying the boarding process is most pronounced when $\tilde\lambda$ is high and $\tilde\sigma$ is small (e.g., high-demand corridors with dedicated bus lanes), and is much milder when travel-time noise dominates. The supporting sensitivity results appear in Appendix~\ref{apdx:dwell_sensitivity}.

\subsection{RTD-based control Pareto-dominates arrival-based control}\label{sec:homo_rtd_impact}

\begin{figure}[ht!]
    \centering
    \begin{subfigure}[t]{0.49\columnwidth}
        \includegraphics[width=\columnwidth]{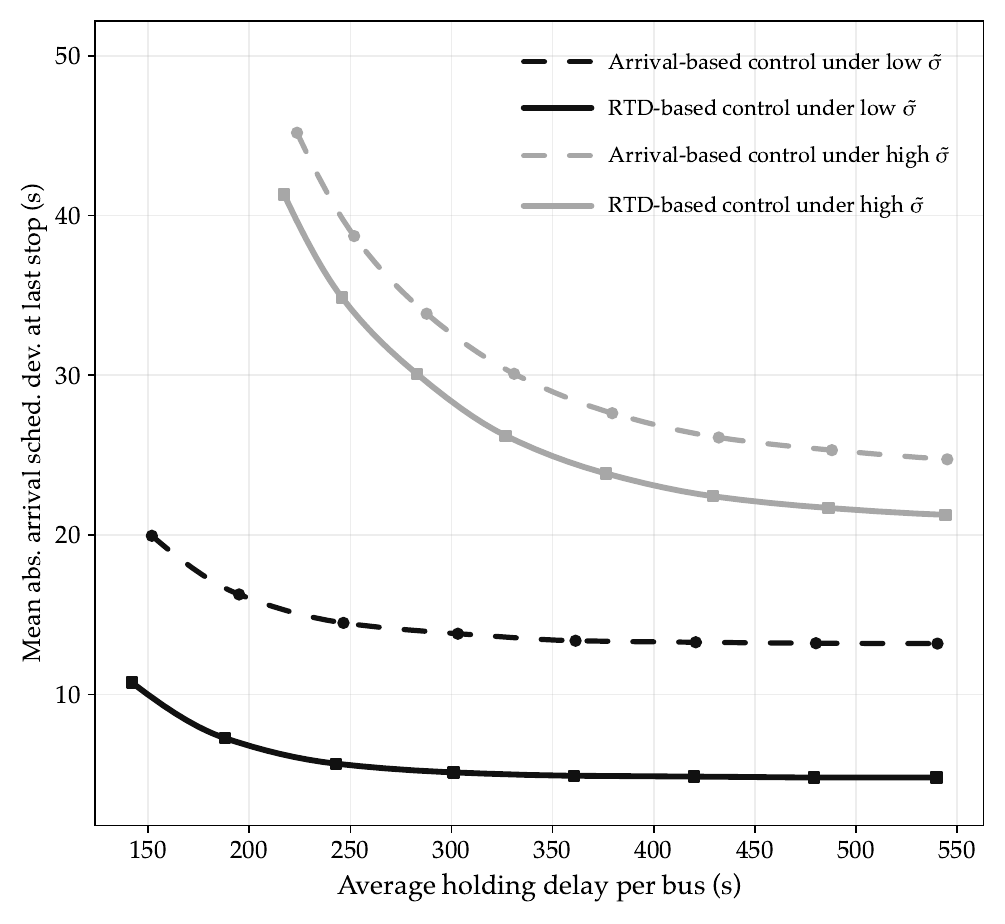}
        \caption{Schedule adherence.}
        \label{fig:rtd_impact_high_demand_schedule_deviation}
    \end{subfigure}
    \begin{subfigure}[t]{0.49\columnwidth}
        \includegraphics[width=\columnwidth]{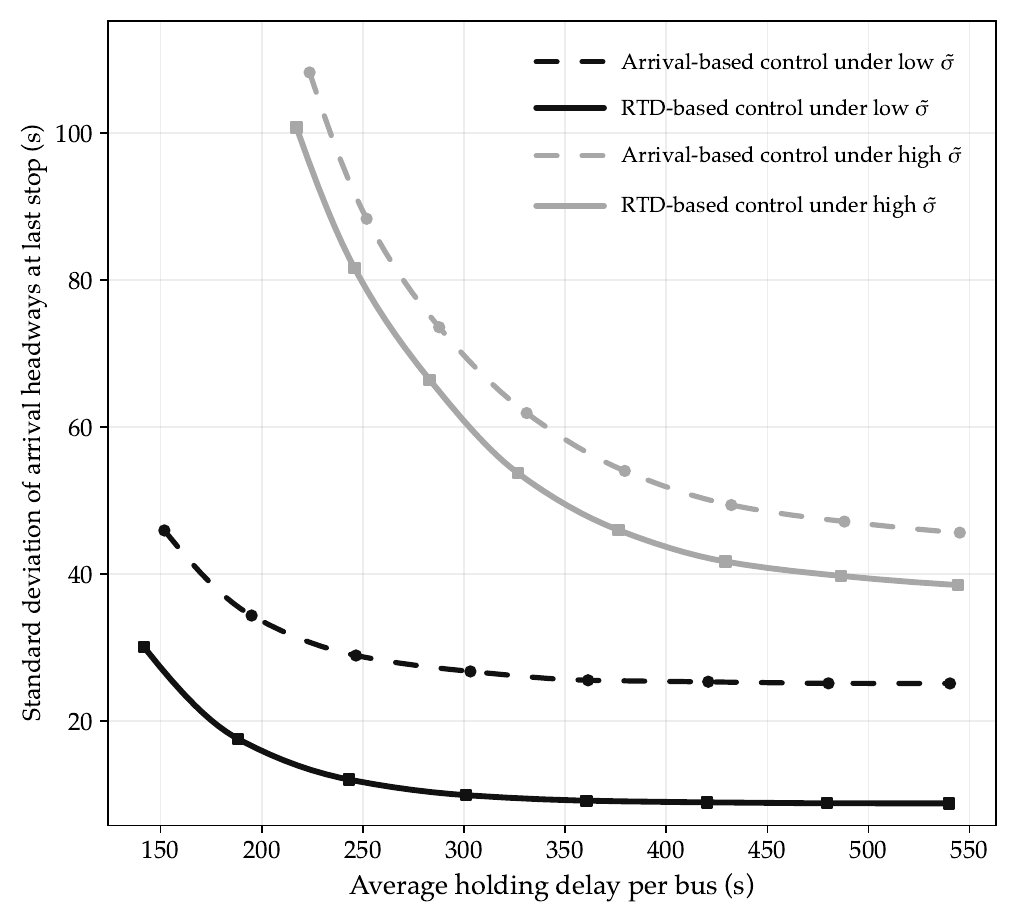}
        \caption{Headway regularity.}
        \label{fig:rtd_impact_high_demand_headway_std}
    \end{subfigure}\\
    \caption{Benefits of RTD-based control for schedule adherence and headway regularity under high passenger demand using the SC strategy.}\label{fig:rtd_impact_high_demand}
\end{figure}

\begin{figure}[ht!]
    \centering
    \begin{subfigure}[t]{0.49\columnwidth}
        \includegraphics[width=\columnwidth]{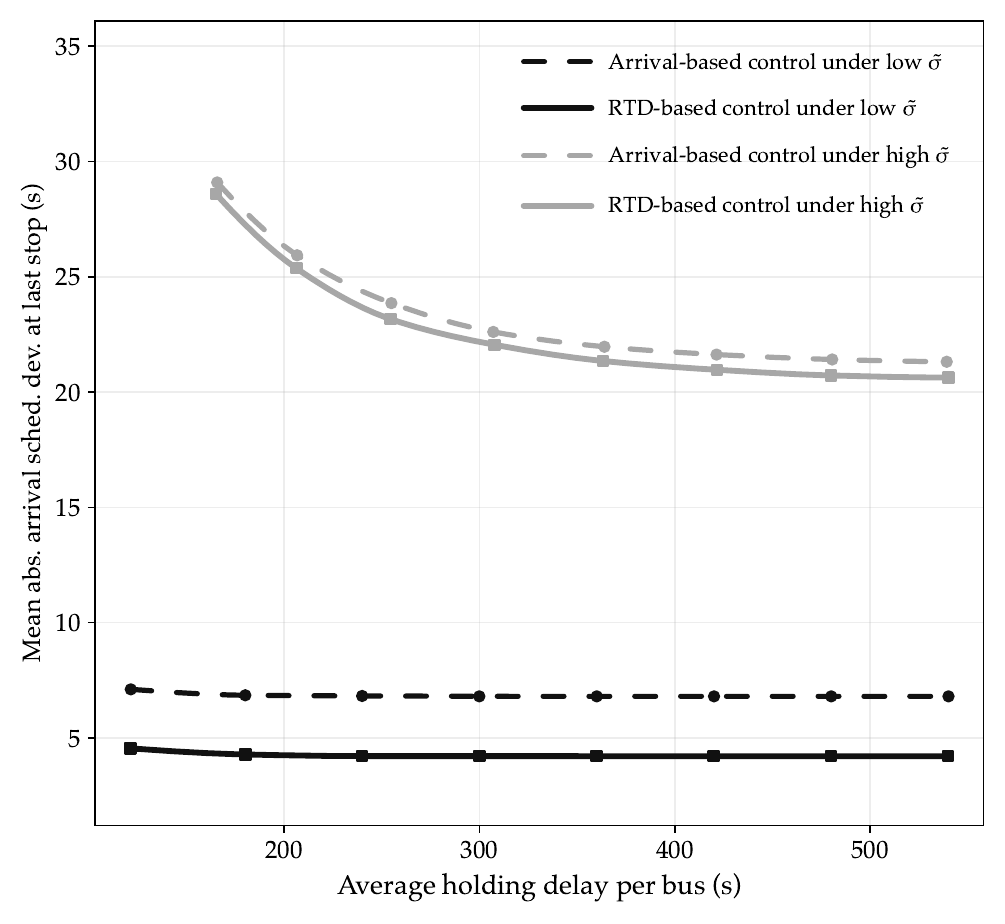}
        \caption{Schedule adherence.}
        \label{fig:rtd_impact_low_demand_schedule_deviation}
    \end{subfigure}
    \begin{subfigure}[t]{0.49\columnwidth}
        \includegraphics[width=\columnwidth]{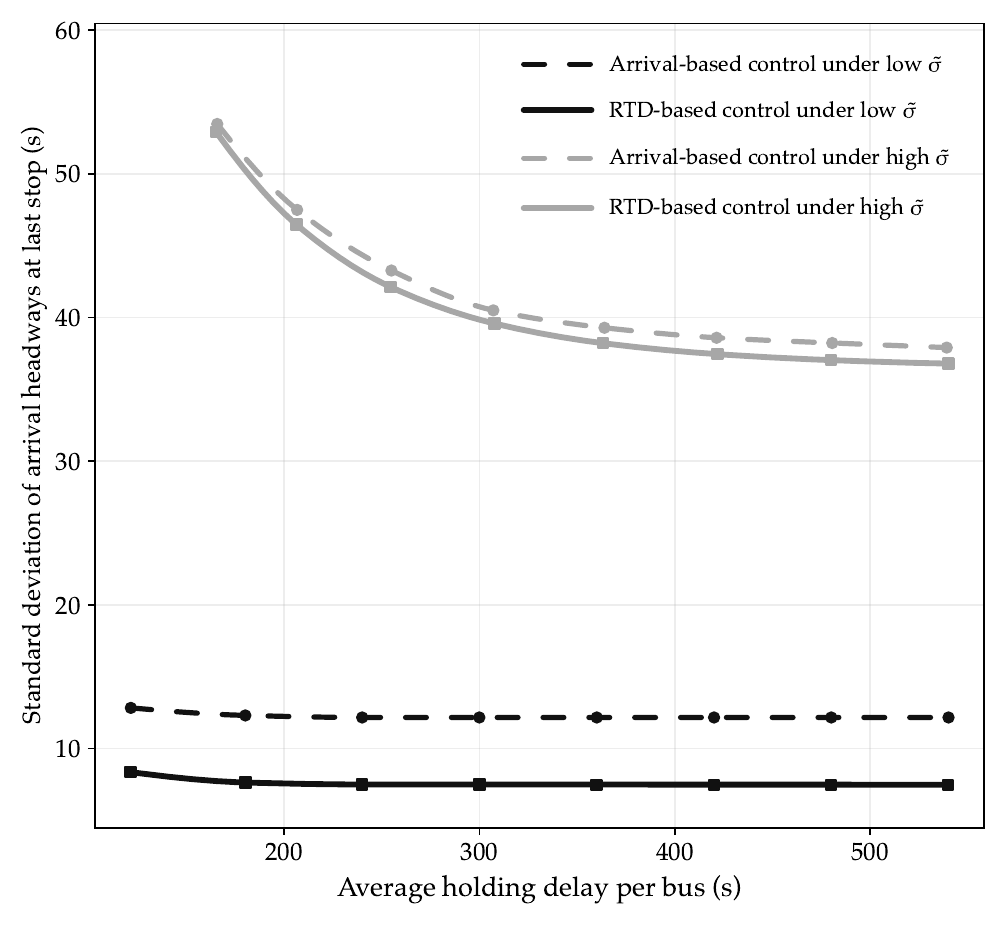}
        \caption{Headway regularity.}
        \label{fig:rtd_impact_low_demand_headway_std}
    \end{subfigure}\\
    \caption{Benefits of RTD-based control for schedule adherence and headway regularity under low passenger demand using the SC strategy.}\label{fig:rtd_impact_low_demand}
\end{figure}

We now compare RTD-based control against its arrival-based counterpart. Figs.~\ref{fig:rtd_impact_high_demand_schedule_deviation} and \subref{fig:rtd_impact_high_demand_headway_std} plot the mean absolute arrival schedule deviation and the standard deviation of arrival headways at the last stop, respectively, under high passenger demand ($\tilde\lambda=4$\,passengers/min) using the SC strategy with $\alpha=0.8$. Each figure presents both low ($\tilde\sigma=5$\,s) and high ($\tilde\sigma=25$\,s) travel time variation cases; each point on a curve corresponds to a different $\tilde D$, ranging from 10\,s to 45\,s in steps of 5\,s. Figs.~\ref{fig:rtd_impact_low_demand_schedule_deviation} and \subref{fig:rtd_impact_low_demand_headway_std} repeat the comparison under low passenger demand ($\tilde\lambda=1$\,passengers/min), with all other parameters unchanged.

Under all combinations of $\tilde\sigma$ and $\tilde\lambda$ tested (Figs.~\ref{fig:rtd_impact_high_demand} and \ref{fig:rtd_impact_low_demand}), RTD-based control Pareto-dominates its arrival-based counterpart on both metrics, consistent with Remark~\ref{rmk:rtd_noise}. The improvement is larger when $\tilde\sigma$ is lower, as seen from the wider gap between the arrival-based and RTD-based curves under low $\tilde\sigma$ in both Figs.~\ref{fig:rtd_impact_high_demand_schedule_deviation} and \subref{fig:rtd_impact_high_demand_headway_std}. This is expected: when $\tilde\sigma$ is high, arrival-headway variability is dominated by travel time variation, and the realized dwell time observed at the RTD moment matters less. The improvement is also smaller when demand is low (Figs.~\ref{fig:rtd_impact_low_demand_schedule_deviation} and \subref{fig:rtd_impact_low_demand_headway_std}), because lower demand produces smaller dwell time variations, so there is less to gain from observing the realized dwell time at the RTD moment.\par

Other choices of $\alpha$ in the SC strategy produce similar results and are omitted for brevity.

%The headway variation is calculated by first taking the standard deviation of $h_{n,s}^a$ for all buses in each simulation run and then averaging them across all stops and all simulation runs. The schedule deviation is calculated by first taking the absolute value of $\epsilon_{n,s}^a$, and then averaging them across all buses, stops, and the total simulation runs. The holding time is averaged across all buses, stops, and the 100 simulation runs.

\subsection{Traditional schedule-based holding is Pareto efficient for schedule adherence}\label{sec:homo_nonlinear_schedule}

We now compare the nonlinear SC, FHC, TWHC, and BHC under the schedule-adherence objective, with the linear SC as a benchmark. We set $\tilde\lambda=4$\,passengers/min and $\tilde\sigma=5$\,s.  We evaluate mean absolute arrival schedule deviation at the last stop against average holding delay.\par

\begin{figure}[!ht]
    \centering
    \begin{subfigure}[t]{0.49\columnwidth}
        \includegraphics[width=\columnwidth]{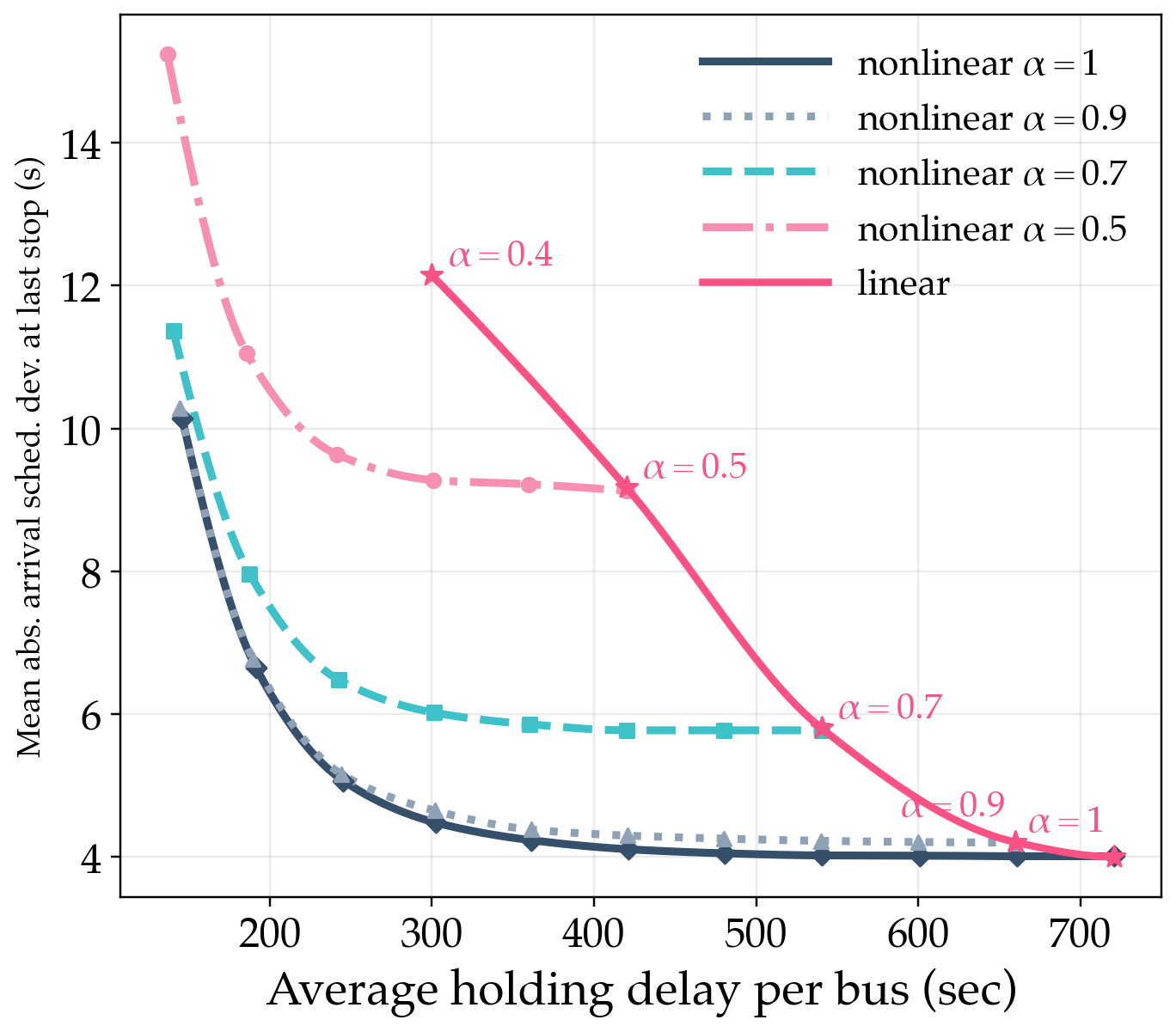}
        \caption{Nonlinear versus linear SC.}
        \label{fig:nonlinear_schedule_sc_vs_linear}
    \end{subfigure}
    \begin{subfigure}[t]{0.49\columnwidth}
        \includegraphics[width=\columnwidth]{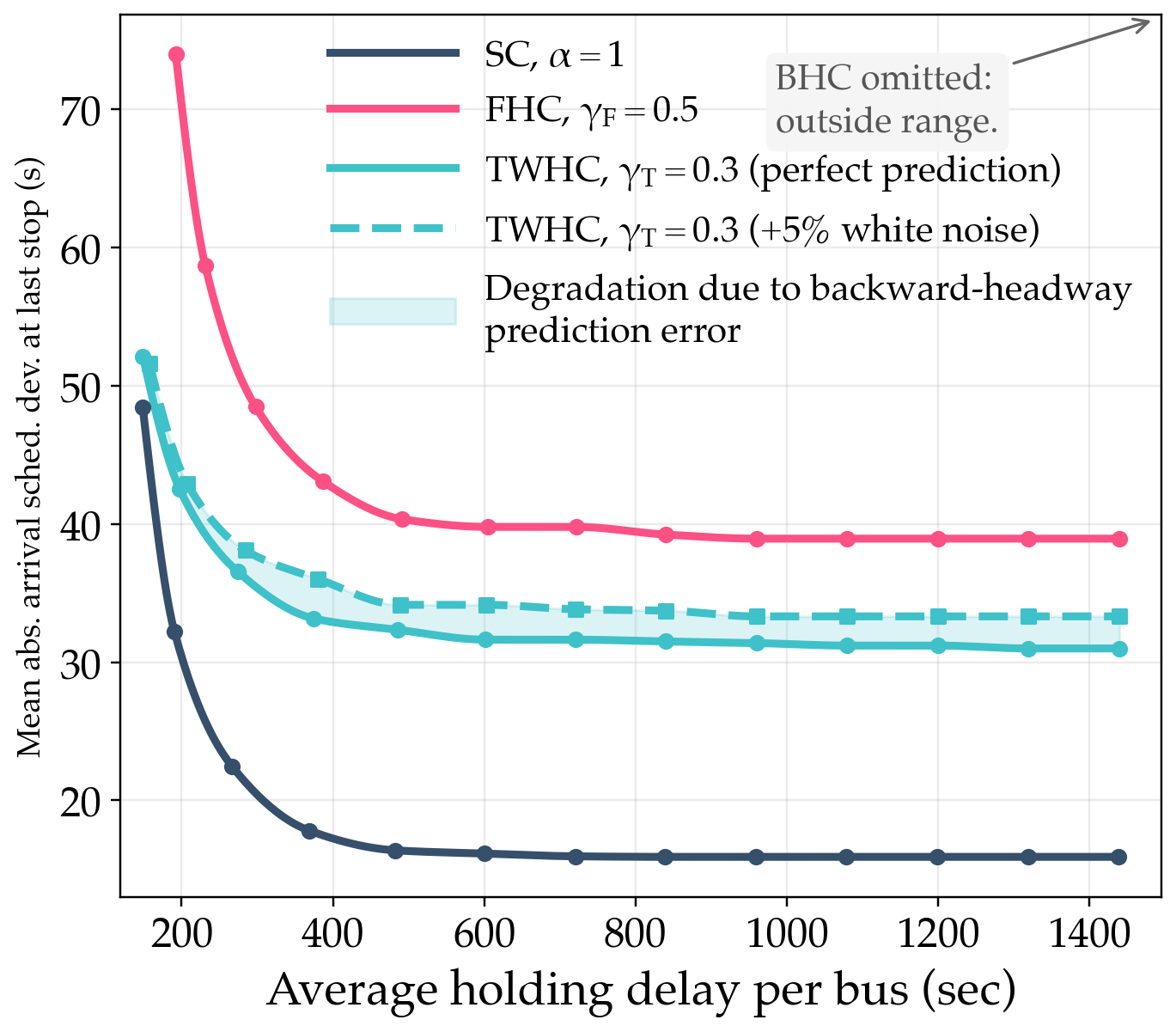}
        \caption{Representative nonlinear controls.}
        \label{fig:nonlinear_schedule_controls}
    \end{subfigure}\\
    \caption{Pareto efficiency under the schedule-adherence objective on the homogeneous route.}\label{fig:nonlinear_schedule_objective}
\end{figure}

Fig.~\ref{fig:nonlinear_schedule_objective}\subref{fig:nonlinear_schedule_sc_vs_linear} plots the nonlinear SC under different $\alpha$ values with varying $D$. The Pareto front of the linear SC \citep{xuan2011dynamic}, with $\alpha$ as the sole control parameter, is shown for comparison. Note that $\alpha=1$ corresponds to traditional schedule-based holding \citep{osuna1972control,zhao2006optimal}. The nonlinear SC achieves the same schedule-adherence levels with substantially less holding.\par

Fig.~\ref{fig:nonlinear_schedule_objective}\subref{fig:nonlinear_schedule_controls} compares representative nonlinear controls. The FHC and TWHC curves use the tuned values $\gamma_F=0.5$ and $\gamma_T=0.3$, respectively; Appendix~\ref{apdx:nonlinear_schedule_alpha_sweeps} reports the full family-specific control-coefficient sweeps for SC, FHC, TWHC and BHC used to verify these choices. Contrary to prevalent criticisms, the traditional schedule-based holding control, namely the nonlinear SC with $\alpha=1$, forms the Pareto front for the schedule-adherence objective. Both FHC and TWHC require more holding to attain the same level of schedule reliability. The Pareto front of BHC falls outside the display range. The dashed TWHC curve in Fig.~\ref{fig:nonlinear_schedule_objective}\subref{fig:nonlinear_schedule_controls} adds a 5\% Gaussian perturbation to the predicted backward headway, and the shaded band between the two TWHC curves shows the resulting performance penalty from imperfect prediction. Thus, once negative holds are truncated through the nonlinear law, traditional schedule-based holding is not merely competitive; it is the most efficient schedule-stabilizing policy among these control families.

\subsection{A two-way-looking nonlinear control improves the Pareto front under headway regularity}\label{sec:homo_nonlinear_headway}

Schedule adherence is not the only relevant objective; passengers often care more directly about headway regularity because it determines waiting time. We therefore switch the reliability metric to the standard deviation of arrival headways at the last stop while keeping the same setting.

\begin{figure}[!t]
    \centering
    \begin{subfigure}[t]{0.49\columnwidth}
        \includegraphics[width=\columnwidth]{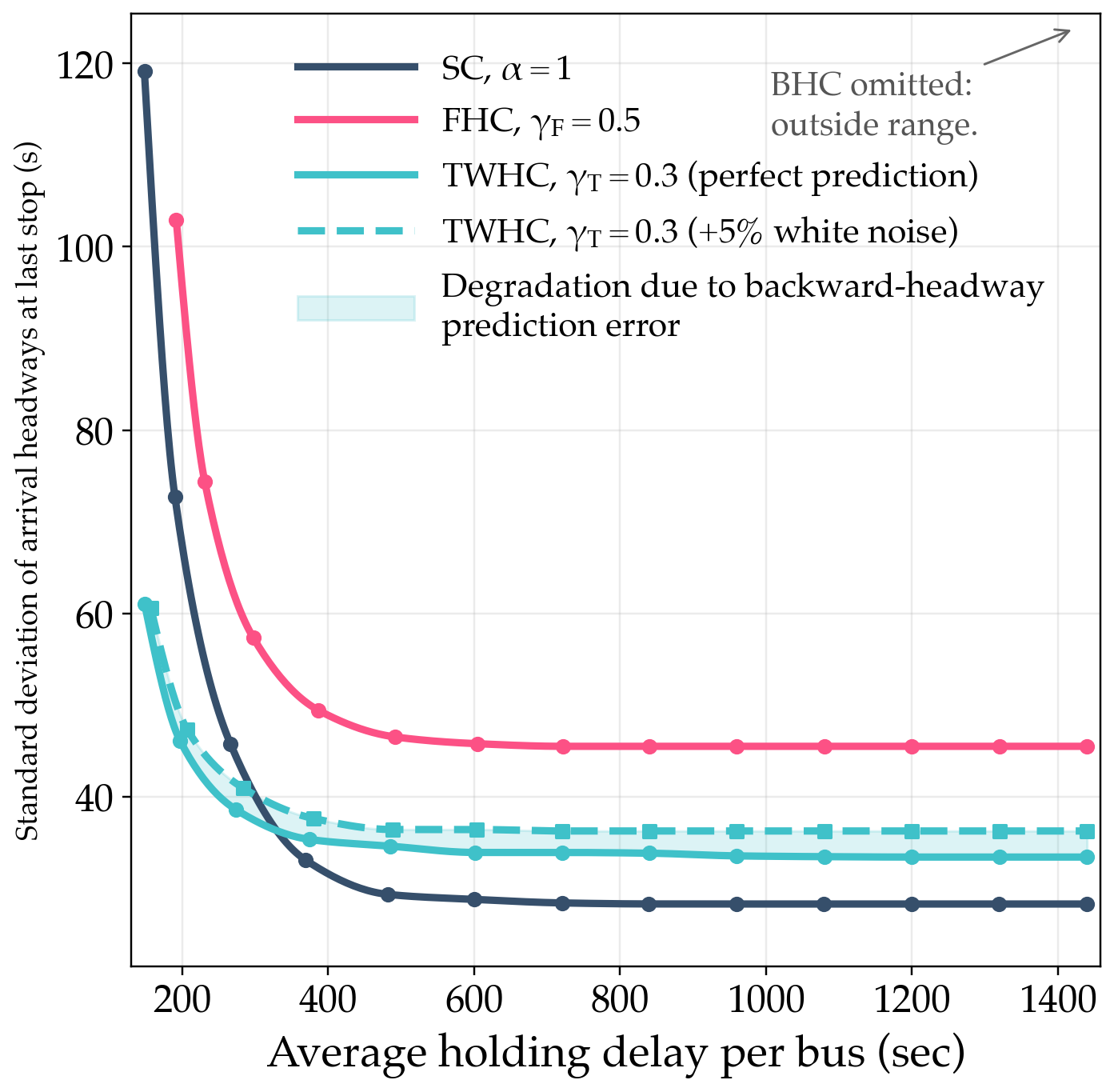}
        \caption{Representative nonlinear controls.}
        \label{fig:nonlinear_headway_controls}
    \end{subfigure}
    \begin{subfigure}[t]{0.49\columnwidth}
        \includegraphics[width=\columnwidth]{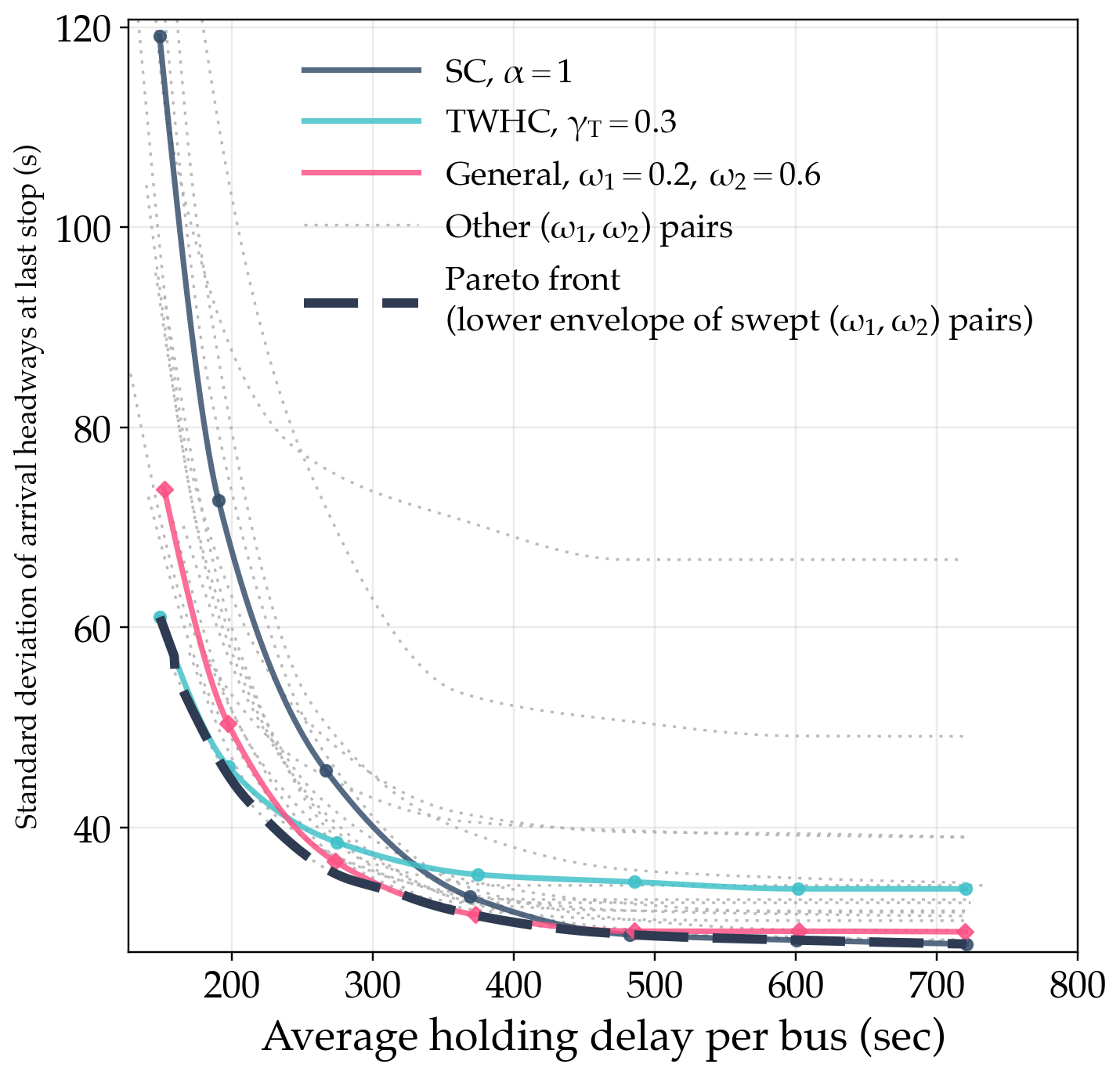}
        \caption{A parsimonious two-way-looking extension.}
        \label{fig:nonlinear_headway_general}
    \end{subfigure}\\
    \caption{Pareto efficiency under the headway-regularity objective on the homogeneous route.}\label{fig:nonlinear_headway_objective}
\end{figure}

The ranking now changes. As shown in Fig.~\ref{fig:nonlinear_headway_objective}\subref{fig:nonlinear_headway_controls}, TWHC outperforms the traditional schedule-based control when the admissible average holding delay is small, whereas the nonlinear SC regains the advantage once larger holding delays are acceptable. Therefore, the Pareto-efficient control is objective-dependent: the strategy that is best for schedule adherence is not uniformly best for headway stabilization.

Inspecting the TWHC and SC laws suggests a parsimonious nonlinear two-way-looking extension within the RTD framework, obtained by setting
\begin{equation}\label{eq:general_two_way_rt}
f_{-1}^r=f_1^r=\omega_1,\qquad
f_0^r=\omega_2-2\omega_1,\qquad
0\le \omega_1\le \omega_2\le 1,
\end{equation}
with all other coefficients set to zero. This control reduces to TWHC when $\omega_2=1$ (with $\gamma_T=\omega_1$), and to SC when $\omega_1=0$ (with SC gain $\alpha=1-\omega_2$). Fig.~\ref{fig:nonlinear_headway_objective}\subref{fig:nonlinear_headway_general} shows that this more general two-way-looking control dominates both TWHC and SC in the intermediate holding regime, thereby improving the Pareto front under the headway-regularity objective. The result should be interpreted with the same information assumptions as other backward-looking controls: the following bus's state is treated as perfectly known in this benchmark experiment.

\section{Calibrated case study and benchmark against reinforcement learning}\label{sec:case_study}

This section evaluates the nonlinear RTD controls on a calibrated simulator of bus route No.~8 in Chengdu, China, which has 41 stops and operates without holding. The experiments both repeat the analytical policy comparison of Section~\ref{sec:homogeneous_corridor} in a heterogeneous setting and benchmark the nonlinear RTD controls against three RL methods that claim superiority over classical holding strategies. Relative to the analytical model of Sections~\ref{sec:motion_model}--\ref{sec:homogeneous_corridor}, the simulator relaxes assumptions (i) and (ii) of Section~\ref{sec:motion_model} by imposing finite bus capacity and perturbed terminal dispatch headways. We focus on the morning peak (7:30--9:30), when bunching is most severe.

\subsection{Simulator calibration}

\begin{figure}[ht!]
    \centering
    \includegraphics[scale=0.46]{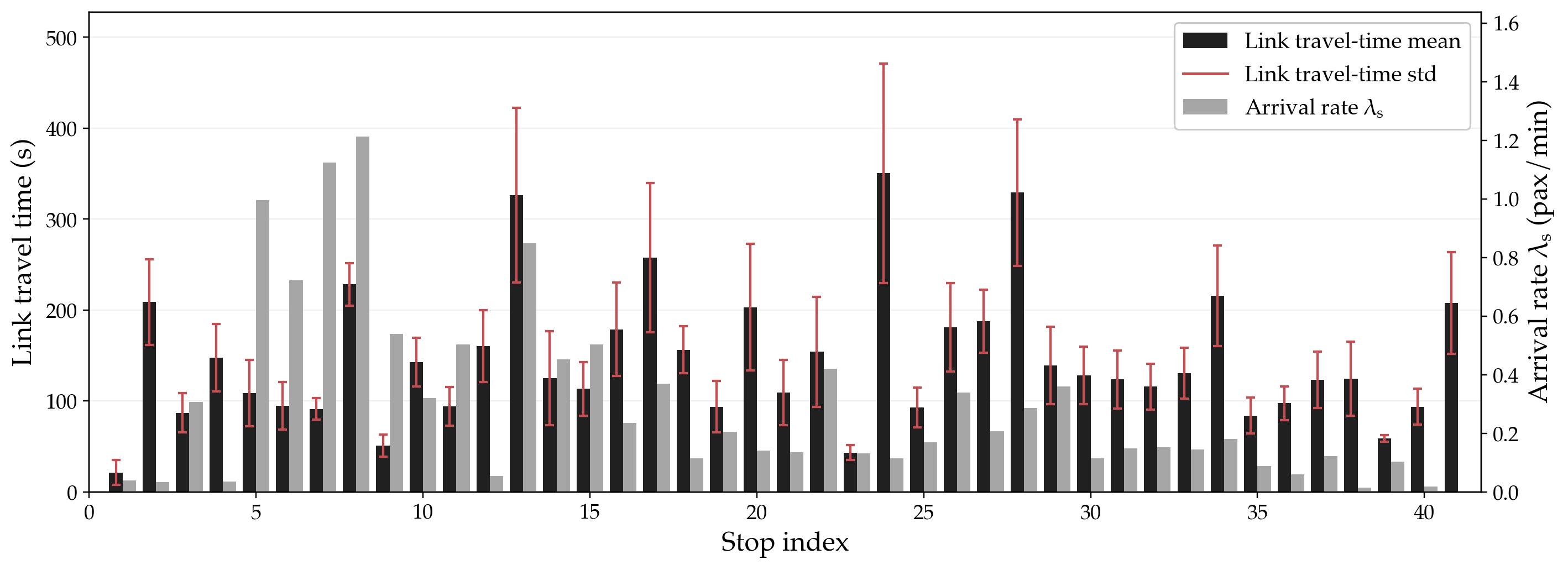}
    \caption{Estimated parameters for bus route No.~8, Chengdu.}\label{fig:parameters_route8_linkstd10}
\end{figure}

We calibrated the Route~8 simulator with three days of GPS trajectories and smart-card transaction records (March 8--10, 2021) for the morning peak. From the GPS data we extracted arrival and departure times for every bus at every stop, and fitted the resulting inter-stop travel times by maximum likelihood. A lognormal distribution was used at every link. The black bars and red error bars in Fig.~\ref{fig:parameters_route8_linkstd10} show the fitted means and standard deviations.\par

The passenger arrival rates $\lambda_s$ were constructed from the observed smart-card boarding profile at each stop. Because not all passengers are necessarily captured by the fare-card records, we introduced a common multiplicative correction to the boarding profile and treated it as a simulator calibration parameter.\par

We impose a finite bus capacity of $90$ passengers, with passengers left behind when a bus is full. The smart-card records did not record alighting, so we could not estimate origin-destination demand. Instead, each boarding passenger at stop $s$ was assigned an equal probability of alighting at any of stops $s+1$ through $S$. The scheduled dispatching headway $H$ was set to the average terminal departure headway, $467.9$\,s; actual terminal dispatch headways were then generated by adding zero-mean perturbations with standard deviation $10$\,s around $H$.\par

\begin{figure}[ht!]
    \centering
    \includegraphics[scale=0.46]{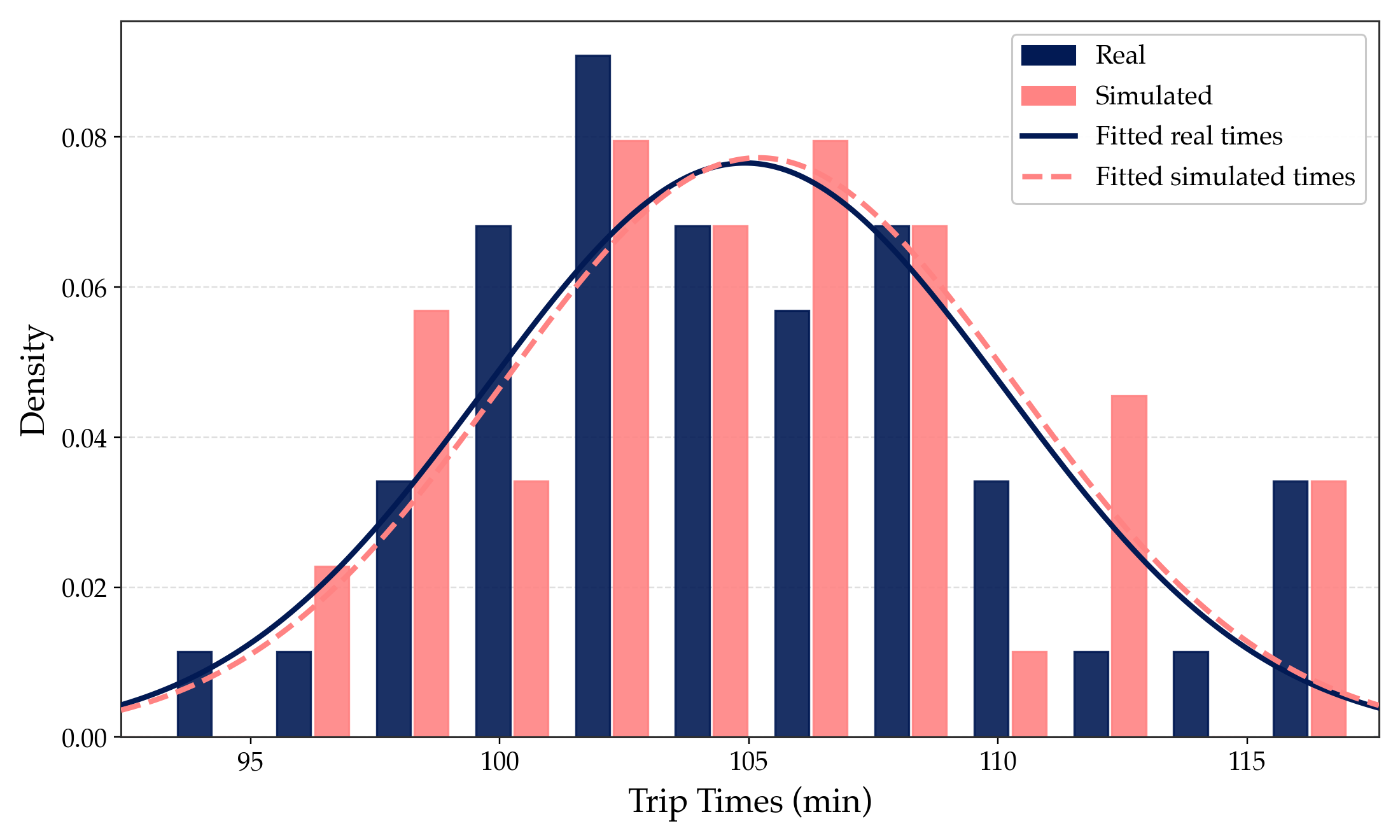}
    \caption{Fitting performance of real and simulated bus trip times for Route~8.}\label{fig:calibration_route8}
\end{figure}

The mean boarding time $\tau_s$ and its standard deviation $\rho_s$ could not be reliably estimated stop by stop from the available data. We therefore used common values across stops and selected them through simulation-based calibration. Specifically, we tested pre-specified candidate combinations of $\tau_s$ and $\rho_s$ (centered on plausible values such as $2.0$--$3.0$\,s/passenger for $\tau_s$ and $0.5$--$1.5$\,s/passenger for $\rho_s$), together with the passenger-count correction, a fixed stop-service component that captures door-operation and acceleration/deceleration losses, and a common scale for link travel-time standard deviations. We retained the parameter set that minimized the gap between simulated and observed round-trip times. The selected Route~8 calibration uses a passenger-count correction of $1.4$, a fixed stop-service component of $30.25$\,s, $\tau_s=2.5$\,s/passenger, $\rho_s=1.0$\,s/passenger, and a link standard-deviation scale of $1.075$. The gray bars in Fig.~\ref{fig:parameters_route8_linkstd10} show the resulting calibrated $\lambda_s$ values across stops. Fig.~\ref{fig:calibration_route8} compares the resulting baseline simulated trip times with the observed ones.\par

\subsection{Compared methods}

We compare the four nonlinear RTD policies (SC, FHC, TWHC, BHC), the classical arrival-based linear FHC, and three RL baselines: the shared-agent prioritized double deep Q-network (SA-PDDQN) of \citet{alesiani2018reinforcement}, the multi-agent PPO with an action tracker (MPPO-T) of \citet{wang2020dynamic}, and the coordinated asynchronous actor-critic (CAAC) of \citet{wang2021reducing}. SA-PDDQN trains a shared double-DQN with prioritized replay on a discrete holding-action set, so that all buses share a common event-driven policy learned from local states. MPPO-T pairs a multi-agent PPO controller with a tracker that approximates the actions of other buses, letting the policy capture fleet interactions beyond purely local feedback. CAAC extends actor-critic learning to the asynchronous setting through a shared actor and a coordination mechanism that aggregates the states and actions of neighboring agents. SA-PDDQN and MPPO-T were both reported to outperform the classical linear FHC, and CAAC was later introduced as a stronger asynchronous multi-agent extension claiming further improvements. We reimplemented all three in our simulator, as none of the original papers provides accompanying code. Full reimplementation details, including network architectures, hyperparameter grids, and training configurations, are provided in Appendix~\ref{apdx:rl_details}.\par

\subsection{Hyperparameter sweeps and Pareto evaluation}

Every compared policy exposes one or more tunable parameters that trade holding cost against reliability. We sweep each policy over these parameters, simulate every setting, and keep the Pareto front in the plane of average holding time versus the reliability metric, so that policies are compared by their best attainable trade-offs rather than at a single operating point. Settings whose realized average holding collapses to numerical zero are discarded throughout, as they are operationally indistinguishable from no control.

For the four nonlinear RTD policies, each is swept over its family-specific control coefficient and the uniform slack offset~$D$: $D\in\{0,5,10,15,20,25,30\}$\,s for all four, $\alpha\in\{0,0.05,\dots,1\}$ for SC, $\gamma_F,\gamma_B\in\{0,0.05,\dots,1\}$ for FHC and BHC, and $\gamma_T\in\{0,0.05,\dots,0.5\}$ for TWHC. The TWHC and BHC curves assume perfect knowledge of the backward-looking headway. For the linear FHC benchmark, we sweep the same $\gamma_F$ grid and, for each $\gamma_F$, set the stop-wise slack large enough that the realized holding time is rarely negative.

For the three RL methods, each likewise exposes a reward weight that trades headway regularity against holding cost. We sweep this weight, together with the maximum admissible hold and the associated training settings, to trace each method's frontier. The full configurations and swept ranges are listed in Appendix~\ref{apdx:rl_details}.

Each analytical policy and the linear benchmark is evaluated over $200$ episodes under fresh random seeds. Each RL policy is first trained under the configuration in Appendix~\ref{apdx:rl_details} and then evaluated over the same $200$ episodes with exploration disabled.

\subsection{Comparison results}

\begin{figure}[ht!]
    \centering
    \includegraphics[width=\columnwidth]{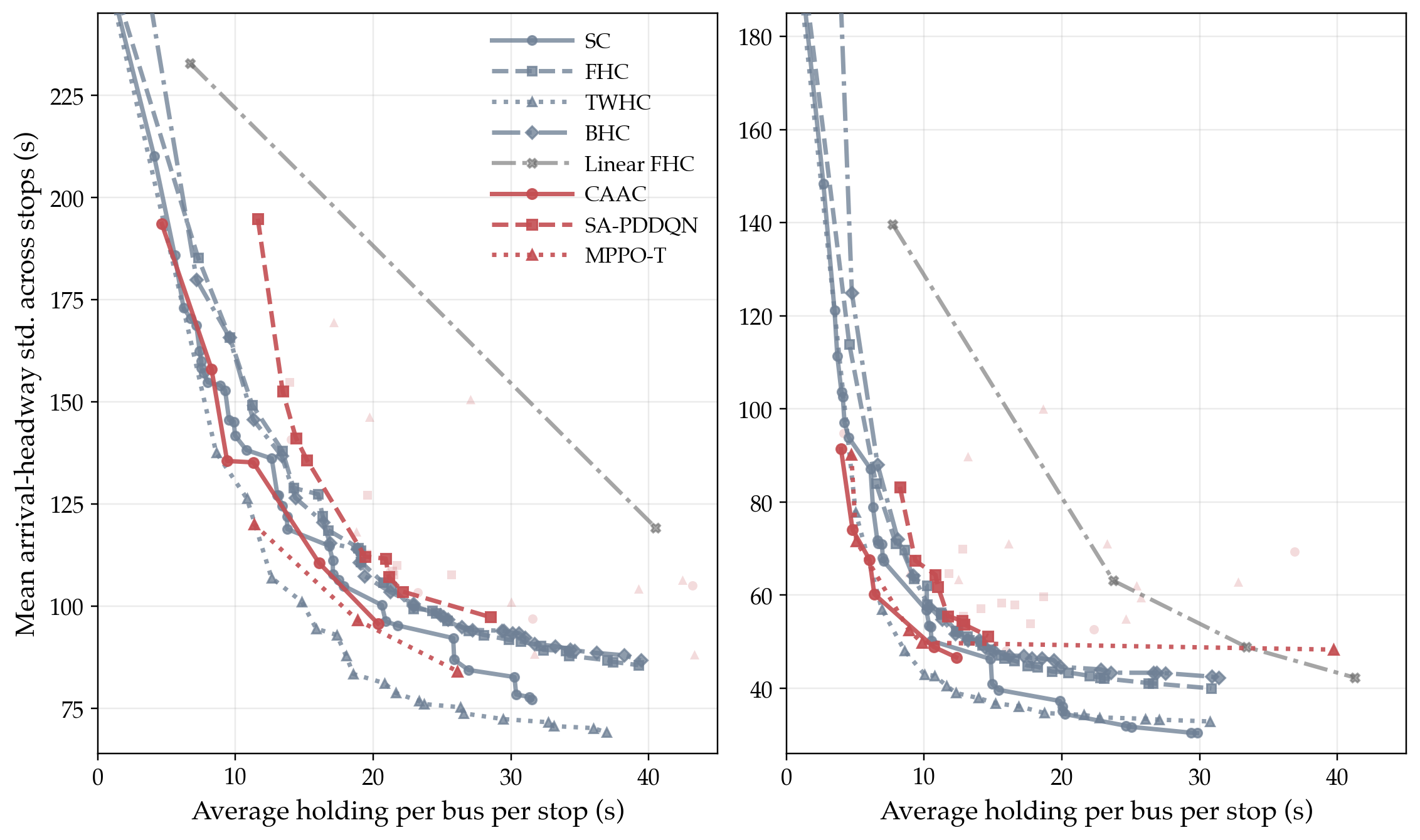}
    \caption{Headway-variation Pareto fronts on the calibrated Chengdu Route~8 with finite capacity and perturbed terminal dispatches. (a)~Calibrated parameters; (b)~demand doubled, travel-time standard deviation halved, and capacity raised to~$160$ relative to (a).}
    \label{fig:chengdu_case_rl_headway}
\end{figure}

\begin{figure}[ht!]
    \centering
    \includegraphics[width=\columnwidth]{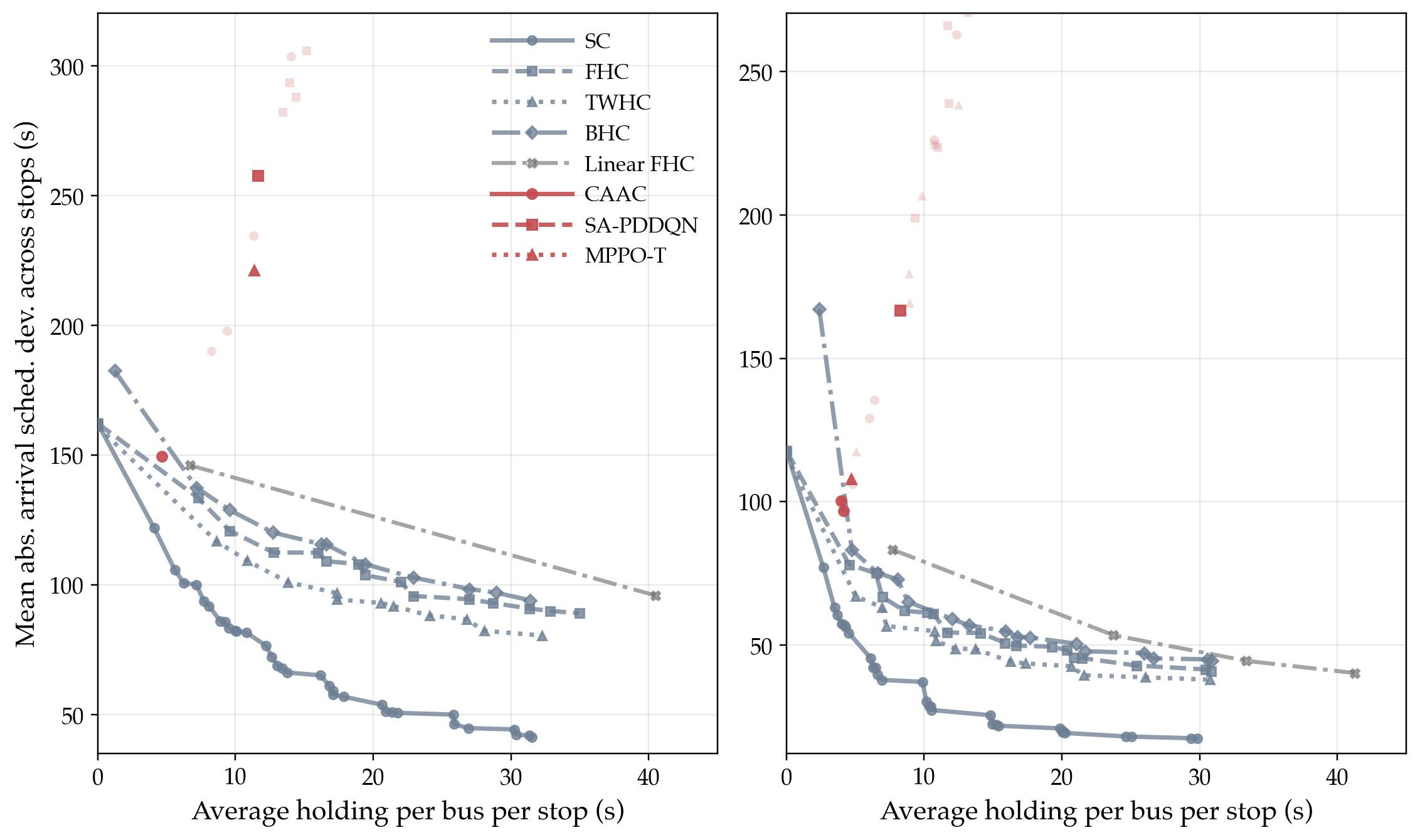}
    \caption{Schedule-deviation Pareto fronts on the calibrated Chengdu Route~8 with finite capacity and perturbed terminal dispatches. (a)~Calibrated parameters; (b)~demand doubled, travel-time standard deviation halved, and capacity raised to~$160$ relative to (a).}
    \label{fig:chengdu_case_rl_schedule}
\end{figure}

Figures~\ref{fig:chengdu_case_rl_headway} and~\ref{fig:chengdu_case_rl_schedule} report the holding--reliability trade-off of all compared policies as Pareto fronts, with the average holding time per bus per stop on the horizontal axis as the cost of control. The vertical axis is the mean arrival-headway standard deviation across stops in Fig.~\ref{fig:chengdu_case_rl_headway} and the mean absolute arrival schedule deviation across stops in Fig.~\ref{fig:chengdu_case_rl_schedule}. Panel~(a) of each figure uses the calibrated Route~8 parameters. Relative to those values, panel~(b) doubles passenger demand, halves the link travel-time standard deviations, and raises the bus capacity from $90$ to $160$. We focus on panel~(a) below and use panel~(b) as a robustness check. 

%When constructing each empirical Pareto front, two swept operating points whose average holding times differ by less than $0.1$\,s per bus per stop are treated as sharing the same holding budget---a difference well within the replication-level simulation noise---and only the point with the better reliability is retained, so that the reported fronts do not exhibit spurious near-vertical segments.

We first consider headway regularity. Figure~\ref{fig:chengdu_case_rl_headway}(a) shows that, on this realistic corridor, TWHC (with perfect prediction of backward headway) is the strongest analytical policy and almost Pareto-dominates the other strategies across the displayed range, with SC the next best. FHC and BHC perform similarly and lie above both throughout. The linear arrival-based FHC benchmark is clearly inferior to the nonlinear RTD policies, lying far above them throughout.

The RL methods in Fig.~\ref{fig:chengdu_case_rl_headway}(a) paint a more mixed picture. MPPO-T and CAAC perform on par with each other and clearly better than SA-PDDQN. This is expected, since both explicitly model fleet interactions, MPPO-T through its action tracker and CAAC through its neighbor-aggregating coordination mechanism, whereas SA-PDDQN conditions only on each bus's local state. Headway regularity is the objective these methods are trained for, yet none of them matches TWHC. At small holding budgets MPPO-T and CAAC are roughly on par with SC, but as the holding budget grows SC outperforms them.

Figure~\ref{fig:chengdu_case_rl_schedule}(a) shows a pattern similar to the homogeneous results of Section~\ref{sec:homogeneous_corridor}. Under the schedule-adherence objective, nonlinear SC alone forms almost the entire Pareto front, and the ranking SC, TWHC, FHC, BHC is unchanged. TWHC, FHC, and BHC lie above this Pareto front because they are designed to equalize headways rather than to preserve timetable adherence: correcting a single local headway gap can improve regularity but may move some buses away from schedule. The linear arrival-based FHC benchmark performs worse still, remaining far above nonlinear SC across the displayed range.

The three RL methods perform poorly on the schedule metric, with each one's Pareto front collapsing to essentially a single point far from SC's front. This is because none of them targets timetable adherence, as their rewards only balance headway regularity against holding cost. Such poor schedule adherence matters because timed transfers and MaaS systems increasingly depend on it.

Under the higher demand and lower travel-time noise of panel~(b), TWHC remains very effective for headway regularity, and CAAC comes close to it at small holding budgets. At larger holding budgets, SC overtakes TWHC. This crossover is consistent with the homogeneous result in Fig.~\ref{fig:nonlinear_headway_objective}\subref{fig:nonlinear_headway_controls}, which has a similarly moderate travel-time noise level and shows TWHC leading at small holding and SC taking over as the holding budget grows.

Two reasons help explain why carefully trained RL agents do not match the simple analytical policies here. First, the single-line holding problem is relatively structured. In the linear case, its schedule-deviation dynamics admit the provably near-optimal Simple Control of \citet{xuan2011dynamic}. Although our case study adds finite capacity, alighting, and other realistic features that make these dynamics less linear, our more refined model still captures most of the structure, so the analytical controls stay strong. Second, reinforcement learning has its own difficulties here. It optimizes a shaped surrogate reward rather than the reliability metric itself, its training is non-convex and sensitive to reward weights, network size, and exploration, and the asynchronous, multi-agent setting complicates credit assignment. As a result, the learned policies sit above the analytical Pareto front rather than on it.

Our results are consistent with the earlier reinforcement learning literature once the baseline is taken into account. Those studies benchmarked their agents against the linear arrival-based FHC or comparable classical control \citep{alesiani2018reinforcement,wang2020dynamic}, which our experiments also find weak, lying far above the nonlinear RTD front. Their reported gains therefore reflect this weak baseline. Once the baseline is raised to the nonlinear RTD policies, the advantage of learning-based holding on a single line no longer appears. The strengths of reinforcement learning are likely to matter most where this structure is absent, such as multi-line networks with queuing and transfers that the analytical model cannot capture.

\section{Conclusions}\label{sec:conclusions}
 
This paper revisits the linear adaptive bus holding control framework with three modifications that, taken together, show that effective bus holding control need not be sophisticated or data-intensive. We replace its deterministic dwell-time model with a more realistic M/G/1 boarding process in which passengers keep arriving while the bus dwells. We then shift the control decision from the bus arrival time to the RTD time, at which point the realized dwell time is already observed and the control law uses it directly rather than predicting it from passenger demand and boarding speed. Most importantly, we make the control law nonlinear with a ramp function that keeps the computed holding time nonnegative, turning the slack into a free tuning parameter for trading off holding cost against service reliability.
 
On the theoretical side, we prove finite-horizon probabilistic stability of the nonlinear RTD-based Simple Control under the coupled M/G/1 boarding model. For a given probabilistic guarantee, the proof yields a closed-form minimum required slack that grows only as $\sqrt{\ln S}$ with the number of stops~$S$, ensuring scalability to long routes.

On the numerical side, the experiments, conducted on both an idealized homogeneous route and a calibrated model of real-world bus route, yield four main findings. First, simplified dwell-time models commonly adopted in the literature can substantially overestimate achievable control performance, and the overestimation is most pronounced when passenger demand is high and travel time variation is small. Second, RTD-based control Pareto-dominates its arrival-based counterpart on both headway regularity and schedule adherence for a given holding budget. Third, under the schedule-adherence objective, the traditional schedule-based holding (nonlinear SC with $\alpha=1$), which holds early buses until their scheduled departure times and requires no real-time headway information, is generally Pareto efficient. This contradicts the long-standing view that schedule-based holding is inherently inferior to adaptive control and is a direct consequence of the nonlinear truncation, which was absent from prior analyses. Under the headway-regularity objective, the two-way-looking control is usually strongest, and schedule-based holding overtakes it only when travel-time variability is low and the holding budget is large. Our parsimonious two-parameter extension that nests both strategies further improves the Pareto front. Fourth, in the Chengdu case study, the nonlinear RTD controls outperform carefully trained RL policies not only on schedule adherence, which those methods do not target, but also on headway regularity, the objective they are trained for. Earlier reports of learning-based gains were measured against the weaker linear control, and on a single line, even with realistic features, our refined model captures enough structure for a good closed-form policy to beat a learned one.
 
The proposed controls are also easy for transit agencies to put into practice. The traditional schedule-based policy (nonlinear SC with $\alpha=1$) would be a natural default. It is Pareto efficient for schedule adherence and stays competitive on headway regularity. It needs no real-time headway information and no new equipment, using only each bus's ready-to-depart time, which existing automatic vehicle location (AVL) systems already provide. Moreover, the nonlinear law makes the slack a single knob that the agency can set according to its operating priorities, such as round-trip time and reliability targets. Finally, when headway regularity is the priority, for instance on high-frequency corridors where passengers do not consult schedules, the two-way-looking control is the better choice. It needs the headways to the leading and following buses, so the following bus must be predicted. For a single line, predicting it well is a more practical investment than training and tuning an RL policy for the same objective.
 
This study has several limitations that suggest directions for future research. First, the theoretical stability analysis is restricted to the SC family. Extending the probabilistic stability guarantee to the other policies in our framework remains open. Second, the nonlinear truncation admits no closed-form expected holding time, so the schedule must be calibrated iteratively. Making this calibration efficient under time-varying demand would improve operational applicability. Third, the current framework addresses single-line operations. Incorporating multi-line interactions, stop-skipping, and signal priority within the nonlinear RTD framework presents another promising avenue.

\section*{Acknowledgements}

The research was supported by the National Natural Science Foundation of China (Project No.'s 72571220, 72201214 and 72471121) and a grant from the Research Grants Council of the Hong Kong Special Administrative Region, China (PolyU P0051967/RGC 15237624).

%, a General Research Fund (Project No. xxxxxxxx) provided by the Research Grants Council of Hong Kong.

%This paper investigates a RTD-based control leveraging the latest information available when a bus is ready to depart after servicing passengers. 
\newpage
\begin{appendices}\label{apdx:notation}
\setcounter{table}{0} \renewcommand{\thetable}{A.\arabic{table}}

\section{M/G/1 busy-period properties and proof of Lemma~\ref{lem:mgf}}\label{apdx:busy_period}
\setcounter{equation}{0} \renewcommand{\theequation}{A.\arabic{equation}}
\renewcommand{\theHequation}{A.\arabic{equation}}

When bus $n$ arrives at stop $s$, the $p_{\text{wait}}\sim\text{Poisson}(\lambda_s g_{n,s})$ passengers accumulated during the gap $g_{n,s}$ begin boarding, each with an independent boarding time of mean $\tau_s$ and second moment $\tau_s^2+\rho_s^2$. Passengers who arrive at rate $\lambda_s$ while boarding is still in progress join the queue and also board, so the dwell ends only when no passenger remains. The dwell time $b_{n,s}$ is therefore the busy period of an M/G/1 queue with arrival rate $\lambda_s$, mean service time $\tau_s$, and traffic intensity $\beta_s=\lambda_s\tau_s<1$, started by the $p_{\text{wait}}$ waiting passengers.

Let $\Theta$ denote an ordinary busy period of this M/G/1 queue; its first two moments are classical \citep{cohen1982single}:
\begin{equation}\label{eq:bp_single}
	E[\Theta]=\frac{\tau_s}{1-\beta_s},\qquad E[\Theta^2]=\frac{\tau_s^2+\rho_s^2}{(1-\beta_s)^3}.
\end{equation}
The dwell time $b_{n,s}$, a busy period initiated by the $p_{\text{wait}}$ waiting passengers, decomposes into $p_{\text{wait}}$ sub-busy periods, so that
\begin{equation}\label{eq:bp_sum}
	b_{n,s}=\sum_{j=1}^{p_{\text{wait}}}\Theta_j,
\end{equation}
where $\Theta_1,\Theta_2,\ldots$ are i.i.d. copies of $\Theta$ independent of $p_{\text{wait}}$. Since $p_{\text{wait}}\sim\text{Poisson}(\lambda_s g_{n,s})$, \eqref{eq:bp_sum} is a compound Poisson sum, and the standard compound-Poisson identities $E\big[\sum_{j=1}^{N}\Theta_j\big]=E[N]\,E[\Theta]$ and $\text{Var}\big(\sum_{j=1}^{N}\Theta_j\big)=E[N]\,E[\Theta^2]$ for $N\sim\text{Poisson}(\cdot)$ give
\begin{equation}\label{eq:bp_cond}
	E[b_{n,s}\mid g_{n,s}]=\lambda_s g_{n,s}\,E[\Theta],\qquad
	\text{Var}(b_{n,s}\mid g_{n,s})=\lambda_s g_{n,s}\,E[\Theta^2].
\end{equation}
(The variance involves the second moment $E[\Theta^2]$ rather than $\text{Var}(\Theta)$, because $E[N]=\text{Var}(N)$ for a Poisson count.) Substituting~\eqref{eq:bp_single} into~\eqref{eq:bp_cond} yields
\begin{equation}
	E[b_{n,s}\mid g_{n,s}]=\frac{\lambda_s\tau_s}{1-\beta_s}\,g_{n,s},
\end{equation}
\begin{equation}
	\text{Var}(b_{n,s}\mid g_{n,s})=\frac{\lambda_s(\tau_s^2+\rho_s^2)}{(1-\beta_s)^3}\,g_{n,s},
\end{equation}
which are exactly~\eqref{eq:expect_b_given_g} and~\eqref{eq:var_b_given_g}.

\paragraph{MGF of the busy period.}
Each $\Theta$ satisfies the distributional recursion $\Theta\stackrel{d}{=}\tau^{(1)}+\sum_{k=1}^{N}\Theta_k'$, where $N\sim\text{Poisson}(\lambda_s\tau^{(1)})$ and the $\Theta_k'$ are i.i.d.\ copies of~$\Theta$ independent of~$N$. Taking MGFs:
\begin{equation}\label{eq:mgf_functional}
M_\Theta(t)=E[e^{t\Theta}]=E\!\Big[e^{t\tau^{(1)}}\exp\!\big(\lambda_s\tau^{(1)}(M_\Theta(t)-1)\big)\Big]=M_\tau\!\big(t+\lambda_s(M_\Theta(t)-1)\big),
\end{equation}
where $M_\tau(t)=E[e^{t\tau^{(1)}}]$ is the boarding-time MGF. Since $M_\tau(t)<\infty$ for $|t|\leq t_1'$ by assumption and $\beta_s<1$ (stability), the implicit function theorem guarantees a finite solution $M_\Theta(t)<\infty$ for $|t|\leq t_1$, for some $t_1\in(0,t_1']$. In particular, all moments $E[\Theta^k]$ are finite, and $M_\Theta$ is analytic on $(-t_1,t_1)$ with
\begin{equation}\label{eq:mgf_series}
M_\Theta(t)=\sum_{k\geq0}\frac{t^k}{k!}E[\Theta^k].
\end{equation}

\paragraph{Proof of Lemma~\ref{lem:mgf}.}
From the decomposition~\eqref{eq:bp_sum} and the MGF properties~\eqref{eq:mgf_functional}--\eqref{eq:mgf_series}, the centered boarding noise conditional on $g_{n,s}$ is $\eta_{n,s}=\sum_{j=1}^{p_{\text{wait}}}(\Theta_j-E[\Theta])+(p_{\text{wait}}-\lambda g_{n,s})E[\Theta]$, a centered compound Poisson sum.

\emph{Step 1: Compound Poisson aggregation.} By the independence of $p_{\text{wait}}$ and $\{\Theta_j\}$ and the Poisson MGF:
\begin{align}
E\!\big[e^{t\,\eta_{n,s}}\;\big|\;g_{n,s}\big]
&=\exp\!\big({-}\lambda g_{n,s}\,t\,E[\Theta]\big)\cdot E\!\Big[\prod_{j=1}^{p_{\text{wait}}}e^{t \Theta_j}\;\Big|\;g_{n,s}\Big]\nonumber\\
&=\exp\!\big({-}\lambda g_{n,s}\,t\,E[\Theta]\big)\cdot\exp\!\big(\lambda g_{n,s}(M_\Theta(t)-1)\big)\nonumber\\
&=\exp\!\big(\lambda g_{n,s}\big(M_\Theta(t)-1-t\,E[\Theta]\big)\big).\label{eq:compound_mgf}
\end{align}

\emph{Step 2: Bernstein-type bound on the exponent.} By~\eqref{eq:mgf_series}, the exponent in~\eqref{eq:compound_mgf} admits the power-series representation
\begin{equation}\label{eq:exponent_series}
M_\Theta(t)-1-t\,E[\Theta]\;=\;\sum_{k\geq2}\frac{t^k}{k!}\,E[\Theta^k],\qquad |t|<t_1.
\end{equation}
For $t\in(0,t_1)$ define
\begin{equation}\label{eq:q_def}
q(t)\;\triangleq\;\frac{2\big(M_\Theta(t)-1-t\,E[\Theta]\big)}{t^2}\;=\;E[\Theta^2]+2\sum_{k\geq3}\frac{t^{k-2}}{k!}\,E[\Theta^k].
\end{equation}
Since $\Theta>0$, every term of the series in~\eqref{eq:q_def} is nonnegative and nondecreasing in~$t$, so $q$ is nondecreasing on $(0,t_1)$ with $q(t)\downarrow E[\Theta^2]$ as $t\downarrow0$. Hence, given $\delta>0$, we may choose $t_0=t_0(\delta)\in(0,t_1)$ such that $q(t_0)\leq(1+\delta)\,E[\Theta^2]$, and then for all $0<t\leq t_0$:
\begin{equation}\label{eq:bernstein_pos}
M_\Theta(t)-1-t\,E[\Theta]\;=\;\frac{t^2}{2}\,q(t)\;\leq\;\frac{t^2}{2}\,q(t_0)\;\leq\;\frac{t^2}{2}\,(1+\delta)\,E[\Theta^2].
\end{equation}
For $t\leq0$ no relaxation is needed: applying the elementary inequality $e^{-y}\leq 1-y+\tfrac{y^2}{2}$ ($y\geq0$) pathwise with $y=-t\,\Theta\geq0$ and taking expectations,
\begin{equation}\label{eq:bernstein_neg}
M_\Theta(t)-1-t\,E[\Theta]\;\leq\;\frac{t^2}{2}\,E[\Theta^2],\qquad t\leq0.
\end{equation}
It is the second moment $E[\Theta^2]$, not the variance $\text{Var}(\Theta)$, that governs the bound, precisely because $E[\Theta]=\tau/(1-\beta)\neq0$. Combining \eqref{eq:bernstein_pos}--\eqref{eq:bernstein_neg}, for $|t|\leq t_0$:
\begin{equation}
\lambda g_{n,s}\big(M_\Theta(t)-1-t\,E[\Theta]\big)\leq\frac{t^2}{2}\,\lambda g_{n,s}\,(1+\delta)\,E[\Theta^2]=\frac{t^2}{2}\,g_{n,s}\,(1+\delta)\,\sigma_b^2,
\end{equation}
where the last equality uses $\sigma_b^2=\lambda\,E[\Theta^2]=\lambda(\tau^2+\rho^2)/(1-\beta)^3$, consistent with $\text{Var}(b_{n,s}\mid g_{n,s})=g_{n,s}\,\sigma_b^2$ from~\eqref{eq:bp_cond}. Substituting into~\eqref{eq:compound_mgf} yields~\eqref{eq:mgf_bound}; the $t\leq0$ statement follows from \eqref{eq:bernstein_neg} alone. \qed

\section{Derivation of Eq.~\eqref{eq:varb}}\label{apdx:varb}
\setcounter{equation}{0} \renewcommand{\theequation}{B.\arabic{equation}}
\renewcommand{\theHequation}{B.\arabic{equation}}

\newcommand{\bb}[0]{b_{n,s}}
\newcommand{\pp}[0]{p_{n,s}}
\newcommand{\hh}[0]{h_{n,s}^a}
\newcommand{\vvar}[0]{\text{Var}}

According to the law of total variance, the variance of boarding time of bus $n$ at stop $s$, $\vvar({\bb})$, can be decomposed as:
\begin{align}\label{eq:apdx_varbb}
	\vvar(\bb) &= E_{\pp}(\vvar_{\bb}(\bb|\pp)) + \vvar_{\pp}(E_{\bb}(\bb|\pp)) \nonumber \\
	&= E_{\pp}(\pp\rho_s^2) + \vvar_{\pp}(\pp\tau_s) \nonumber \\
	&= \rho_s^2 E_{\pp}(\pp) + \tau_s^2 \vvar_{\pp}(\pp),
\end{align}
where $\pp\sim \text{Poisson}(\lambda_s\hh)$, $\bb=\sum_{i=1}^{\pp}{\tau^{(i)}_{n,s}}$ and $\tau^{(i)}_{n,s}\sim \mathcal{N}(\tau_s, \rho_s^2)$.

$E_{\pp}(\pp)$ can be calculated by the law of total expectation:
\begin{equation}\label{eq:apdx_epp}
	E_{\pp}(\pp) = E_{\hh}(E_{\pp}(\pp|\hh)) = E_{\hh}(\lambda_s\hh) = \lambda_s H.
\end{equation}

$\vvar_{\pp}(\pp)$ can be further decomposed by the law of total variance as:
\begin{align}\label{eq:apdx_varpp}
	\vvar_{\pp}(\pp) &= E_{\hh}(\vvar_{\pp}(\pp|\hh)) + \vvar_{\hh}(E_{\pp}(\pp|\hh)) \nonumber \\
	&= E_{\hh}(\lambda_s \hh) + \vvar_{\hh}(\lambda_s \hh) \nonumber \\
	&= \lambda_s H + \vvar_{\hh}(\lambda_s \hh).
\end{align}
Substituting Eqs.~\eqref{eq:apdx_epp} and \eqref{eq:apdx_varpp} into \eqref{eq:apdx_varbb}, we finally get:
\begin{equation}
	\vvar(\bb) = \lambda_s H \rho_s^2 + \lambda_s H \tau_s^2 + \vvar(\lambda_s\tau_s\hh).
\end{equation}
%\begin{align}
%	\text{Var}(b_{n,s}) &= E\left( \text{Var}\left( b_{n,s}|h_{n,s}^a \right) \right) + \text{Var}\left(E\left(b_{n,s}|h_{n,s}^a\right)\right) \nonumber \\
%	&= E\left( E_{P_{n,s}|h_{n,s}^a}\left( \text{Var}\left( b_{n,s}|P_{n,s} \right) \right) + \text{Var}_{P_{n,s}|h_{n,s}^a}\left( E\left( b_{n,s}|P_{n,s} \right) \right) \right) + \text{Var}\left( \lambda_s\tau_s h_{n,s} \right) \nonumber \\
%	&= E\left( E_{P_{n,s}|h_{n,s}^a}\left( P_{n,s}\rho_s^2 \right) + \text{Var}_{P_{n,s}|h_{n,s}^a \left( P_{n,s}\tau_s \right)} \right) + \text{Var}\left( \lambda_s\tau_s h_{n,s}^a \right) \nonumber \\
%	&= E\left( \lambda_s h_{n,s}^a \rho_s^2 + \lambda_s h_{n,s}^a\tau_s^2 \right) + \text{Var}\left( \lambda_s\tau_s h_{n,s}^a \right) \nonumber \\
%	&= \lambda_s H (\rho_s^2 + \tau_s^2) + \text{Var}\left( \lambda_s\tau_s h_{n,s}^a \right).
%\end{align}

\section{Proof of Proposition~\ref{prop:var_epsilon_r}}\label{apdx:proof_prop_var_epsilon_r}
\setcounter{equation}{0} \renewcommand{\theequation}{C.\arabic{equation}}
\renewcommand{\theHequation}{C.\arabic{equation}}

\begin{proof}
Write $\epsilon_{n,s}^r = \epsilon_{n,s}^a + \delta_{n,s}$ with the dwell-time deviation $\delta_{n,s} = b_{n,s} - \beta_s H$, which follows from $a_{n,s}^r = a_{n,s}^a + b_{n,s}$ and $t_{n,s}^r = t_{n,s}^a + \beta_s H$. We first show that $E[\delta_{n,s}] = 0$ in the stationary regime. Under the stability condition $\bar{F}^a < 1$ of Proposition~\ref{prop:stability}, the process $\{\epsilon_{n,s}^a\}_{n}$ converges to a unique stationary distribution as $n \to \infty$ \citep{xuan2011dynamic}, in which all buses share the same marginal distribution at each stop. This stationarity propagates to $\{\epsilon_{n,s}^r\}_n$ through $\epsilon_{n,s}^r = \epsilon_{n,s}^a + \delta_{n,s}$, so $E[\epsilon_{n,s}^r] = E[\epsilon_{n-1,s}^r]$ and hence $E[h_{n,s}^r] = H$. It follows that $E[\delta_{n,s}] = \tau_s E[p_{n,s}] - \beta_s H = \beta_s E[h_{n,s}^r] - \beta_s H = 0$.

The variance of $\epsilon_{n,s}^r$ decomposes as
\begin{equation}\label{eq:var_eps_r_decomp}
\text{Var}(\epsilon_{n,s}^r) = \text{Var}(\epsilon_{n,s}^a) + \text{Var}(\delta_{n,s}) + 2\,\text{Cov}(\epsilon_{n,s}^a, \delta_{n,s}).
\end{equation}

To bound $\text{Var}(\delta_{n,s})$, we apply the same total-variance decomposition used in Appendix~\ref{apdx:varb}, replacing $h_{n,s}^a$ with $h_{n,s}^r$, which gives
\begin{equation}\label{eq:var_delta_rtd}
\text{Var}(\delta_{n,s}) = \text{Var}(b_{n,s}) = \lambda_s H(\rho_s^2 + \tau_s^2) + \lambda_s^2\tau_s^2\,\text{Var}(h_{n,s}^r).
\end{equation}
From $h_{n,s}^r = H + \epsilon_{n,s}^r - \epsilon_{n-1,s}^r$ and the elementary inequality $\text{Var}(X - Y) \leq 2\,\text{Var}(X) + 2\,\text{Var}(Y)$, together with stationarity $\text{Var}(\epsilon_{n,s}^r) = \text{Var}(\epsilon_{n-1,s}^r)$, we obtain $\text{Var}(h_{n,s}^r) \leq 4\,\text{Var}(\epsilon_{n,s}^r)$. Substituting back:
\begin{equation}\label{eq:var_delta_bound}
\text{Var}(\delta_{n,s}) \leq \lambda_s H(\rho_s^2 + \tau_s^2) + 4\beta_s^2\,\text{Var}(\epsilon_{n,s}^r).
\end{equation}

Substituting~\eqref{eq:var_delta_bound} into~\eqref{eq:var_eps_r_decomp} and applying the Cauchy--Schwarz inequality $|\text{Cov}(X,Y)| \leq \sqrt{\text{Var}(X)\,\text{Var}(Y)}$ gives
\begin{align}\label{eq:vr_ineq_full}
\text{Var}(\epsilon_{n,s}^r) &\leq \text{Var}(\epsilon_{n,s}^a) + \lambda_s H(\rho_s^2 + \tau_s^2) + 4\beta_s^2\,\text{Var}(\epsilon_{n,s}^r) \nonumber \\
&\quad + 2\sqrt{\text{Var}(\epsilon_{n,s}^a) \cdot \bigl[\lambda_s H(\rho_s^2 + \tau_s^2) + 4\beta_s^2\,\text{Var}(\epsilon_{n,s}^r)\bigr]}.
\end{align}
Rearranging the linear term in $\text{Var}(\epsilon_{n,s}^r)$ to the left-hand side:
\begin{align}\label{eq:vr_ineq}
(1 - 4\beta_s^2)\,\text{Var}(\epsilon_{n,s}^r) &\leq \text{Var}(\epsilon_{n,s}^a) + \lambda_s H(\rho_s^2 + \tau_s^2) \nonumber \\
&\quad + 2\sqrt{\text{Var}(\epsilon_{n,s}^a)}\cdot\sqrt{\lambda_s H(\rho_s^2 + \tau_s^2) + 4\beta_s^2\,\text{Var}(\epsilon_{n,s}^r)}.
\end{align}
Since $\beta_s < 1/2$, we have $1 - 4\beta_s^2 > 0$. To resolve the remaining occurrence of $\text{Var}(\epsilon_{n,s}^r)$ inside the square root, let $w = \sqrt{\lambda_s H(\rho_s^2+\tau_s^2) + 4\beta_s^2\,\text{Var}(\epsilon_{n,s}^r)}$, so that $\text{Var}(\epsilon_{n,s}^r) = \bigl(w^2 - \lambda_s H(\rho_s^2+\tau_s^2)\bigr)/(4\beta_s^2)$. Taking the equality case in~\eqref{eq:vr_ineq} and substituting yields the quadratic~\eqref{eq:w_quadratic}. Its constant term is strictly negative, so the two roots have opposite signs, and the unique positive root $w^*$ is finite because $\text{Var}(\epsilon_{n,s}^a) < \infty$ by Proposition~\ref{prop:stability} and $\lambda_s H(\rho_s^2+\tau_s^2)$ is a finite constant. This yields the bound~\eqref{eq:var_eps_r_bound}.
\end{proof}

\section{Proof of Proposition~\ref{thm:stability}}\label{apdx:proof_stability}
\setcounter{equation}{0} \renewcommand{\theequation}{D.\arabic{equation}}
\renewcommand{\theHequation}{D.\arabic{equation}}

\setcounter{lemma}{0} \renewcommand{\thelemma}{E.\arabic{lemma}}
\renewcommand{\thelemma}{E.\arabic{lemma}}

\setcounter{corollary}{0} \renewcommand{\thecorollary}{E.\arabic{corollary}}
\renewcommand{\thecorollary}{E.\arabic{corollary}}

Fix a bus $n\ge 1$ and a stop $0\le s\le S$. We construct a threshold $M$, independent of $n$ and $s$, with $\Pr[|\epsilon_{n,s}^a|>M]<\xi$ for this fixed pair, and since neither $M$ nor the bound uses the particular indices, the same inequality holds for every bus and stop.

The argument rests on three tail events $A_1,A_2,A_3$ with $\{|\epsilon_{n,s}^a|>M\}\subseteq A_1\cup A_2\cup A_3$, whose probabilities are bounded by $\tfrac{\xi}{3(S+1)}$, $\tfrac{\xi}{3}$ and $\tfrac{\xi}{3}$ and sum to less than $\xi$. Event $A_1$ controls the negative side, namely that bus~$n$ runs too far ahead at stop~$s$ (Appendix~\ref{apdx:negative}). Event $A_2$ is an auxiliary event about the preceding bus $n-1$, whose complement is the ``good event'' on which bus~$n$'s dynamics are dominated by a deterministic recursion (Appendix~\ref{apdx:A2}). Event $A_3$ controls the positive side, namely that bus~$n$ climbs too high on the good event (Appendices~\ref{apdx:dominance}--\ref{apdx:crossing}). 

\subsection{Bounding $\Pr[A_1]$: a Gaussian comparison}\label{apdx:negative}

Consider first $A_1=\big\{\epsilon_{n,s}^a<-M_-\big\}$, where 
\begin{equation}\label{eq:M_minus_main}
	M_- \;\triangleq\; \frac{(1-\alpha)\beta H}{\alpha}+\frac{\sigma}{\sqrt{\alpha(2-\alpha)}}\;\bar{\Phi}^{-1}\!\Big(\frac{\xi}{3(S+1)}\Big),
\end{equation}
where  $\bar{\Phi}^{-1}$ is the inverse of the standard Gaussian survival function. To bound this negative tail, we construct a comparison process $\check{\epsilon}_s$ that is always dominated by $\epsilon_{n,s}^a$ pathwise. This process arises from replacing the dwell time $b_{n,s}$ by zero (its minimum) and replacing $\phi(\cdot)$ by its global lower bound $(1-\alpha)(\cdot)$. The resulting AR(1) process is Gaussian and analytically tractable, providing an explicit negative tail bound.

\begin{lemma}\label{lem:lower_bound}
For each bus $n\geq 1$, define on the same probability space
\begin{equation}\label{eq:check_eps}
\check{\epsilon}_{s+1}^{(n)}=(1-\alpha)\,\check{\epsilon}_s^{(n)}-(1-\alpha)\beta H + v_{n,s+1},\qquad\check{\epsilon}_0^{(n)}=0.
\end{equation}
Then $\epsilon_{n,s}^a\geq\check{\epsilon}_s^{(n)}$ almost surely for all $s\geq 0$.
\end{lemma}

\begin{proof}

We prove the pathwise bound $\epsilon_{n,s}^a \geq \check{\epsilon}_s^{(n)}$ for every realization of the noise sequence $\{v_{n,s+1}\}$. Since $b_{n,s}\geq 0$, we have $\epsilon_{n,s}^r\geq\epsilon_{n,s}^a - \beta_s H{}\geq\epsilon_{n,s}^a-\beta H$ (the last step uses $\beta_s\le\beta$). By property~(iv) of $\phi$ in~\eqref{eq:phi_def} ($\phi(x)\geq(1-\alpha)x$ for all $x$):
\begin{equation}\label{eq:a_r_recur}
	\epsilon_{n,s+1}^a = \phi(\epsilon_{n,s}^r)+v_{n,s+1}\geq (1-\alpha)\epsilon_{n,s}^r+v_{n,s+1}\geq(1-\alpha)(\epsilon_{n,s}^a-\beta H)+v_{n,s+1}.
\end{equation}
Defining $\Delta_s=\epsilon_{n,s}^a - \check{\epsilon}_s^{(n)}$, we have $\Delta_0=0$. Substituting Eqs.~\eqref{eq:check_eps} and \eqref{eq:a_r_recur} into $\Delta_{s+1}=\epsilon_{n,s+1}^a - \check{\epsilon}_{s+1}^{(n)}$, we have $\Delta_{s+1}\geq(1-\alpha)\Delta_s$. Since $1-\alpha>0$, induction gives $\Delta_s\geq 0$ for all~$s$.
\end{proof}

\begin{corollary}[Negative tail bound]\label{cor:negative_tail}
The process $\check{\epsilon}_s^{(n)}$ is Gaussian with mean converging to $m_-=-(1-\alpha)\beta H/\alpha$ and variance bounded above by $\sigma_-^2=\sigma^2/(\alpha(2-\alpha))$ (using $\beta_s\le\beta$ for the drift and $\sigma_s\le\sigma$ for the innovations). With $M_-$ as defined in~\eqref{eq:M_minus_main}---which equals $|m_-|+\sigma_-\,\bar{\Phi}^{-1}\big(\frac{\xi}{3(S+1)}\big)$---we have, for all $n\geq 1$ and $0\leq s\leq S$:
\begin{equation}\label{eq:neg_tail}
\Pr[\epsilon_{n,s}^a < -M_-]\;\leq\;\Pr[\check{\epsilon}_s^{(n)} < -M_-]\;\leq\;\bar{\Phi}\!\left(\frac{M_--|m_-|}{\sigma_-}\right)\;=\;\frac{\xi}{3(S+1)}.
\end{equation}
\end{corollary}
\begin{proof}

	The process $\check{\epsilon}_s^{(n)}$ is a linear AR(1) with autoregressive coefficient $(1-\alpha)$, constant drift $-(1-\alpha)\beta H$, and i.i.d. driving noise $v \sim N(0,\sigma^2)$. By standard AR(1) results \citep{hamilton2020time}, its stationary mean is $-(1-\alpha)\beta H / [1-(1-\alpha)] = -(1-\alpha)\beta H/\alpha = m_-$, and its stationary variance is $\sigma^2/[1-(1-\alpha)^2] = \sigma^2/[\alpha(2-\alpha)] = \sigma_-^2$. 
	
	Since $E[v_{n,k}]=0$, iterating the expectation of the recurrence Eq.~\eqref{eq:check_eps} gives $E[\check{\epsilon}_s^{(n)}] = m_-(1-(1-\alpha)^s)$. Because $m_-<0$ (all parameters $\alpha,\beta,H$ are positive) and $0<1-(1-\alpha)^s\leq 1$ for all $s\geq 1$, we have $E[\check{\epsilon}_s^{(n)}]<0$ and
	\begin{equation}\label{eq:mean_bound}
		|E[\check{\epsilon}_s^{(n)}]| = |m_-|\!\left(1-(1-\alpha)^s\right) \leq |m_-|, \quad \forall\, s.
	\end{equation}
	Similarly, from the independence and common variance of $v_{n,k}$:
	\begin{equation}\label{eq:var_bound}
		\text{Var}(\check{\epsilon}_s^{(n)}) = \sigma^2\sum_{j=0}^{s-1}(1-\alpha)^{2j} = \sigma_-^2\!\left(1-(1-\alpha)^{2s}\right) \leq \sigma_-^2, \quad \forall\, s.
	\end{equation}

	Since $\check{\epsilon}_s^{(n)}$ is an affine combination of independent Gaussian variables $\{v_{n,k}\}_{k=1}^{s}$, it is itself Gaussian with $\check{\epsilon}_s^{(n)} \sim N(E[\check{\epsilon}_s^{(n)}],\,\text{Var}(\check{\epsilon}_s^{(n)}))$. Note that $M_->|m_-|$, because the quantile term in $M_-$ is positive ($\xi/(3(S+1))<1/2$). Standardizing:
	\begin{equation}
		\Pr[\check{\epsilon}_s^{(n)} < -M_-] = \Phi\!\left(\frac{-M_- - E[\check{\epsilon}_s^{(n)}]}{\sqrt{\text{Var}(\check{\epsilon}_s^{(n)})}}\right) = \bar{\Phi}\!\left(\frac{M_- + E[\check{\epsilon}_s^{(n)}]}{\sqrt{\text{Var}(\check{\epsilon}_s^{(n)})}}\right),
	\end{equation}
where $\bar{\Phi}(x)=1-\Phi(x)$. Writing $E[\check{\epsilon}_s^{(n)}]=-|E[\check{\epsilon}_s^{(n)}]|$, the argument becomes $(M_--|E[\check{\epsilon}_s^{(n)}]|)/\sqrt{\text{Var}(\check{\epsilon}_s^{(n)})}$. By Eq.~\eqref{eq:mean_bound}, $M_--|E[\check{\epsilon}_s^{(n)}]|\geq M_--|m_-|>0$; by Eq.~\eqref{eq:var_bound}, $\sqrt{\text{Var}(\check{\epsilon}_s^{(n)})}\leq\sigma_-$. Since $\bar{\Phi}$ is strictly decreasing:
	\begin{equation}
		\Pr[\check{\epsilon}_s^{(n)} < -M_-] \leq \bar{\Phi}\!\left(\frac{M_--|m_-|}{\sigma_-}\right) = \bar{\Phi}\Big(\bar{\Phi}^{-1}\big(\tfrac{\xi}{3(S+1)}\big)\Big) = \frac{\xi}{3(S+1)}, \quad \forall\, n,\, s.
	\end{equation}
Finally, the pathwise bound $\epsilon_{n,s}^a\geq\check{\epsilon}_s^{(n)}$ of Lemma~\ref{lem:lower_bound} gives $\Pr[\epsilon_{n,s}^a<-M_-]\leq\Pr[\check{\epsilon}_s^{(n)}<-M_-]$.
\end{proof}

\subsection{Bounding $\Pr[A_2]$: a union bound over the preceding bus}\label{apdx:A2}

Consider next $A_2=\big\{\epsilon_{n-1,s'}^r<-K^-\text{ for some } s'\leq S\big\}$ where 
\begin{equation}\label{eq:K_minus_main}
	K^- \;\triangleq\; M_- + \beta H = \frac{(1-\alpha)\beta H}{\alpha}+\frac{\sigma}{\sqrt{\alpha(2-\alpha)}}\;\bar{\Phi}^{-1}\!\Big(\frac{\xi}{3(S+1)}\Big) + \beta H.
\end{equation}
Because $\epsilon_{n,s}^r=\epsilon_{n,s}^a+b_{n,s}-\beta H\geq\epsilon_{n,s}^a-\beta H$, Eq.~\eqref{eq:neg_tail} also gives
\begin{equation}\label{eq:rtd_tail}
\Pr\big[\epsilon_{n,s}^r<-K^-\big]\;\leq\;\frac{\xi}{3(S+1)},\quad\forall n\geq 1,\ 0\leq s\leq S.
\end{equation}

For each bus $n\geq 1$, define the ``good'' event (the complement of $A_2$)
\begin{equation}\label{eq:good_event_def}
	\mathcal{G}^{(n)} \;\triangleq\; A_2^c \;=\; \Big\{\epsilon_{n-1,s}^r \geq -K^-\;\;\text{for all } 0\leq s\leq S\Big\},
\end{equation}
on which the preceding bus's RTD deviations are bounded below by $-K^-$ at every stop. 

$A_2$ is the union, over the $S{+}1$ stops of bus~$n{-}1$, of the per-stop events $\{\epsilon_{n-1,s'}^r<-K^-\}$, each of probability at most $\frac{\xi}{3(S+1)}$ by~\eqref{eq:rtd_tail}. The union bound then gives $\Pr[A_2]\leq(S{+}1)\cdot\frac{\xi}{3(S+1)}=\frac{\xi}{3}$. (For $n=1$, bus~$0$ is the virtual bus, which is always on schedule, so $\Pr[A_2]=0$.)

\subsection{Towards bounding $\Pr[A_3]$ (I): a dominance map}\label{apdx:dominance}

We now construct a one-dimensional map that dominates the evolution of $\epsilon_{n,s}^a$ on $\mathcal{G}^{(n)}$. By~\eqref{eq:evolve_same_bus}, $\epsilon_{n,s+1}^a=\phi(\epsilon_{n,s}^r)+v_{n,s+1}$, in which $v_{n,s+1}$ is already an additive noise; it thus remains to bound the state-dependent term $\phi(\epsilon_{n,s}^r)$ through $\epsilon_{n,s}^a$. 

On $\mathcal{G}^{(n)}$, we have $\epsilon_{n-1,s}^r\geq -K^-$, so $-\hat{\beta}_s\,\epsilon_{n-1,s}^r\leq\hat{\beta}_s K^-\leq{}\hat{\beta}K^-$. Hence, for $\epsilon_{n,s}^a\ge0$ (using $\hat{\beta}_s\le\hat{\beta}$), Eq.~\eqref{eq:epsilon_evolve_r_coupled} becomes:
\begin{equation}\label{eq:eps_r_upper}
	\epsilon_{n,s}^r \leq (1+\hat{\beta})\,\epsilon_{n,s}^a + \hat{\beta}K^- + \eta_{n,s}.
\end{equation}

Since $\phi$ is non-decreasing, an upper bound on $\epsilon_{n,s}^r$ translates into an upper bound on $\phi(\epsilon_{n,s}^r)$. Moreover, by Eq.~\eqref{eq:phi_def}, $\phi$ is the pointwise \emph{maximum} of its two affine modes:
\begin{equation}\label{eq:phi_max}
	\phi(u)=\max\{(1-\alpha)\,u,\;u-D\},
\end{equation}
because $(1-\alpha)u\geq u-D$ exactly when $u\leq D/\alpha$.

This representation allows the supermartingale argument of Section~\ref{apdx:supermartingale} to treat the boarding noise \emph{linearly within each mode} (where its zero conditional mean is preserved), rather than through a lossy positive-part truncation. Evaluating $\phi$ at the noise-free upper bound $y=(1+\hat{\beta})\,x+\hat{\beta}K^-$ from~\eqref{eq:eps_r_upper} defines the \emph{dominance map}
\begin{equation}\label{eq:hat_phi}
\hat{\phi}(x)\triangleq\phi\!\big((1+\hat{\beta})\,x+\hat{\beta}K^-\big)=\max\{\hat{\phi}_L(x),\,\hat{\phi}_N(x)\},
\qquad
\hat{\phi}_L(x)\triangleq f\,x+c,
\quad
\hat{\phi}_N(x)\triangleq(1+\hat{\beta})\,x+\hat{\beta}K^--D,
\end{equation}
where $c=(1-\alpha)\hat{\beta}K^-$. Explicitly:
\begin{equation}\label{eq:hat_phi_explicit}
\hat{\phi}(x)=\begin{cases}
f\,x+c & \text{if } x\leq\bar{e}_L,\\[4pt]
(1+\hat{\beta})\,x+\hat{\beta}K^--D & \text{if } x>\bar{e}_L,
\end{cases}
\end{equation}
where $f=(1-\alpha)(1+\hat{\beta})$ and $\bar{e}_L=\frac{D-\alpha\hat{\beta}K^-}{\alpha(1+\hat{\beta})}$. In particular, for deterministic boarding ($\eta_{n,s}\equiv 0$), \eqref{eq:eps_r_upper} and the monotonicity of $\phi$ give the pathwise dominance $\epsilon_{n,s+1}^a\leq\hat{\phi}(\epsilon_{n,s}^a)+v_{n,s+1}$ on $\mathcal{G}^{(n)}$. For $\epsilon_{n,s}^a<0$ the same steps with $\hat{\beta}_s\le\hat{\beta}$ give $\hat{\phi}_s(\epsilon_{n,s}^a)\le\hat{\phi}(0)$, so $\hat{\phi}$ still dominates below the strip. The map $\hat{\phi}$ has two fixed points:
\begin{equation}\label{eq:fixed_points}
x_*=\frac{c}{\mu}=\frac{(1-\alpha)\hat{\beta}K^-}{\mu},\qquad\bar{e}_D=\frac{D-\hat{\beta}K^-}{\hat{\beta}},
\end{equation}
where $\mu\equiv 1-f=\alpha-(1-\alpha)\hat{\beta}$. Note that $\hat{\phi}(x)<x$ for all $x\in(x_*,\bar{e}_D)$ and that $\beta<\alpha$ implies $\mu>0$. Define the per-mode contraction gaps
\begin{equation}\label{eq:gaps_modes}
\gamma_L(x)\triangleq x-\hat{\phi}_L(x)=\mu\,x-c,
\qquad
\gamma_N(x)\triangleq x-\hat{\phi}_N(x)=D-\hat{\beta}K^--\hat{\beta}\,x,
\end{equation}
which are respectively increasing and decreasing in~$x$. The contraction gap of $\hat{\phi}$ is their minimum:
\begin{equation}\label{eq:contraction_gap}
\gamma(x)\triangleq x-\hat{\phi}(x)=\min\{\gamma_L(x),\gamma_N(x)\}=\begin{cases}
\mu\,x-c & x_*\leq x\leq\bar{e}_L,\\[4pt]
D-\hat{\beta}K^--\hat{\beta}\,x & \bar{e}_L<x\leq\bar{e}_D,
\end{cases}
\end{equation}
with $\gamma(x)>0$ for $x\in(x_*,\bar{e}_D)$.

Note that all quantities $x_*$, $\bar{e}_D$, $\bar{e}_L$, and $\gamma(\cdot)$ depend on $K^-$ but \emph{not} on the bus index~$n$. The interval $[x_*,\bar{e}_D]$ is non-empty provided
\begin{equation}\label{eq:nondegen}
D > \hat{\beta}\alpha K^-\!/\mu.
\end{equation}

\begin{figure}[ht!]
    \centering
    \includegraphics[scale=0.12]{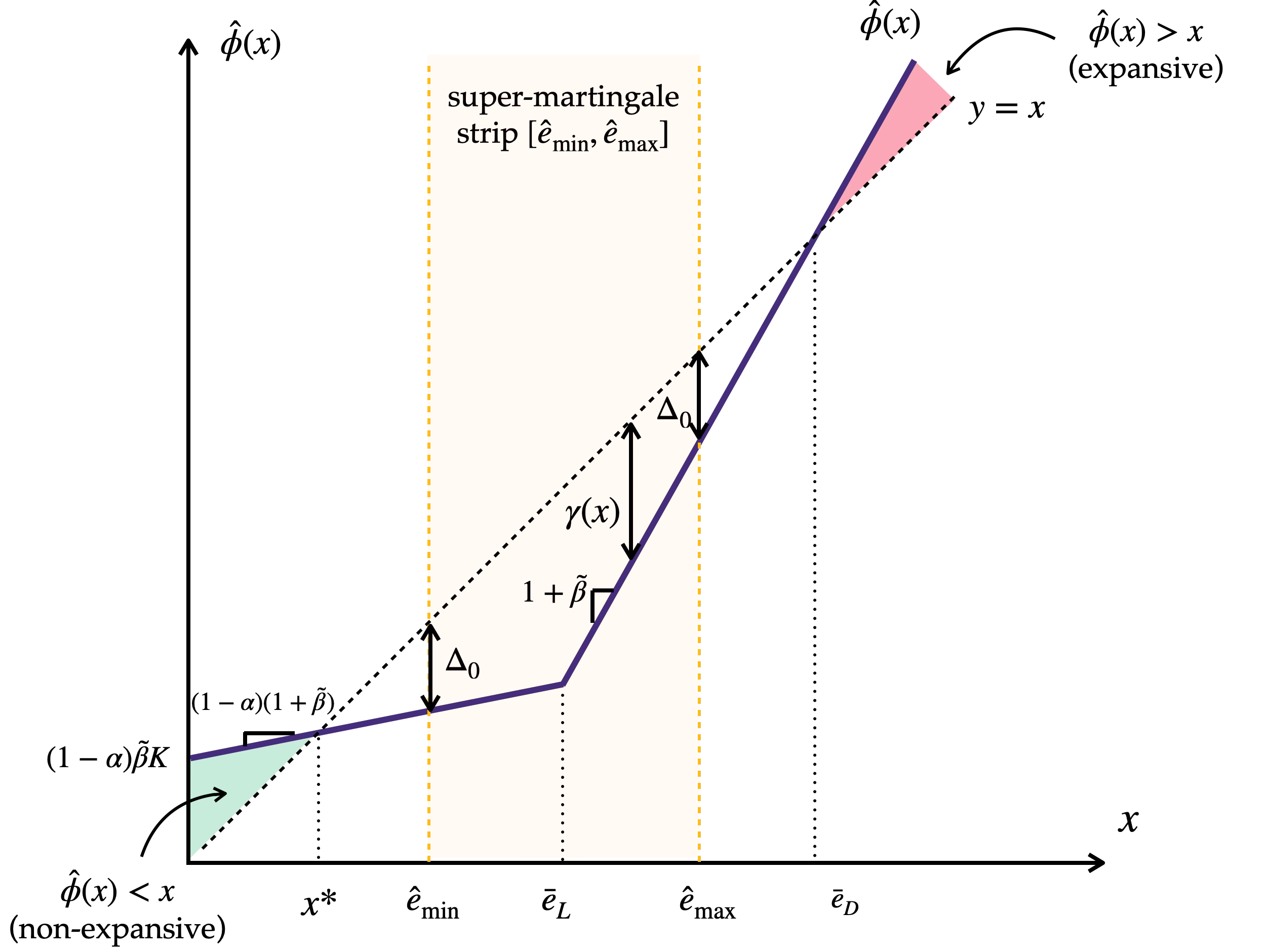}
    \caption{Properties of $\hat{\phi}(x)$.}\label{fig:hat_phi_relation}
\end{figure}

The relationships between the above symbols are illustrated in Fig.~\ref{fig:hat_phi_relation}.

\subsection{Towards bounding $\Pr[A_3]$ (II): an exponential supermartingale estimate}\label{apdx:supermartingale}

This section constructs an exponential of bus~$n$'s deviation, a process that decreases on average from stop to stop while the deviation stays in a suitable interval. Section~\ref{apdx:crossing} applies Doob's optional stopping theorem to this process when bounding $A_3$. Section~\ref{apdx:super_cond_sub} specifies the information structure and the process, Section~\ref{apdx:onestep_sub} bounds its growth over one stop, and Section~\ref{apdx:strip_sub} turns the one-step bound into an explicit interval of deviations, the ``strip'', on which the process is a supermartingale, and chooses the exponent.

\subsubsection{Setting: information structure and the process}\label{apdx:super_cond_sub}

Throughout we work on the event $\mathcal{G}^{(n)}$ of~\eqref{eq:good_event_def}, on which the dominance map of Section~\ref{apdx:dominance} controls bus~$n$'s dynamics up to the boarding noise $\eta_{n,s}$ and the travel-time noise $v_{n,s+1}$. The phrase ``decreases on average'' refers to a conditional expectation given the information available when bus~$n$ arrives at a stop, so we first specify that information. Let $\mathcal{F}_s$ be generated by all noise variables of buses $1,\ldots,n{-}1$ over the entire route, together with bus~$n$'s travel-time noises $v_{n,1},\ldots,v_{n,s}$ and boarding noises $\eta_{n,0},\ldots,\eta_{n,s-1}$; in words, $\mathcal{F}_s$ is what is known at the moment bus~$n$ arrives at stop~$s$, before boarding there, with the preceding buses' routes treated as fully revealed from the start. Three facts are used below. First, $\epsilon_{n,s}^a$ and the gap $g_{n,s}$ are $\mathcal{F}_s$-\emph{measurable}, i.e., deterministic functions of the noises that generate $\mathcal{F}_s$: unrolling the recursions \eqref{eq:evolve_same_bus} and \eqref{eq:epsilon_evolve_r_coupled} up to the arrival of bus~$n$ at stop~$s$ uses exactly those noises. Second, $\mathcal{G}^{(n)}\in\mathcal{F}_0\subseteq\mathcal{F}_s$: bus~$n{-}1$'s trajectory is a function of the noises of buses $1,\ldots,n{-}1$, so the indicator of $\mathcal{G}^{(n)}$ passes through every conditional expectation below as a constant. Third, the boarding noise $\eta_{n,s}$ obeys the conditional MGF bound~\eqref{eq:mgf_bound} given $\mathcal{F}_s$ (the conditional law of $\eta_{n,s}$ depends on the past only through $g_{n,s}$), and $v_{n,s+1}$ is independent of $(\mathcal{F}_s,\eta_{n,s})$.

The process of interest is $Z_s\triangleq\exp(\theta\,\epsilon_{n,s}^a)$, where $\theta>0$ is an exponent that remains free until the end of Section~\ref{apdx:strip_sub}: a larger $\theta$ will yield a stronger probability bound but a larger noise penalty, and the final choice balances the two. We seek the range of deviations on which $\{Z_s\}$ is a \emph{supermartingale}, that is, $E[Z_{s+1}\,|\,\mathcal{F}_s]\leq Z_s$. Throughout, fix an arbitrary $\delta>0$ and let $t_0(\delta)$ be as in Lemma~\ref{lem:mgf} (read at $\beta=\max_s\beta_s$, the narrowest such window on a heterogeneous route); the exponent will be constrained to $\theta\leq t_0(\delta)$ so that the MGF bound applies (the constraint is vacuous for deterministic boarding, where Lemma~\ref{lem:mgf} is not used).

\subsubsection{The one-step bound}\label{apdx:onestep_sub}

The MGF bound~\eqref{eq:mgf_bound} depends on the random gap $g_{n,s}$. To make the supermartingale condition depend only on $\epsilon_{n,s}^a$, we bound $g_{n,s}$ from above by a constant. By~\eqref{eq:def_g}, on $\mathcal{G}^{(n)}$ we have $-\epsilon_{n-1,s}^r\leq K^-$, and restricting to $\epsilon_{n,s}^a\leq\bar{e}_D$ (the strip constructed below lies entirely in this range) gives, via $\bar{e}_D+K^-=D/\hat{\beta}$ and $1/\hat{\beta}=(1-\beta)/\beta$:
\begin{equation}\label{eq:g_upper}
g_{n,s} \leq (1-\beta)H + \bar{e}_D + K^- \;=\;(1-\beta)\Big(H+\frac{D}{\beta}\Big)\;\triangleq\; \bar{g}_D.
\end{equation}
The bound $\bar{g}_D$ depends only on $(H,D,\beta)$. For a heterogeneous route the gap carries $(1-\beta_s)H$ rather than $(1-\beta)H$, so $g_{n,s}$ alone need not be $\le\bar{g}_D$; what enters below is the boarding-noise proxy, and $g_{n,s}\sigma_{b,s}^2\le\bar{g}_D\,\sigma_b^2$ since this product is increasing in $\beta_s\le\beta$. With $\sigma_s\le\sigma$, the constant $\sigma_{\text{eff}}^2$ below thus bounds the per-stop $\sigma_{\text{eff},s}^2=\sigma_s^2+(1+\delta)\,g_{n,s}\sigma_{b,s}^2$. Define the effective noise variance
\begin{equation}\label{eq:sigma_eff}
\sigma_{\text{eff}}^2 \;\triangleq\; \sigma^2 + (1+\delta)\,\sigma_b^2\,\bar{g}_D .
\end{equation}
Write $x=\epsilon_{n,s}^a$ and $y=(1+\hat{\beta})x+\hat{\beta}K^-$. From the recursion~\eqref{eq:evolve_same_bus}, $\epsilon_{n,s+1}^a=\phi(\epsilon_{n,s}^r)+v_{n,s+1}$, so
\begin{equation}\label{eq:Z_step}
E[Z_{s+1}\,|\,\mathcal{F}_s]\;=\;E\big[e^{\theta\,\phi(\epsilon_{n,s}^r)}\,\big|\,\mathcal{F}_s\big]\;e^{\theta^2\sigma^2/2},
\end{equation}
where the factor $e^{\theta^2\sigma^2/2}$ is the Gaussian MGF of $v_{n,s+1}$, which is independent of $(\mathcal{F}_s,\eta_{n,s})$. On $\mathcal{G}^{(n)}$, inequality~\eqref{eq:eps_r_upper} gives $\epsilon_{n,s}^r\leq y+\eta_{n,s}$ with the \emph{signed} noise $\eta_{n,s}$. Since $\phi$ is non-decreasing and equals the maximum of its two affine modes~\eqref{eq:phi_max}, and since $e^{\max\{a,b\}}\leq e^{a}+e^{b}$:
\begin{equation}\label{eq:two_mode_split}
e^{\theta\,\phi(\epsilon_{n,s}^r)}\;\leq\;e^{\theta\,\phi(y+\eta_{n,s})}\;\leq\;e^{\theta(1-\alpha)(y+\eta_{n,s})}+e^{\theta(y+\eta_{n,s}-D)}.
\end{equation}
Within each mode the noise enters linearly, so its zero conditional mean is preserved and no positive-part truncation is needed. Take conditional expectations in~\eqref{eq:two_mode_split} term by term. Since $y$ is $\mathcal{F}_s$-measurable, the MGF bound~\eqref{eq:mgf_bound} at the exponent $(1-\alpha)\theta$ (admissible, as $0\leq(1-\alpha)\theta\leq\theta\leq t_0(\delta)$) gives for the first term
\begin{equation}\label{eq:mode_L_bound}
E\big[e^{\theta(1-\alpha)(y+\eta_{n,s})}\,\big|\,\mathcal{F}_s\big]
\;=\;e^{\theta(1-\alpha)y}\,E\big[e^{\theta(1-\alpha)\eta_{n,s}}\,\big|\,\mathcal{F}_s\big]
\;\leq\;e^{\theta(1-\alpha)y}\,\exp\!\Big(\frac{\theta^2(1-\alpha)^2}{2}(1+\delta)\,\bar{g}_D\,\sigma_b^2\Big),
\end{equation}
where the last step also uses the gap bound $g_{n,s}\leq\bar{g}_D$ of~\eqref{eq:g_upper}, valid on $\mathcal{G}^{(n)}\cap\{x\leq\bar{e}_D\}$. The second term is treated identically, with exponent $\theta$ in place of $(1-\alpha)\theta$. Substitute the two bounds into~\eqref{eq:Z_step} and simplify: by the definition of $y$, the two exponents are precisely the modes of the dominance map~\eqref{eq:hat_phi}, $\theta(1-\alpha)y=\theta(fx+c)=\theta\,\hat{\phi}_L(x)$ and $\theta(y-D)=\theta\,\hat{\phi}_N(x)$, while $(1-\alpha)^2\leq 1$ lets both boarding factors merge with the Gaussian factor into $\exp(\theta^2\sigma_{\text{eff}}^2/2)$. The result is the one-step bound
\begin{equation}\label{eq:EZ_assembled}
E[Z_{s+1}\,|\,\mathcal{F}_s]
\;\leq\; \Big(e^{\theta\,\hat{\phi}_L(x)}+e^{\theta\,\hat{\phi}_N(x)}\Big)\,\exp\!\Big(\frac{\theta^2}{2}\,\sigma_{\text{eff}}^2\Big)
\qquad\text{on }\mathcal{G}^{(n)}\cap\{\epsilon_{n,s}^a\leq\bar{e}_D\}.
\end{equation}
By \eqref{eq:EZ_assembled}, the supermartingale requirement $E[Z_{s+1}|\mathcal{F}_s]\leq Z_s$ holds as soon as $\big(e^{\theta\hat{\phi}_L(x)}+e^{\theta\hat{\phi}_N(x)}\big)e^{\theta^2\sigma_{\text{eff}}^2/2}\leq e^{\theta x}$. Dividing both sides by $e^{\theta x+\theta^2\sigma_{\text{eff}}^2/2}$ and writing the result in terms of the per-mode contraction gaps $\gamma_L(x)=x-\hat{\phi}_L(x)$ and $\gamma_N(x)=x-\hat{\phi}_N(x)$ of~\eqref{eq:gaps_modes}, the requirement becomes
\begin{equation}\label{eq:super_cond}
e^{-\theta\,\gamma_L(x)}+e^{-\theta\,\gamma_N(x)}\;\leq\;\exp\!\Big(\!-\frac{\theta^2\sigma_{\text{eff}}^2}{2}\Big).
\end{equation}

When boarding is deterministic, $\eta_{n,s}\equiv 0$ and no mode splitting is needed: $E[Z_{s+1}|\mathcal{F}_s]=e^{\theta\hat{\phi}(\epsilon_{n,s}^a)}e^{\theta^2\sigma^2/2}$ directly, and the supermartingale condition is the classical
\begin{equation}\label{eq:super_cond_det}
	\gamma(\epsilon_{n,s}^a) \;\geq\; \frac{\theta\,\sigma^2}{2}.
\end{equation}

\subsubsection{The supermartingale strip}\label{apdx:strip_sub}

Condition~\eqref{eq:super_cond} fails at the two fixed points: at $x_*$ the gap $\gamma_L$ vanishes, so the first term alone equals $1$ while the right-hand side is below $1$, and likewise at $\bar{e}_D$ with $\gamma_N$. Moreover, the left-hand side of~\eqref{eq:super_cond} is convex in~$x$ (a sum of two exponentials of affine functions), so the set on which~\eqref{eq:super_cond} holds is a single, possibly empty, subinterval of $(x_*,\bar{e}_D)$. We now construct an explicit such subinterval; its width will enter the final crossing bound.\par

Requiring $\gamma_L(x)\geq\frac{\theta\sigma_{\text{eff}}^2}{2}$ and $\gamma_N(x)\geq\frac{\theta\sigma_{\text{eff}}^2}{2}$ would make each term of~\eqref{eq:super_cond} at most $e^{-\theta^2\sigma_{\text{eff}}^2/2}$, but the resulting bound on their sum, $2e^{-\theta^2\sigma_{\text{eff}}^2/2}$, is twice what~\eqref{eq:super_cond} allows. Therefore $\gamma_L$ and $\gamma_N$ must exceed $\frac{\theta\sigma_{\text{eff}}^2}{2}$ by additional amounts: introduce parameters $\kappa_L,\kappa_N\geq 0$ (their values are chosen in Corollary~\ref{cor:crossing_route}) and impose the two requirements $\gamma_L(x)\geq\Delta_L$ and $\gamma_N(x)\geq\Delta_N$, where
\begin{equation}\label{eq:margins}
\Delta_L\;\triangleq\;\frac{\theta\,\sigma_{\text{eff}}^2}{2}+\frac{\kappa_L}{\theta},
\qquad
\Delta_N\;\triangleq\;\frac{\theta\,\sigma_{\text{eff}}^2}{2}+\frac{\kappa_N}{\theta}.
\end{equation}
Under the two requirements, $e^{-\theta\gamma_L(x)}+e^{-\theta\gamma_N(x)}\leq e^{-\theta\Delta_L}+e^{-\theta\Delta_N}=e^{-\theta^2\sigma_{\text{eff}}^2/2}\big(e^{-\kappa_L}+e^{-\kappa_N}\big)$, so~\eqref{eq:super_cond} holds wherever both requirements do, provided $e^{-\kappa_L}+e^{-\kappa_N}\leq 1$. (For deterministic boarding, the condition~\eqref{eq:super_cond_det} has a single term, so no extra clearance is needed: $\kappa_L=\kappa_N=0$, with $\sigma_{\text{eff}}$ replaced by $\sigma$.)

Since $\gamma_L$ is increasing and $\gamma_N$ decreasing, the set on which both requirements hold is the interval delimited by the points where they become tight, $\gamma_L(\hat{e}_{\min})=\Delta_L$ and $\gamma_N(\hat{e}_{\max})=\Delta_N$; we call it the \emph{strip} $[\hat{e}_{\min},\hat{e}_{\max}]$, with
\begin{equation}\label{eq:strip_bounds}
\hat{e}_{\min}\;=\;x_*+\frac{\Delta_L}{\mu},\qquad\hat{e}_{\max}\;=\;\bar{e}_D-\frac{\Delta_N}{\hat{\beta}}.
\end{equation}
The strip width is
\begin{equation}\label{eq:strip_width}
\Delta_{\text{strip}}\;=\;\hat{e}_{\max}-\hat{e}_{\min}\;=\;(\bar{e}_D-x_*)-\frac{\Delta_L}{\mu}-\frac{\Delta_N}{\hat{\beta}},
\end{equation}
which is positive when $D$ is large enough; the precise requirement on $D$ is verified in Corollary~\ref{cor:crossing_route}. The values $\hat{e}_{\min}$ and $\hat{e}_{\max}$ are also marked in Fig.~\ref{fig:hat_phi_relation}. Note that $\hat{e}_{\min}=x_*+\Delta_L/\mu>0$ (as $x_*\geq 0$ and $\Delta_L>0$), so the process starts below the strip ($\epsilon_{n,0}^a=0$); and $\hat{e}_{\max}<\bar{e}_D$ (as $\Delta_N>0$), so the one-step bound~\eqref{eq:EZ_assembled} is available throughout the strip.

By \eqref{eq:margins} and \eqref{eq:strip_width}, the parameters $\kappa_L$ and $\kappa_N$ narrow the strip by $\frac{\kappa_L}{\theta\mu}$ and $\frac{\kappa_N}{\theta\hat{\beta}}$ respectively, and a narrower strip weakens the crossing bound of Section~\ref{apdx:crossing}, whose exponent is $\theta\Delta_{\text{strip}}$; both parameters should therefore be as small as possible. The requirement $e^{-\kappa_L}+e^{-\kappa_N}\leq 1$ does not allow both to be small (as $\kappa_N\to 0$ it forces $\kappa_L\to\infty$), but a less restrictive requirement is available. By the convexity noted above, the left-hand side of~\eqref{eq:super_cond} attains its maximum over the strip at one of the two endpoints; and at each endpoint only one gap is tight, while the other exceeds its margin by a multiple of the strip width:
\begin{equation}
\gamma_N(\hat{e}_{\min})=\Delta_N+\hat{\beta}\,\Delta_{\text{strip}},
\qquad
\gamma_L(\hat{e}_{\max})=\Delta_L+\mu\,\Delta_{\text{strip}}.
\end{equation}
Hence~\eqref{eq:super_cond} holds throughout the strip if and only if it holds at the two endpoints, i.e.\ iff
\begin{equation}\label{eq:edge_cond}
e^{-\kappa_L}+e^{-\kappa_N-\theta\hat{\beta}\Delta_{\text{strip}}}\;\leq\;1,
\qquad\text{and}\qquad
e^{-\kappa_L-\theta\mu\Delta_{\text{strip}}}+e^{-\kappa_N}\;\leq\;1 ,
\end{equation}
in which the cross-terms come discounted by the factors $e^{-\theta\hat{\beta}\Delta_{\text{strip}}}$ and $e^{-\theta\mu\Delta_{\text{strip}}}$, so that small values of $\kappa_L$ and $\kappa_N$ become admissible simultaneously.
The asymmetric assignment of the discounts works in our favor: the expensive $\kappa_N$ only needs to control the fast-decaying cross-term $e^{-\theta\mu\Delta_{\text{strip}}}$ at the upper edge, so a tiny $\kappa_N$ suffices; the cheap $\kappa_L$ takes on the slowly decaying cross-term $e^{-\theta\hat{\beta}\Delta_{\text{strip}}}$ at the lower edge. For deterministic boarding, $\gamma(x)\geq\theta\sigma^2/2$ holds on the strip by construction and~\eqref{eq:edge_cond} is not needed.

\paragraph{Choice of $\theta$.}
The crossing exponent derived in Section~\ref{apdx:crossing} is
\begin{equation}\label{eq:exponent_identity}
\theta\,\Delta_{\text{strip}}\;=\;\theta\,(\bar{e}_D-x_*)-\frac{\theta^2\sigma_{\text{eff}}^2}{2}\Big(\frac{1}{\mu}+\frac{1}{\hat{\beta}}\Big)-\Lambda,
\qquad
\Lambda\;\triangleq\;\frac{\kappa_L}{\mu}+\frac{\kappa_N}{\hat{\beta}}.
\end{equation}
The right-hand side of~\eqref{eq:exponent_identity} is a concave quadratic in~$\theta$, maximized at
\begin{equation}\label{eq:theta_choice_stoch}
\theta_*\;\triangleq\;\frac{(\bar{e}_D-x_*)\,\mu\hat{\beta}}{\sigma_{\text{eff}}^2\,(\mu+\hat{\beta})},
\qquad\text{yielding}\qquad
\theta_*\Delta_{\text{strip}}\;=\;C_0\,\frac{(\bar{e}_D-x_*)^2}{\sigma_{\text{eff}}^2}-\Lambda,
\end{equation}
with $C_0=\frac{\mu\hat{\beta}}{2(\mu+\hat{\beta})}$ as in~\eqref{eq:C0}. However, Lemma~\ref{lem:mgf} requires $\theta\leq t_0(\delta)$, so we set $\theta=\min\{\theta_*,\,t_0(\delta)\}$. Two regimes arise:
\begin{itemize}
\item If $\theta_*\leq t_0(\delta)$, i.e.\ $\theta_*$ is admissible: all explicit formulas --- in particular the slack condition \eqref{eq:slack_stoch} --- hold verbatim. This is the typical case: in the parameter ranges of Section~\ref{sec:required_slack}, $\theta_*$ is of order $10^{-2}\,\mathrm{s}^{-1}$. Note that $\theta_*$ does not grow with~$D$: since $\sigma_{\text{eff}}^2$ grows linearly in~$D$ through $\bar{g}_D$, as $D\to\infty$ the exponent $\theta_*$ saturates at the constant $\bar{\theta}\triangleq\frac{\mu\hat{\beta}}{(1+\delta)\,\sigma_b^2\,(\mu+\hat{\beta})}$; indeed $\theta_*\leq\bar{\theta}$ always, because $\bar{e}_D-x_*\leq\bar{e}_D+K^-=D/\hat{\beta}\leq\bar{g}_D\leq\sigma_{\text{eff}}^2/((1+\delta)\sigma_b^2)$.
\item If $\theta_*>t_0(\delta)$: fix $\theta=\min\{t_0(\delta),\bar{\theta}\}$, a positive constant independent of~$D$. Using $\theta\leq\bar{\theta}$, i.e.\ $\theta(1+\delta)\sigma_b^2(\frac{1}{\mu}+\frac{1}{\hat{\beta}})\leq 1$, together with $\bar{g}_D=(1-\beta)H+(\bar{e}_D-x_*)+x_*+K^-$ in~\eqref{eq:sigma_eff}, the identity~\eqref{eq:exponent_identity} gives
\begin{equation}\label{eq:exponent_linear}
\theta\,\Delta_{\text{strip}}
\;\geq\;\frac{\theta}{2}\,(\bar{e}_D-x_*)-C_1,
\qquad
C_1\;\triangleq\;\frac{\theta^2\sigma^2}{2}\Big(\frac{1}{\mu}+\frac{1}{\hat{\beta}}\Big)+\frac{\theta}{2}\big((1-\beta)H+x_*+K^-\big)+\Lambda,
\end{equation}
where $C_1$ is independent of~$D$. The exponent still grows linearly in $\bar{e}_D$ (hence in~$D$), so a finite required slack $D^{*}(S,\xi)$ exists in all cases; only the closed-form expression \eqref{eq:slack_stoch} requires $\theta_*\leq t_0(\delta)$.
\end{itemize}
For deterministic boarding neither constraint arises (the Gaussian MGF is finite globally and Lemma~\ref{lem:mgf} is not invoked), so $\theta=\theta_*$ with $\sigma_{\text{eff}}^2=\sigma^2$ and $\Lambda=0$.

\subsection{Bounding $\Pr[A_3]$ (III): a per-excursion crossing bound}\label{apdx:crossing}

We first record the event to be bounded,
\begin{equation}\label{eq:A3_def}
A_3=\big\{\epsilon_{n,s'}^a\geq \hat{e}_{\max}\ \text{for some } s'\leq S\big\}\cap A_2^c,
\end{equation}
where $\hat{e}_{\max}$ is the upper edge of the strip constructed in Section~\ref{apdx:supermartingale}. We now use the supermartingale property established there to bound the probability that $\epsilon_{n,s}^a$ crosses the upper boundary $\hat{e}_{\max}$ of the strip during a single visit to the strip.

We index excursions by the \emph{pre-entry stop} that precedes them. Fix a stop $s\geq 0$ and condition on the $\mathcal{F}_s$-measurable event $\{\epsilon_{n,s}^a<\hat{e}_{\min}\}$ that the process sits below the strip at stop~$s$. The \emph{excursion} associated with~$s$ starts at stop $s+1$ and ends at the stopping time
\begin{equation}\label{eq:tau_def}
\tau\;\triangleq\;\min\big(\min\{u\geq s+1:\epsilon_{n,u}^a\notin[\hat{e}_{\min},\hat{e}_{\max})\},\,S\big),
\end{equation}
the first stop at or after $s+1$ at which the process leaves $[\hat{e}_{\min},\hat{e}_{\max})$, capped at the end of the route~$S$. We say the excursion \emph{exits upward} if $\epsilon_{n,\tau}^a\geq\hat{e}_{\max}$. Two boundary cases are worth noting and are covered by the argument below: if $\epsilon_{n,s+1}^a\geq\hat{e}_{\max}$, the process jumps across the strip in a single step, $\tau=s+1$, and the excursion exits upward immediately; if instead $\epsilon_{n,s+1}^a<\hat{e}_{\min}$, the process has not entered the strip, $\tau=s+1$, and no upward exit occurs. Working from the deterministic pre-entry stop~$s$ keeps every conditioning $\sigma$-algebra below ($\mathcal{F}_s$ and $\mathcal{F}_{s+1}$) at a fixed time, avoiding the $\sigma$-algebra $\mathcal{F}_{\tau_1-1}$ at a non-stopping time.

\begin{lemma}\label{lem:crossing}
Assume the conditions in Eq.~\eqref{eq:edge_cond} hold (for deterministic boarding they are vacuous; read $\sigma_{\text{eff}}=\sigma$ and $\kappa_L=\kappa_N=0$ throughout). On $\mathcal{G}^{(n)}$, for every pre-entry stop~$s$ the associated excursion exits upward with conditional probability, given $\mathcal{F}_s$ and on the event $\{\epsilon_{n,s}^a<\hat{e}_{\min}\}$, at most
\begin{equation}\label{eq:p_up}
\Pr\!\big[\text{upward exit}\,\big|\,\mathcal{F}_s\big]\;\leq\;\exp\!\big({-}\theta\,\Delta_{\text{strip}}\big).
\end{equation}
\end{lemma}

\begin{proof}
Fix a pre-entry stop~$s$ and work on the $\mathcal{F}_s$-measurable event $\{\epsilon_{n,s}^a<\hat{e}_{\min}\}$; all statements below are understood on $\mathcal{G}^{(n)}$, with $\tau$ as in~\eqref{eq:tau_def}.

\emph{Stopped supermartingale.} For $u$ with $s+1\leq u<\tau$ the process lies in $[\hat{e}_{\min},\hat{e}_{\max})$, so the supermartingale condition~\eqref{eq:super_cond} (resp.~\eqref{eq:super_cond_det}) holds and gives $E[Z_{u+1}\,|\,\mathcal{F}_u]\leq Z_u$ on the $\mathcal{F}_u$-measurable event $\{\tau>u\}$. On the complementary event $\{\tau\leq u\}$ the stopped process is constant, $Z_{\min(u+1,\tau)}=Z_{\min(u,\tau)}=Z_\tau$, directly from the definition of $\min(\cdot,\tau)$. So $\{Z_{\min(u,\tau)}\}_{u\geq s+1}$ is a supermartingale. Since $\tau\leq S$ is bounded, Doob's optional stopping theorem, applied between the deterministic stop $s+1$ and~$\tau$, gives
\begin{equation}\label{eq:doob}
E[Z_{\tau}\,|\,\mathcal{F}_{s+1}]\leq Z_{s+1},
\end{equation}
which also holds trivially (with equality) when $\tau=s+1$.

\emph{One-step entry bound (at the fixed stop~$s$).} Since $s$ is a deterministic stop and $x=\epsilon_{n,s}^a<\hat{e}_{\min}<\bar{e}_D$, the one-step bound~\eqref{eq:EZ_assembled} applies at~$s$. As $\hat{\phi}_L$ and $\hat{\phi}_N$ are increasing, $\hat{\phi}_L(x)\leq\hat{\phi}_L(\hat{e}_{\min})=\hat{e}_{\min}-\Delta_L$ and $\hat{\phi}_N(x)\leq\hat{\phi}_N(\hat{e}_{\min})=\hat{e}_{\min}-\Delta_N-\hat{\beta}\Delta_{\text{strip}}$. Substituting into~\eqref{eq:EZ_assembled} and using the margins~\eqref{eq:margins} and the first edge condition in~\eqref{eq:edge_cond}:
\begin{align}
E[Z_{s+1}\,|\,\mathcal{F}_{s}]
&\leq \Big(e^{\theta(\hat{e}_{\min}-\Delta_L)}+e^{\theta(\hat{e}_{\min}-\Delta_N-\hat{\beta}\Delta_{\text{strip}})}\Big)\,e^{\theta^2\sigma_{\text{eff}}^2/2}\nonumber\\
&= e^{\theta\hat{e}_{\min}}\Big(e^{-\kappa_L}+e^{-\kappa_N-\theta\hat{\beta}\Delta_{\text{strip}}}\Big)
\;\leq\; e^{\theta\hat{e}_{\min}}.\label{eq:entry_bound}
\end{align}
(For deterministic boarding the same conclusion follows from $E[Z_{s+1}|\mathcal{F}_{s}]=e^{\theta\hat{\phi}(x)}e^{\theta^2\sigma^2/2}\leq e^{\theta(\hat{e}_{\min}-\theta\sigma^2/2)}e^{\theta^2\sigma^2/2}=e^{\theta\hat{e}_{\min}}$.)

\emph{Chaining via the tower property.} Since $\mathcal{F}_s\subseteq\mathcal{F}_{s+1}$, combining~\eqref{eq:doob} and~\eqref{eq:entry_bound},
\begin{equation}\label{eq:chain}
E[Z_{\tau}\,|\,\mathcal{F}_s]=E\big[E[Z_{\tau}\,|\,\mathcal{F}_{s+1}]\,\big|\,\mathcal{F}_s\big]\leq E[Z_{s+1}\,|\,\mathcal{F}_s]\leq e^{\theta\hat{e}_{\min}}.
\end{equation}

\emph{Exit bound.} On an upward exit, $\epsilon_{n,\tau}^a\geq\hat{e}_{\max}$, and $Z_{\tau}\geq 0$ always, so
\begin{equation}\label{eq:exit_bound}
E[Z_{\tau}\,|\,\mathcal{F}_s]\geq e^{\theta\hat{e}_{\max}}\,\Pr\!\big[\text{upward exit}\,\big|\,\mathcal{F}_s\big].
\end{equation}

\emph{Combining.} From~\eqref{eq:chain} and~\eqref{eq:exit_bound}, $e^{\theta\hat{e}_{\max}}\,\Pr[\text{upward exit}\,|\,\mathcal{F}_s]\leq e^{\theta\hat{e}_{\min}}$, so $\Pr[\text{upward exit}\,|\,\mathcal{F}_s]\leq\exp(-\theta(\hat{e}_{\max}-\hat{e}_{\min}))=\exp(-\theta\,\Delta_{\text{strip}})$ on $\{\epsilon_{n,s}^a<\hat{e}_{\min}\}$.
\end{proof}

Note that, relative to the cruder argument that bounds the entry step by $\hat{\phi}(x)<\hat{e}_{\min}$ alone, \eqref{eq:entry_bound} absorbs the entry-step noise factor $e^{\theta^2\sigma_{\text{eff}}^2/2}$ into the margins, so no additional $\tfrac{1}{2}\theta^2\sigma_{\text{eff}}^2$ appears in the final exponent.

\begin{corollary}[Bound on the crossing event $A_3$]\label{cor:crossing_route}
Set $\theta$ as in Section~\ref{apdx:supermartingale} and, for stochastic boarding, choose
\begin{equation}\label{eq:kappa_choice}
\kappa_L=\ln\frac{1}{1-(\xi/3S)^{\hat{\beta}}},
\qquad
\kappa_N=\ln\frac{1}{1-(\xi/3S)^{\mu}},
\qquad\text{so that}\qquad
\Lambda=\frac{\kappa_L}{\mu}+\frac{\kappa_N}{\hat{\beta}}=\Lambda_{S,\xi}
\end{equation}
as defined in~\eqref{eq:cor_Lambda}. If $D\geq D^{*}(S,\xi)$, with $D^{*}$ given by~\eqref{eq:slack_det} for deterministic boarding or by the root of~\eqref{eq:slack_stoch} for stochastic boarding (with $\theta_*\leq t_0(\delta)$), then conditions~\eqref{eq:edge_cond} hold and the event $A_3$ of~\eqref{eq:A3_def} satisfies
\begin{equation}\label{eq:crossing_route}
\Pr[A_3]\;=\;\Pr\!\Big[\epsilon_{n,s}^a\geq\hat{e}_{\max}\ \text{for some } s\leq S,\ \mathcal{G}^{(n)}\Big]\;\leq\;S\,e^{-\theta\Delta_{\text{strip}}}\;<\;\frac{\xi}{3}.
\end{equation}
\end{corollary}

\begin{proof}
Write $q\triangleq\xi/(3S)\in(0,1)$ and $A_0\triangleq\ln(1/q)=\ln(3S/\xi)$.

\emph{(a) The slack conditions imply $\theta\Delta_{\text{strip}}>A_0$.} With $\kappa_L,\kappa_N$ fixed by~\eqref{eq:kappa_choice}, $\Delta_{\text{strip}}$ is a deterministic quantity. Using $\bar{e}_D-x_*=\frac{D}{\hat{\beta}}-\frac{\alpha K^-}{\mu}$ (from~\eqref{eq:fixed_points} and $\mu+(1-\alpha)\hat{\beta}=\alpha$), the identity~\eqref{eq:theta_choice_stoch} shows that, for $\theta=\theta_*$,
\begin{equation}
\theta_*\Delta_{\text{strip}}\;=\;C_0\,\frac{(\bar{e}_D-x_*)^2}{\sigma_{\text{eff}}^2}-\Lambda_{S,\xi}\;>\;A_0
\qquad\Longleftrightarrow\qquad
\text{\eqref{eq:slack_stoch}},
\end{equation}
where $\sigma_{\text{eff}}^2=\sigma^2+(1+\delta)\sigma_b^2(1-\beta)(H+D/\beta)$ by~\eqref{eq:g_upper}--\eqref{eq:sigma_eff}. For deterministic boarding, $\Lambda=0$, $\sigma_{\text{eff}}=\sigma$, and $C_0(\bar{e}_D-x_*)^2/\sigma^2>A_0$ is exactly the condition $D>D^{*}(S,\xi)$ of~\eqref{eq:slack_det}. In particular $\theta\Delta_{\text{strip}}>0$, so the strip is non-degenerate, and \eqref{eq:slack_det}--\eqref{eq:slack_stoch} also imply the fixed-point ordering $\bar{e}_D>x_*$ of~\eqref{eq:nondegen}.

\emph{(b) $\theta\Delta_{\text{strip}}>A_0$ implies the edge conditions~\eqref{eq:edge_cond}.} By~\eqref{eq:kappa_choice}, $e^{-\kappa_L}=1-q^{\hat{\beta}}$ and $e^{-\kappa_N}=1-q^{\mu}$. Then, using $e^{-\theta\hat{\beta}\Delta_{\text{strip}}}<q^{\hat{\beta}}$ and $e^{-\theta\mu\Delta_{\text{strip}}}<q^{\mu}$:
\begin{equation}
e^{-\kappa_L}+e^{-\kappa_N-\theta\hat{\beta}\Delta_{\text{strip}}}
<(1-q^{\hat{\beta}})+(1-q^{\mu})\,q^{\hat{\beta}}
=1-q^{\mu+\hat{\beta}}<1,
\end{equation}
and symmetrically $e^{-\kappa_L-\theta\mu\Delta_{\text{strip}}}+e^{-\kappa_N}<(1-q^{\hat{\beta}})q^{\mu}+(1-q^{\mu})=1-q^{\mu+\hat{\beta}}<1$.

\emph{(c) Conclusion.} On $\mathcal{G}^{(n)}$, the process starts below the strip ($\epsilon_{n,0}^a=0<\hat{e}_{\min}$), so it can first reach the level $\hat{e}_{\max}$ only as the upward exit of the excursion associated with some pre-entry stop $s\in\{0,\dots,S-1\}$ at which $\epsilon_{n,s}^a<\hat{e}_{\min}$. Hence
\begin{equation*}
\big\{\epsilon_{n,s}^a\geq\hat{e}_{\max}\text{ for some }s\leq S\big\}\cap\mathcal{G}^{(n)}\;\subseteq\;\bigcup_{s=0}^{S-1}\big\{\epsilon_{n,s}^a<\hat{e}_{\min},\ \text{excursion at }s\text{ exits upward}\big\}.
\end{equation*}
By~(b), Lemma~\ref{lem:crossing} applies; taking expectations of the conditional bound~\eqref{eq:p_up} on each $\mathcal{F}_s$-event $\{\epsilon_{n,s}^a<\hat{e}_{\min}\}$ and summing over the (at most $S$) pre-entry stops yields $\Pr[\epsilon_{n,s}^a\geq\hat{e}_{\max}\text{ for some }s\leq S,\,\mathcal{G}^{(n)}]\leq S\,e^{-\theta\Delta_{\text{strip}}}<S\,e^{-A_0}=\xi/3$ by~(a). Since $\mathcal{G}^{(n)}=A_2^c$, the event in question is exactly $A_3$ of~\eqref{eq:A3_def}.
\end{proof}

If $\theta_*>t_0(\delta)$, part~(a) is replaced by the linear lower bound~\eqref{eq:exponent_linear}: $\theta\Delta_{\text{strip}}\geq\tfrac{\theta}{2}(\bar{e}_D-x_*)-C_1>A_0$ for all $D$ exceeding a finite (slightly larger) threshold, and parts (b)--(c) are unchanged.

\paragraph{Conclusion.}

Set
\begin{equation}\label{eq:M_def}
M\;\triangleq\;\max\{M_-,\hat e_{\max}\}.
\end{equation}
If $|\epsilon_{n,s}^a|>M$, then either $\epsilon_{n,s}^a<-M\leq-M_-$, which is $A_1$, or
$\epsilon_{n,s}^a>M\geq\hat e_{\max}$. In the second case either $A_2$ occurs, or
$A_2^c$ holds and $\epsilon_{n,s}^a\geq\hat e_{\max}$ at stop~$s$, which is $A_3$.
Hence $\{|\epsilon_{n,s}^a|>M\}\subseteq A_1\cup A_2\cup A_3$, and the bounds of
Appendices~\ref{apdx:negative}, \ref{apdx:A2} and~\ref{apdx:crossing} give
\begin{equation}
\Pr[|\epsilon_{n,s}^a|>M]\leq\Pr[A_1]+\Pr[A_2]+\Pr[A_3]
<\frac{\xi}{3(S+1)}+\frac{\xi}{3}+\frac{\xi}{3}<\xi.
\end{equation}
Since $M_-$, $K^-$ and $\hat e_{\max}$ do not depend on $n$ or $s$, the same $M$ and
bound hold for every bus and stop, which establishes~\eqref{eq:thm_arrival} with
$M(S,\xi)=M$.

\paragraph{Explicit form and scaling of $M$.}
The level $M$ is an explicit function of the slack threshold $D=D^{*}(S,\xi)$ of Corollary~\ref{cor:required_slack}, from which its growth in $(S,\xi)$ follows. Write $W\triangleq\bar e_D-x_*=D^{*}/\hat{\beta}-\alpha K^-/\mu$ and $\mathcal{L}\triangleq\ln(3S/\xi)+\Lambda_{S,\xi}$. Substituting $\Delta_N$ from~\eqref{eq:margins} and $\theta_*$ from~\eqref{eq:theta_choice_stoch} into $\hat e_{\max}=\bar e_D-\Delta_N/\hat{\beta}$ gives
\begin{equation}\label{eq:emax_affine}
\hat e_{\max}=x_*+\kappa\,W-\frac{\kappa_N}{\theta_*\hat{\beta}},
\qquad \kappa\triangleq\frac{\mu+2\hat{\beta}}{2(\mu+\hat{\beta})}\in(0,1),
\end{equation}
which is affine in the threshold slack $D^{*}$ with slope $\kappa/\hat{\beta}$. At $D=D^{*}$ the slack condition~\eqref{eq:slack_stoch} holds with equality, $C_0W^2=\mathcal{L}\,\sigma_{\text{eff}}^2$, so $W=\sqrt{\mathcal{L}/C_0}\,\sigma_{\text{eff}}(D^{*})$. Writing $D^{*}=\hat{\beta}(W+\alpha K^-/\mu)$ and using $(1-\beta)\hat{\beta}/\beta=1$ in~\eqref{eq:sigma_eff} turns the dependence of $\sigma_{\text{eff}}$ on $D^{*}$ into a quadratic,
\begin{equation}\label{eq:seff_quadratic}
\sigma_{\text{eff}}^2-(1+\delta)\sigma_b^2\sqrt{\mathcal{L}/C_0}\,\sigma_{\text{eff}}-a=0,
\qquad a\triangleq\sigma^2+(1+\delta)\sigma_b^2\big[(1-\beta)H+\alpha K^-/\mu\big],
\end{equation}
whose positive root determines $\hat e_{\max}$ through~\eqref{eq:emax_affine}. Since $-\kappa_N/(\theta_*\hat{\beta})\le0$ and $x_*=(1-\alpha)\hat{\beta}K^-/\mu$, dropping the nonpositive term in~\eqref{eq:emax_affine} and substituting $W=D^{*}/\hat{\beta}-\alpha K^-/\mu$ yields $\hat e_{\max}\le(\kappa/\hat{\beta})D^{*}-\frac{\kappa\alpha-(1-\alpha)\hat{\beta}}{\mu}K^-$, hence, with $M_-=K^--\beta H$,
\begin{equation}\label{eq:M_scaling}
M(S,\xi)=\max\{M_-,\hat e_{\max}\}\;\le\;\max\Big\{K^--\beta H,\ \ \frac{\kappa}{\hat{\beta}}\,D^{*}-\frac{\kappa\alpha-(1-\alpha)\hat{\beta}}{\mu}\,K^-\Big\},
\end{equation}
the explicit bound of Corollary~\ref{cor:required_slack}; the dropped term $\kappa_N/(\theta_*\hat{\beta})\ge0$ only makes the true $M(S,\xi)$ smaller. Here $\sigma_{\text{eff}}(D^{*})$ is the larger root of~\eqref{eq:seff_quadratic}, exceeding $\sigma$ and enlarging $D^{*}$ (hence $\hat e_{\max}$) by an amount controlled by $\sigma_b^2$, negligible while $D^{*}\ll\hat{\beta}\sigma^2/((1+\delta)\sigma_b^2)$.

\emph{Validity for every deployed slack $D\ge D^{*}$.} The level $M(S,\xi)$ is computed at the minimal slack $D=D^{*}$, yet it bounds the deviations for any larger deployed slack. On the late side, the truncation $\phi_D(x)=\max\{(1-\alpha)x,\,x-D\}$ of~\eqref{eq:phi_max} is nonincreasing in~$D$, so under identical noise $\epsilon^a_{n,s}(D)\le\epsilon^a_{n,s}(D^{*})$ pathwise; hence $\Pr[\epsilon^a_{n,s}(D)>\hat e_{\max}]\le\Pr[\epsilon^a_{n,s}(D^{*})>\hat e_{\max}]<\xi/3$. On the early side, the comparison process~\eqref{eq:check_eps} does not depend on~$D$, so $\Pr[\epsilon^a_{n,s}(D)<-M_-]\le\Pr[\check{\epsilon}_s^{(n)}<-M_-]<\xi/(3(S+1))$ uniformly in~$D$. Therefore $\Pr[|\epsilon^a_{n,s}(D)|>M(S,\xi)]<\xi$ for every $D\ge D^{*}$, with the same $M(S,\xi)$. Finally $M_-,K^-,x_*$ and $\hat e_{\max}$ carry no bus index, so $M(S,\xi)$ is uniform in~$n$.

\section{Proof of Proposition~\ref{thm:stability_rtd}}\label{apdx:proof_stability_rtd}
\setcounter{equation}{0} \renewcommand{\theequation}{E.\arabic{equation}}
\renewcommand{\theHequation}{E.\arabic{equation}}

\setcounter{lemma}{0} \renewcommand{\thelemma}{F.\arabic{lemma}}

\setcounter{corollary}{0} \renewcommand{\thecorollary}{F.\arabic{corollary}}

This appendix proves Proposition~\ref{thm:stability_rtd}. It reuses the notation, the events $A_1,A_2,A_3$, the constants $M,M_-,K^-$, and the tail bounds on $A_1,A_2,A_3$ established in Appendix~\ref{apdx:proof_stability}. The RTD deviation $\epsilon_{n,s}^r$ differs from $\epsilon_{n,s}^a$ by the dwell-time deviation, so it is controlled by those same three events together with a tail bound on the boarding noise $\eta_{n,s}$ at the fixed stop (Lemma~\ref{lem:noise_tail} below).

\begin{proof}[Proof of Proposition~\ref{thm:stability_rtd}]
Let $A_1,A_2,A_3$ be the events and $M$, $M_-$, $K^-$ the constants from the proof of Proposition~\ref{thm:stability} (Appendix~\ref{apdx:proof_stability}); the worst-case reduction stated there applies here as well, with $\sigma_{b,s}\le\sigma_b$ bounding the boarding noise at the fixed stop, and define
\begin{equation}\label{eq:Mr_def}
\bar{g}\,\triangleq\,(1-\beta)H+M+K^-,
\quad
L\,\triangleq\,\sqrt{2(1+\delta)\,\bar{g}\,\sigma_b^2\,\ln\!\Big(\frac{6(S{+}1)}{\xi\,S}\Big)},
\quad
M^r\,\triangleq\,\max\big\{K^-,\;(1+\hat{\beta})M+\hat{\beta}K^-+L\big\},
\end{equation}
where $\delta>0$ is the parameter of Lemma~\ref{lem:mgf} (for deterministic boarding, set $L=0$). Add a fourth event $A_4\triangleq\{|\eta_{n,s}|>L\}$.

Since dwell times are nonnegative, on $A_1^c$ we have $\epsilon_{n,s}^r\geq\epsilon_{n,s}^a-\beta H\geq-M_--\beta H=-K^-\geq-M^r$. Next, suppose none of $A_1,\ldots,A_4$ occurs. Then $|\epsilon_{n,s}^a|\leq M$ as established in Appendix~\ref{apdx:proof_stability}, $\epsilon_{n-1,s}^r\geq-K^-$ (from $A_2^c$), and $\eta_{n,s}\leq L$ (from $A_4^c$); substituting into the coupling identity~\eqref{eq:epsilon_evolve_r_coupled}:
\begin{equation}
\epsilon_{n,s}^r=(1+\hat{\beta})\,\epsilon_{n,s}^a-\hat{\beta}\,\epsilon_{n-1,s}^r+\eta_{n,s}\;\leq\;(1+\hat{\beta})M+\hat{\beta}K^-+L\;\leq\;M^r.
\end{equation}
Therefore
\begin{equation}
\big\{|\epsilon_{n,s}^r|>M^r\big\}\;\subseteq\;A_1\cup A_2\cup A_3\cup A_4,
\qquad
\Pr\big[|\epsilon_{n,s}^r|>M^r\big]\;\leq\;\Pr[A_1]+\Pr[A_2]+\Pr[A_3]+\Pr\big[A_4\cap A_1^c\cap A_2^c\cap A_3^c\big].
\end{equation}
The first three terms are bounded by $\frac{\xi}{3(S+1)}+\frac{\xi}{3}+\frac{\xi}{3}$ exactly as in Appendix~\ref{apdx:proof_stability}. For the last term, note that when none of $A_1,A_2,A_3$ occurs, the gap~\eqref{eq:def_g} between bus~$n$'s arrival and bus~$n{-}1$'s RTD satisfies
\begin{equation}
g_{n,s}=(1-\beta)H+\epsilon_{n,s}^a-\epsilon_{n-1,s}^r\leq(1-\beta)H+M+K^-=\bar{g}.
\end{equation}
A Chernoff bound based on the conditional MGF estimate of Lemma~\ref{lem:mgf} then gives (Lemma~\ref{lem:noise_tail} below):
\begin{equation}
\Pr\big[A_4\cap A_1^c\cap A_2^c\cap A_3^c\big]\;\leq\;\Pr\big[|\eta_{n,s}|>L,\;g_{n,s}\leq\bar{g}\big]\;\leq\;2\exp\!\Big({-}\frac{L^2}{2(1+\delta)\,\bar{g}\,\sigma_b^2}\Big)\;=\;\frac{\xi\,S}{3(S{+}1)},
\end{equation}
where the last equality is the choice of $L$ in~\eqref{eq:Mr_def}. (Lemma~\ref{lem:noise_tail} requires $L/((1+\delta)\bar{g}\sigma_b^2)\leq t_0(\delta)$; the requirement relaxes as $D$ grows and holds in the parameter ranges considered here; otherwise $L$ is enlarged by a constant factor, which only increases~$M^r$, see below.) The total is
\begin{equation}
\Pr\big[|\epsilon_{n,s}^r|>M^r\big]\;<\;\frac{\xi}{3(S{+}1)}+\frac{\xi}{3}+\frac{\xi}{3}+\frac{\xi\,S}{3(S{+}1)}\;=\;\xi,
\end{equation}
with strict inequality from the $A_3$ term. Note that $A_1$ and $A_4$, the two events at the fixed stop~$s$, together use exactly $\frac{\xi}{3}$: the negative tail $A_1$ needs only $\frac{\xi}{3(S+1)}$, and the boarding noise $A_4$ takes the remaining $\frac{\xi S}{3(S+1)}$. Since $M^r$ does not depend on $n$ or~$s$, \eqref{eq:thm_rtd} follows with $M^r(S,\xi)=M^r$.
\end{proof}

\subsection{Boarding-noise tail}\label{apdx:noise_tail}

The estimate for event $A_4$ in the proof of Proposition~\ref{thm:stability_rtd} is a Chernoff bound at a single stop.

\begin{lemma}[Boarding-noise tail]\label{lem:noise_tail}
Let $\bar{g}$ and $L$ be as in~\eqref{eq:Mr_def}, and suppose the exponent $t^*\triangleq L/\big((1+\delta)\bar{g}\,\sigma_b^2\big)$ satisfies $t^*\leq t_0(\delta)$. Then for every bus~$n$ and stop~$s$:
\begin{equation}\label{eq:noise_tail_bound}
\Pr\!\big[|\eta_{n,s}|>L,\;g_{n,s}\leq\bar{g}\big]\;\leq\; 2\exp\!\Big({-}\frac{L^2}{2(1+\delta)\,\bar{g}\,\sigma_b^2}\Big)\;=\;\frac{\xi\,S}{3(S{+}1)},
\end{equation}
where the equality follows from the choice of $L$ in~\eqref{eq:Mr_def}.
\end{lemma}

\begin{proof}
The event $\{g_{n,s}\leq\bar{g}\}$ is $\mathcal{F}_s$-measurable. On this event, a Chernoff bound with the conditional MGF estimate~\eqref{eq:mgf_bound} at exponent $t\in(0,t_0(\delta)]$ gives, almost surely,
\begin{equation}
\Pr\big[\eta_{n,s}>L\,\big|\,\mathcal{F}_s\big]\leq\exp\!\Big({-}tL+\frac{t^2}{2}(1+\delta)\,g_{n,s}\,\sigma_b^2\Big)\leq\exp\!\Big({-}tL+\frac{t^2}{2}(1+\delta)\,\bar{g}\,\sigma_b^2\Big),
\end{equation}
and likewise for $\Pr[\eta_{n,s}<-L\,|\,\mathcal{F}_s]$ with exponent $-t$ (also admissible by Lemma~\ref{lem:mgf}). Optimizing $t=t^*$ makes each exponent equal to $-L^2/(2(1+\delta)\bar{g}\sigma_b^2)$. Integrating the conditional bound over $\{g_{n,s}\leq\bar{g}\}$ yields~\eqref{eq:noise_tail_bound}.
\end{proof}

Should the admissibility requirement $t^*\leq t_0(\delta)$ fail, taking $t=t_0(\delta)$ instead yields $\Pr[|\eta_{n,s}|>L,\,g_{n,s}\leq\bar{g}]\leq 2\exp\!\big({-}t_0L+\tfrac{1}{2}t_0^2(1+\delta)\bar{g}\,\sigma_b^2\big)$, and enlarging $L$ by a constant factor restores the bound $\frac{\xi S}{3(S+1)}$; this affects only the constant $M^r$, not the structure of the argument. Moreover, by~\eqref{eq:Mr_def} the exponent $t^*=\sqrt{2\ln\!\big(\tfrac{6(S+1)}{\xi S}\big)\big/\big((1+\delta)\,\bar{g}\,\sigma_b^2\big)}$ is \emph{decreasing} in $\bar{g}$ and hence in~$D$, so the requirement $t^*\leq t_0(\delta)$ is an admissibility requirement of the same type as $\theta_*\leq t_0(\delta)$, and relaxes as $D$ grows.

\bigskip

\section{Sensitivity of dwell-modeling errors to route settings}\label{apdx:dwell_sensitivity}

\begin{figure}[h!]
    \centering
    \includegraphics[scale=0.65]{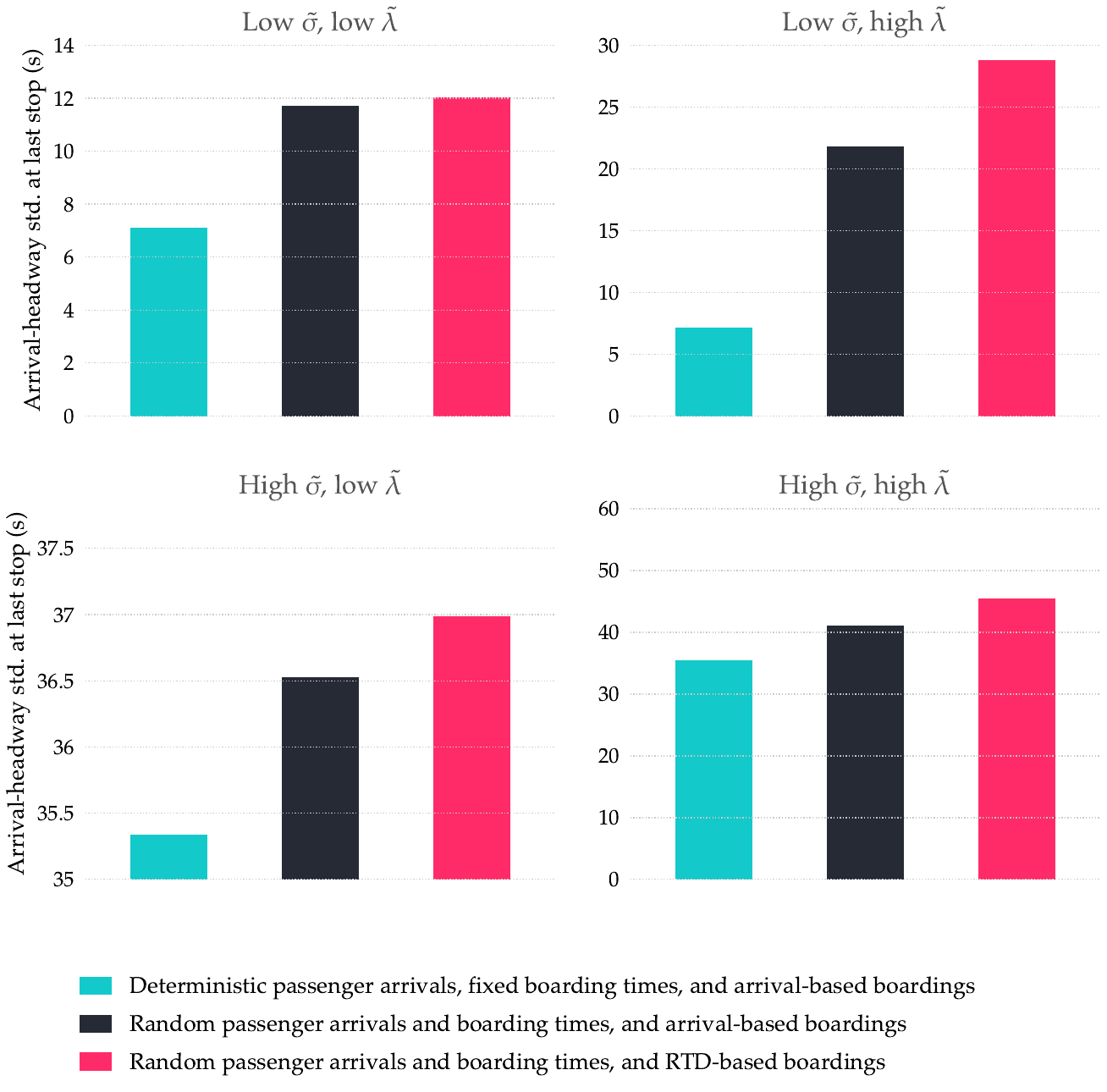}
    \caption{Impacts of random and realistic boarding processes on control performance when the slack $\tilde D$ is sufficiently large under different route settings.}\label{fig:realistic_impacts_limit}
\end{figure}

This appendix supplements Section~\ref{sec:homo_real_impact} by quantifying how the dwell-modeling discrepancies illustrated in Fig.~\ref{fig:realistic_impacts} vary with the demand rate $\tilde\lambda$ and the travel-time noise magnitude $\tilde\sigma$. Fig.~\ref{fig:realistic_impacts_limit} reports the limiting standard deviation of arrival headways at the last stop (i.e., when the slack $\tilde D$ is sufficiently large) under the arrival-based nonlinear SC strategy with $\alpha=1$, for the four combinations of high and low values of $\tilde\lambda$ and $\tilde\sigma$.

The figure demonstrates that the impact of misrepresenting the bus dwelling process is more pronounced when $\tilde\lambda$ is high and $\tilde\sigma$ is small (e.g., high-demand bus systems with dedicated bus lanes). This is expected because, under these conditions, arrival-headway variability is more driven by the random dwelling process, making its impact more significant. Conversely, when the magnitude of random travel time dominates the dwell process, the impact of oversimplifying the boarding process is less substantial. Choosing other control coefficients yields similar patterns as in Figs.~\ref{fig:realistic_impacts} and \ref{fig:realistic_impacts_limit}, and thus are omitted here for simplicity.

\section{Parameter sweeps behind Fig.~\ref{fig:nonlinear_schedule_objective}}\label{apdx:nonlinear_schedule_alpha_sweeps}

\begin{figure}[h!]
    \centering
    \includegraphics[width=\textwidth]{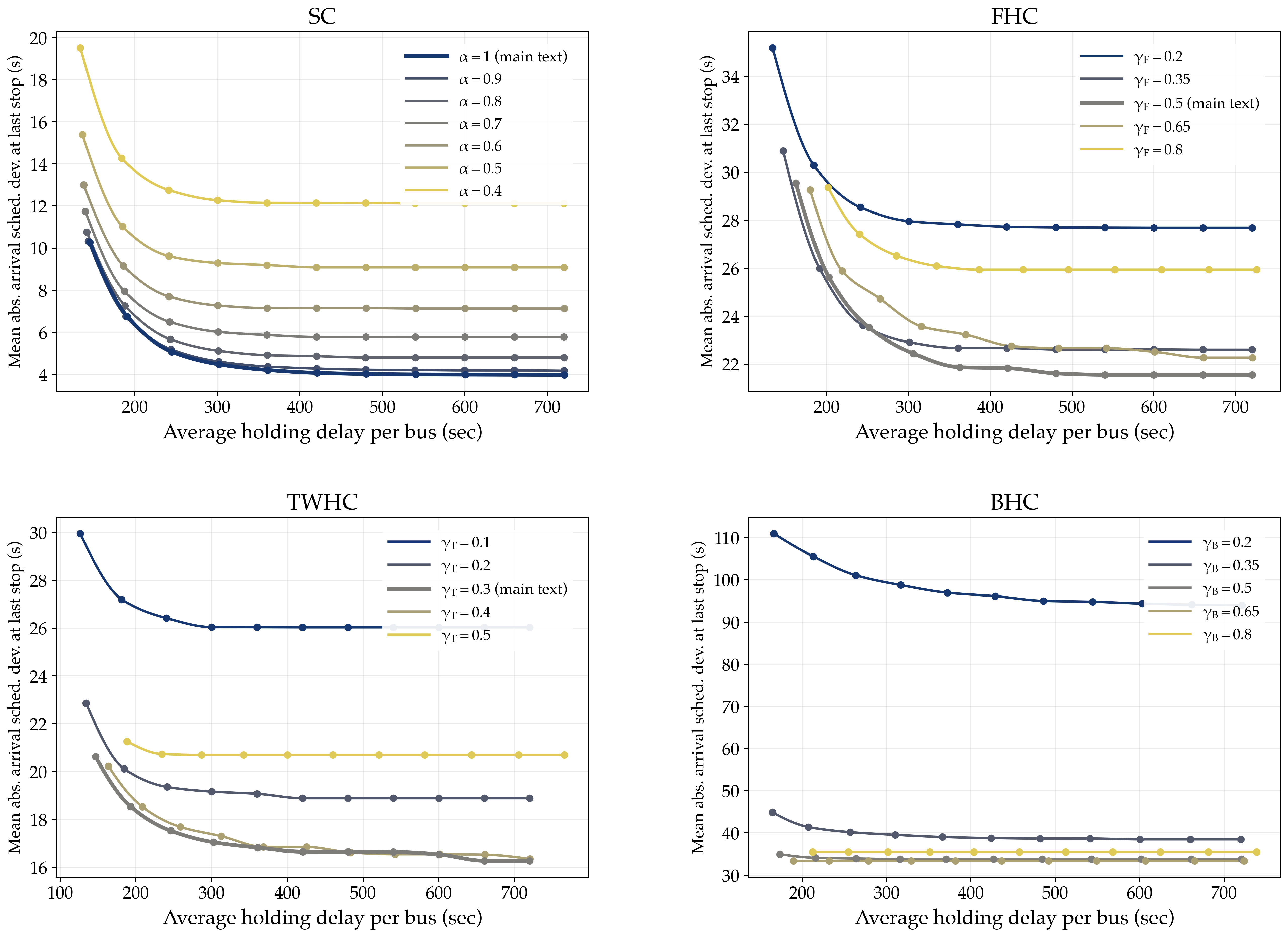}
    \caption{Supplementary parameter sweeps used to choose the representative nonlinear controls under the schedule objective.}
    \label{fig:nonlinear_schedule_alpha_sweeps}
\end{figure}

The representative nonlinear controls shown in Fig.~\ref{fig:nonlinear_schedule_objective}\subref{fig:nonlinear_schedule_controls} were selected after sweeping the family-specific control coefficient within each family. Figure~\ref{fig:nonlinear_schedule_alpha_sweeps} reports these supplementary sweeps for SC, FHC, TWHC and BHC under the same homogeneous setting as Section~\ref{sec:homo_nonlinear_schedule}. The highlighted SC, FHC and TWHC curves correspond to the parameter values retained in the main text, namely $\alpha=1$, $\gamma_F=0.5$, and $\gamma_T=0.3$. The Pareto front of BHC falls outside the display range of Fig.~\ref{fig:nonlinear_schedule_objective}\subref{fig:nonlinear_schedule_controls}.

\section{Reimplementation details for the RL baselines}\label{apdx:rl_details}

This appendix documents how the three RL baselines in Section~\ref{sec:case_study} were reimplemented. To stay close to each original paper, the notation below partly reuses main-text symbols with different meanings. The original studies do not provide reusable source code for the present Chengdu setting, so the implementations preserve the core state, action, reward, and learning architecture of each method while embedding all three agents in the same calibrated simulator used for the RTD controls. During evaluation, exploration is disabled and each trained policy is executed deterministically.\par

Each training episode simulates a sequence of buses on the calibrated Chengdu Route~8. Holding decisions are made at all intermediate stops and the realized holding time is added after boarding is complete, so the learned agents and the RTD policies are evaluated under the same stochastic RTD boarding process. Each episode dispatches $15$ consecutive buses. The terminal and the last stop are not controlled. The action chosen by a learned policy is clipped to the admissible holding range before being applied. All reported RL frontiers come from a thorough sweep of the method-specific hyperparameters (Table~\ref{tab:rl_hyperparameters}), keeping the Pareto-efficient points in the plane of average holding time versus the corresponding reliability metric. The swept ranges are chosen to cover a wide holding-budget range, comparable to that of the analytical controls. How the trained policies are evaluated is described at the end of this appendix.\par

\paragraph{SA-PDDQN.}
The SA-PDDQN baseline follows \citet{alesiani2018reinforcement}. The original method treats each bus trip as an agent but shares a single prioritized double-DQN across all agents. The observation follows \citet{alesiani2018reinforcement},
\[
	y_{n,s}=\big(d_{n-1,s},\,a_{n,s},\,w_{n,s},\,\zeta_{n,s}\big),
\]
where $d_{n-1,s}$ is the previous bus's departure time at the same stop, $a_{n,s}$ is the current bus's arrival time, $w_{n,s}$ is the target headway (here equal to $H$), and $\zeta_{n,s}=d_{n-1,s}+w_{n,s}-a_{n,s}$, an additional feature from their Eq.~16. The action set is the discrete holding grid $\{0,3,5,8,10,15,20,30,60,120,180\}$~s, which extends the original set $\{0,10,20,30\}$~s of \citet{alesiani2018reinforcement} to the larger holds needed to span the holding-budget range of the analytical controls. The reward is the negative weighted sum of a Huber penalty on departure-headway deviation, a Huber penalty on the applied holding time, and, at the end of a trip, a Huber penalty on excess trip time:
\[
	r=-\beta_w\rho_\mu\!\left(h^d_{n,s}-H\right)-\beta_h\rho_\mu\!\left(l_{n,s}\right)-\mathbf{1}_{s=S}\beta_t\rho_\mu\!\left((T_n-T_n^{\max})^+\right),
\]
where $\mathbf{1}_{s=S}$ is the indicator of the last stop and $\mu=100$~s is the threshold of the Huber function $\rho_\mu$. The three coefficients correspond to the headway, holding, and trip-delay terms in \citet{alesiani2018reinforcement}. Whereas \citet{alesiani2018reinforcement} fix $\beta_w=\beta_t=\beta_h=1$, we sweep all three weights to trace the holding--reliability frontier, since a single weight choice yields only one operating point. The Q-network is a fully connected ReLU network with one hidden layer and a linear four-dimensional output layer. The original paper reports a hidden width of 2048, whereas we sweep the width in $\{256,512\}$ after confirming that wider networks do not improve the Pareto-efficient points under the same evaluation protocol. Following \citet{alesiani2018reinforcement}, prioritized replay uses capacity $500{,}000$, batch size $64$, target-network updates every $10{,}000$ steps, discount factor $\gamma=1$, and $\epsilon$-greedy exploration annealed from $1.0$ to $0.02$ over $18{,}000$--$30{,}000$ decision steps (swept), after which the agent acts near-greedily. The Adam learning rate is swept in $\{2,3,5\}\times10^{-4}$ (the original uses $5\times10^{-4}$). The prioritized-replay exponents (priority $0.6$, importance sampling annealed $0.4\to1.0$) are not specified in the original paper and are set to the OpenAI Baselines defaults.\par

The original method controls only four time-point stops. For a fair comparison with the other policies, all of which may hold at every intermediate stop, the reported SA-PDDQN curve uses the same shared-Q architecture but allows holding at all intermediate stops.\par

\paragraph{MPPO-T.}
The MPPO-T baseline follows \citet{wang2020dynamic}. Each bus observes the local state
\[
	X_{i,t}=\big(h^-_{i,t},\,h^+_{i,t},\,z_{i,t}/Z\big),
\]
where $h^-_{i,t}$ and $h^+_{i,t}$ are the forward and backward arrival headways, $z_{i,t}$ is the number of waiting passengers at the stop, and $Z$ is a normalizing constant. The action is a continuous ratio $a_{i,t}\in[0,1]$, converted to the actual hold time $l_{i,t}=a_{i,t}\bar{l}$, where the maximum hold $\bar{l}$ is swept so that the holding budget spans a wide range. The reward retains the two terms in \citet{wang2020dynamic},
\[
	r=\exp\!\left(-|h^-_{i,t}-h^+_{i,t}|\right)+w\exp(-a_{i,t}),
\]
where $w$ is swept to trace the holding--reliability trade-off.\par

The actor has input dimension 3, one hidden layer of width 256, and a one-dimensional output giving the action ratio, matching the original $(3,256,1)$ architecture. The critic receives the local state together with the joint-action tracker's predictions of the other buses' actions, giving input dimension $3+N-1$ with one hidden layer of width 256. For the loop corridor of \citet{wang2020dynamic} the fleet size is fixed at $N=6$, which reproduces the original critic input dimension of $8$. Route~8 is instead a linear corridor on which the set of buses present changes over time, so we apply the tracker per stop rather than per instant: at each stop the critic and tracker see the states of all dispatched buses at that stop (every bus visits every stop), so $N$ is constant---the number of dispatched buses plus one trailing reference bus, $N=16$ for the $15$-bus episodes---and no bus is missing from the input. The backward headway of the last bus, which has no follower, defaults to the scheduled headway~$H$. The joint-action tracker maps the concatenated local states of all buses, of dimension $3N$, to the $N$ predicted action ratios through one hidden layer of width 512 and a sigmoid output, matching the original $(18,512,6)$ tracker. The hidden widths $(256,256,512)$ and the PPO clipping parameter $0.2$ follow \citet{wang2020dynamic}. Since the original reports no values for the remaining settings, we set the discount factor to $0.99$, the generalized-advantage parameter to $0.95$, four update epochs, minibatch size $512$, value-loss coefficient $0.5$, maximum gradient norm $1.0$, and Adam learning rates $3\times10^{-4}$, $10^{-3}$, and $5\times10^{-4}$ for the actor, critic, and tracker, respectively. The tracker is trained by mean squared error following its Eq.~8, with two epochs per episode and batch size $512$ in our implementation.\par

\paragraph{CAAC.}
The CAAC baseline follows \citet{wang2021reducing}. The local actor state is
\[
	s_{i,t}=\big(o_{i,t},\,h^-_{i,t},\,h^+_{i,t}\big),
\]
where $o_{i,t}$ is the onboard load and $h^-_{i,t}$ and $h^+_{i,t}$ are the forward and backward arrival headways. The action is a continuous ratio $a_{i,t}\in[0,1]$, converted to $l_{i,t}=a_{i,t}\bar{l}$. The maximum hold $\bar{l}$ is swept. The reward encodes the same holding--reliability trade-off:
\[
	r=-\big[(1-w)\,\mathrm{CV}^2_{i,t}+w\,a_{i,t}\big],
	\qquad
	\mathrm{CV}^2_{i,t}=\frac{(h^-_{i,t}-h^+_{i,t})^2}{(h^-_{i,t}+h^+_{i,t})^2},
\]
where $\mathrm{CV}^2_{i,t}$ is the squared coefficient of variation of bus~$i$'s forward and backward headways, written as $\mathrm{Var}[h]/E^2[h]$ by \citet{wang2021reducing}, and $w$ is swept (the original fixes $w=0.2$, which we sweep to trace the frontier).\par

The actor is a deterministic fully connected network with two ReLU hidden layers (width swept in $\{128,256\}$) and a sigmoid output. The critic is the sum of an ego critic and an event critic. The ego critic takes the four-dimensional state-action pair $(s_{i,t},a_{i,t})$ and uses two hidden layers of width 128. The event critic follows the inductive structure in \citet{wang2021reducing}: upstream and downstream events observed between the current stop and the next stop are encoded separately, each neighbor feature containing the neighbor state, neighbor action, normalized stop gap, and bus-index gap. Two attention-style aggregators map upstream and downstream neighbor sets to 128-dimensional context vectors, which are concatenated with the ego state-action pair and passed through a two-hidden-layer feed-forward network of width 128. Training follows the DDPG-style actor-critic update of \citet{wang2021reducing}, which reports neither the network widths nor the optimization hyperparameters. We therefore set the hidden widths above and use replay capacity $250{,}000$, batch size swept in $\{128,256\}$, discount factor $0.99$, soft target update rate $0.01$, Adam learning rates $10^{-4}$ for the actor and $10^{-3}$ for the critics, and gradient clipping at norm $1.0$.\par

For each method we sweep the holding--reliability trade-off over the settings summarized in Table~\ref{tab:rl_hyperparameters} and report the resulting Pareto-efficient configurations. This already makes the comparison, if anything, generous to the learned policies: whereas each original study reports a single tuned operating point, here every RL method is represented by an entire swept Pareto frontier, so the nonlinear RTD controls are compared against the best operating points each method attains rather than against one configuration.

\begin{table}[h!]
\centering
\caption{Configurations swept for the RL baselines in the Chengdu case study.}\label{tab:rl_hyperparameters}
\small
\begin{tabular}{p{.13\textwidth}p{.07\textwidth}p{.66\textwidth}}
\hline
Method & Configs & Settings varied (swept range) \\ \hline
SA-PDDQN & 16 & reward weights $\beta_w\in[0.25,3.0]$, $\beta_h\in[0,0.35]$, $\beta_t\in[0,0.2]$; hidden width $\in\{256,512\}$; learning rate $\in\{2,3,5\}\times10^{-4}$; $\epsilon$-decay horizon $\in[18,30]\times10^{3}$ steps ($360$ episodes, all-stop variant). \\[0.4em]
MPPO-T & 13 & maximum hold $\bar{l}\in[30,240]$~s; holding weight $w\in[0,0.1]$; entropy coefficient $\in[0.004,0.012]$ ($560$ episodes). \\[0.4em]
CAAC & 12 & maximum hold $\bar{l}\in[20,180]$~s; holding weight $w\in[0.005,0.08]$; exploration std.\ $\in[0.2,0.4]$ (decay $\in\{0.9975,0.998,0.9985\}$); gradient steps/episode $\in[80,300]$; hidden width $\in\{128,256\}$; batch size $\in\{128,256\}$ ($220$ episodes). \\ \hline
\end{tabular}
\end{table}

During training, each policy is checkpointed every $50$ episodes on held-out evaluations, and we retain the checkpoint with the best out-of-sample headway rather than the highest training reward. The retained checkpoint is then evaluated over the same $200$ episodes used for all reported policies, with exploration disabled.\par

\end{appendices}

\newpage
\begin{footnotesize}
\bibliographystyle{elsarticle-harv.bst}
\bibliography{literature.bib}
\end{footnotesize}
\end{document}